\documentclass[12pt,twoside,a4paper]{article}

\usepackage{amsmath}
\usepackage{amssymb}
\usepackage{mathrsfs}
\usepackage{amsthm}
\usepackage{cite}

\usepackage{latexsym}

\usepackage{indentfirst}
\usepackage{xcolor}
\usepackage{txfonts}

\usepackage{anysize}

\allowdisplaybreaks[2]
\usepackage{tikz,float}
\usepackage[colorlinks=true,
  linkcolor=red,
  citecolor=blue,
  urlcolor=magenta,
  backref=page]{hyperref}

\newtheorem{theorem}{Theorem}[section]
\newtheorem{lemma}[theorem]{Lemma}
\newtheorem{corollary}[theorem]{Corollary}
\newtheorem{proposition}[theorem]{Proposition}

\theoremstyle{definition}
\newtheorem{remark}[theorem]{Remark}
\newtheorem{definition}[theorem]{Definition}

\numberwithin{equation}{section}

\usepackage[T1]{fontenc}
\usepackage{mathtools,esint,array}
\newcommand{\dd}{\,\mathrm d}

\newcommand{\avint}{\mathop{\fint}}
\DeclareMathOperator{\supp}{supp}
\DeclareMathOperator*{\esssup}{ess\,sup}
\DeclareMathOperator*{\essinf}{ess\,inf}
\hypersetup{pdftitle={Sharp Herz conditions and optimal weight dependence for Fourier multipliers on matrix-weighted Besov spaces},
pdfauthor={Tengfei Bai, Pengfei Guo and Jingshi Xu},
pdfsubject={Sharp Herz conditions and quantitative matrix-weighted multiplier estimates},
pdfkeywords={Fourier multipliers, matrix weights, homogeneous Besov spaces, Herz conditions, sharp weighted estimates}}

\definecolor{herzgood}{HTML}{126B50}
\definecolor{herzgoodfill}{HTML}{E2F1E8}
\definecolor{herzbad}{HTML}{AF3E38}
\definecolor{herzbadfill}{HTML}{F8E4E2}
\definecolor{herzink}{HTML}{243540}
\begin{document}
\title{Sharp Herz conditions and optimal weight dependence
for Fourier multipliers on matrix-weighted Besov spaces
\footnotetext{\hspace{-0.35cm}2020 {\it Mathematics Subject Classification}.
Primary 42B15; Secondary 42B25, 42B35, 46E40.\endgraf
{\it Key words and phrases}. Fourier multiplier, matrix weight,
homogeneous Besov space, Herz condition, sharp weighted estimate,
reverse H\"older inequality.}}
\author{Tengfei Bai, Pengfei Guo and Jingshi Xu\thanks{Corresponding author,
E-mail: \texttt{jingshixu@126.com}.}}
\date{}
\maketitle

\begin{center}
\begin{minipage}{13cm}
{\small\textbf{Abstract:}\quad
We establish boundedness of Fourier multipliers
$T_m\vec f=(m\widehat{\vec f})^\vee$, with bounded scalar symbols $m$,
on homogeneous matrix-weighted Besov spaces $\dot B_p^{\alpha,q}(W)$,
where $0<p<\infty$, $0<q\leq\infty$, $\alpha\in\mathbb R$ and
$W\in\mathcal A_p$.
Our conditions measure the localized inverse Fourier transforms of $m$
in Herz spaces $K_u^{s,t}$, where $u$ measures kernel integrability,
$s$ measures decay, and $t$ measures summability over annuli.
We determine the sharp decay threshold $s$ in terms of $u$ and
the dimensions and directional reverse H\"older exponents of the weight.
At critical decay, we determine the optimal range of $t$.
We also determine the optimal dependence on $[W]_{\mathcal A_p}$.
For $0<p<\infty$, we obtain the power $1/p$, sharp for matrix sizes at least three,
under $\mathcal K_\infty^{n/\min\{1,p\},\min\{1,p\}}[m]<\infty$,
and the optimal power $2/p$ under
$\mathcal K_u^{n/\min\{1,p\},\infty}[m]<\infty$ for finite $u$.
}
\end{minipage}
\end{center}

\setcounter{tocdepth}{2}
\tableofcontents

\section{Introduction}\label{sec:introduction}
Let $n,N\in\mathbb N$, where $\mathbb N=\{1,2,\ldots\}$ is the set of natural numbers.
For a bounded scalar symbol
$m\in L^\infty(\mathbb R^n)$, the Fourier multiplier
\[
 T_m\vec f=(m\widehat{\vec f})^\vee,
 \qquad \vec f\in(\mathcal S(\mathbb R^n))^N,
\]
acts componentwise. We study its boundedness on the homogeneous
matrix-weighted Besov spaces $\dot B_p^{\alpha,q}(W)$, where
$0<p<\infty$, $0<q\leq\infty$, $\alpha\in\mathbb R$ and $W\in \mathcal A_p$.
Commutation with Littlewood--Paley projections reduces the problem to
weighted estimates at one frequency scale. Our questions concern the
least sufficient kernel decay, summability at the critical decay, and
the optimal dependence on the matrix $\mathcal A_p$ characteristic.

The matrix-weighted singular integral theory was established by Treil
and Volberg \cite{TV97}, who characterized the boundedness of the Hilbert
transform on $L^2(W)$ by the matrix $\mathcal A_2$ condition.
Christ and Goldberg \cite{CG01} proved the corresponding matrix-weighted
maximal function estimate for $p=2$, and Goldberg \cite{Goldberg03}
developed the maximal function approach for $1<p<\infty$.
The discrete descriptions of smoothness spaces originate in the
$\varphi$-transform theory of Frazier and Jawerth \cite{FJ90}.

Matrix-weighted Besov spaces were developed by Roudenko \cite{R03} and
Frazier and Roudenko \cite{FR04}, and their Littlewood--Paley theory was
established in \cite{FR21}. Bu et al. \cite{BHYY1}
introduced $\mathcal A_p$-dimensions of matrix weights and obtained
$\varphi$-transform characterizations of matrix-weighted Besov-type
and Triebel--Lizorkin-type spaces. Their subsequent papers
\cite{BHYY2,BHYY3} established sharp bounds for almost diagonal
operators, molecular and wavelet characterizations, and boundedness
of pseudo-differential and Calder\'on--Zygmund operators.
They also developed an inhomogeneous theory with matrix
$\mathcal A_{p,\infty}$ weights \cite{BHYYAinf}. More recently, Bu et al. \cite{BCHYY26} developed the corresponding
multi-parameter theory, including singular integral estimates.
The survey by Bu et al. \cite{BYYZ25} describes the
connections between matrix weights, maximal operators, singular
integrals and these function spaces.

The localized-kernel approach to Fourier multipliers has its classical
origins in H\"ormander's work \cite{Hormander60}.
For scalar symbols on unweighted Besov and Triebel--Lizorkin spaces,
Park \cite{Park}
formulated sharp Fourier multiplier conditions through Herz norms
of localized inverse Fourier transforms. Park also studied
pseudo-differential operators on Triebel--Lizorkin and Besov spaces
\cite{ParkPDO18,ParkPDO11}. Nielsen
\cite{Nielsen} proved matrix-weighted bandlimited
multiplier estimates for $0<p\leq1$. In this article we determine how
these conditions depend jointly on the dimensions and directional
reverse H\"older exponents of the weight and its dual, and construct
fixed weights and fixed bounded symbols that establish their sharpness.

Sharp quantitative weighted estimates have a broader history.
Hyt\"onen \cite{Hy12} proved the scalar $A_2$ theorem using random
dyadic systems and representations by dyadic shifts. In the matrix
setting, Nazarov et al. \cite{NPTV17} obtained
the $[W]_{\mathcal A_2}^{3/2}$ bound for Calder\'on--Zygmund operators
through convex body domination. Domelevo et al. \cite{DPTV24} proved that the Hilbert transform attains this
power on $L^2(W)$.

The dependence of operator norms on the matrix weight characteristic
has also received recent attention. Bu, Yang and Yuan \cite{BYYLower26}
proved sharp matrix-weighted lower bounds for non-degenerate convolution
Calder\'on--Zygmund operators. Their work \cite{BYYWeak26} establishes
sharp weak-type estimates for scalar weights and sharpness results for
matrix-weighted multiplier weak-type estimates. These results concern
weighted Lebesgue and weak-type norms. Here the Besov quasi-norm measures
each frequency block separately, and our quantitative estimates are
formulated in terms of Herz bounds for its localized kernel.
Theorems~\ref{thm:quantitative} and~\ref{thm:finite-u-quantitative}
determine two optimal powers of the matrix characteristic for these
kernel classes.

We use Park's kernel notation in \cite{Park}. Set $B_0=\{x:|x|\leq2\}$ and
$B_l=\{x:2^l<|x|\leq2^{l+1}\}$ for $l\geq1$. Fix
$\varphi\in C_c^\infty(\mathbb R^n\setminus\{0\})$, equal to one in a neighborhood of
$\{1/2\leq|\xi|\leq2\}$ and supported in
$\{1/4\leq|\xi|\leq4\}$. For $s\in\mathbb R$ and $0<u,t\leq\infty$,
put
\[
 \mathcal K_u^{s,t}[m]
 :=\sup_{j\in\mathbb Z}
 \left\|\left\{2^{ls}
 \left\|(m(2^j\cdot)\varphi)^\vee\right\|_{L^u(B_l)}
 \right\}_{l\geq0}\right\|_{\ell^t}.
\]

We first determine decay powers from dimensions and
directional reverse H\"older exponents of $W$ and, when $p>1$, of
$W^{-1/(p-1)}$. The sufficient conditions are
\[
 \mathcal K_u^{s_p(u),1}[m]<\infty,\quad p>1,\qquad
 \mathcal K_u^{s_p(u),p}[m]<\infty,\quad 0<p\leq1,
\]
where $s_p(u)$ is an explicit piecewise affine function of
$1/u$; see \eqref{eq:S}, \eqref{eq:Sp} and
Proposition~\ref{thm:rh-sufficient}. Setting the reverse H\"older exponents
equal to one gives the dimension-only formulation in
Theorem~\ref{thm:dimension-sufficient}. For $W=I_N$, our condition reduces to Park's Fourier multiplier
condition on unweighted Besov spaces. Theorem~\ref{thm:power-sharp} proves
sharpness below these powers on the prescribed weight classes.

At the critical power, the admissible summability index depends on the
branch. Every $t$ is allowed when $1<u<\infty$ and $s_p(u)>n-n/u$ for
$p>1$, or when $p<u<\infty$ and $s_p(u)>n/p-n/u$ for $p\leq1$.
On the remaining branches, the sufficient restriction is $t\leq\min\{1,p\}$.
Theorem~\ref{thm:critical-sharp} gives matching counterexamples. The necessary assertions assume positive
dimension data for $p>1$; zero dimension is included for $p\leq1$.
Each counterexample uses a fixed weight and a fixed bounded symbol,
and works for every $\alpha,q$. The small-$u$ Banach endpoint uses a
$2\times2$ matrix weight with varying directions; the other constructions
use scalar-type weights.

Under the Herz condition
$\mathcal K_\infty^{n/\min\{1,p\},\min\{1,p\}}[m]<\infty$, we have, for all $0<p<\infty$,
\begin{equation}\label{eq:intro-quantitative}
 \|T_m\vec f\|_{\dot B_p^{\alpha,q}(W)}
 \leq C[W]_{\mathcal A_p}^{1/p}\mathcal K_\infty^{n/\min\{1,p\},\min\{1,p\}}[m]
       \|\vec f\|_{\dot B_p^{\alpha,q}(W)},
\end{equation}
where $C$ is independent of $W$. For $N\geq3$ and each fixed symbol in
this class that is not almost everywhere constant, its worst multiplier
norm over $[W]_{\mathcal A_p}\leq A$ is comparable to $A^{1/p}$.
Thus the exponent in \eqref{eq:intro-quantitative} is sharp for every
such symbol; see Theorem~\ref{thm:quantitative}.

For finite $0<u<\infty$, Theorem~\ref{thm:finite-u-quantitative}
gives, for every $0<p<\infty$ and $N\geq1$,
\[
 \|T_m\vec f\|_{\dot B_p^{\alpha,q}(W)}
 \lesssim [W]_{\mathcal A_p}^{2/p}
 \mathcal K_u^{n/\min\{1,p\},\infty}[m]\,
 \|\vec f\|_{\dot B_p^{\alpha,q}(W)}.
\]
For each $p$, a fixed bounded symbol attains the power $2/p$ using
weights $W=wI_N$, so the optimal uniform power is independent of the
finite integrability index $u$ and the matrix size $N$.
For $0<p\leq1$, the same theorem constructs fixed symbols whose norm
growth ranges over intermediate powers and has an additional logarithmic
factor at the limiting parameter.

The sufficient estimates use reducing-operator comparisons, reverse
H\"older moments and discrete convolution bounds. For the finite-$u$
bound in the range $p>1$, we use telescoping estimates on randomly
translated dyadic grids. We split each discrete kernel coefficient
between two mixed H\"older estimates. One retains the decay of the
weight mass on small dyadic cubes, and the other permits summation of
increments over dyadic subdivisions. Averaging over translated grids
then controls the sum over spatial annuli.  For the
$1/p$ lower bound, three frequencies give two input coefficient vectors
in one plane and an output with a nonzero normal component. For the
$2/p$ lower bound, separated input and output translates are tested
against scalar weights with prescribed concentration.

The paper is organized as follows.  Section~\ref{sec:preliminaries} collects the definitions and main results.
Section~\ref{sec:sufficiency} proves the sufficient conditions.
Sections~\ref{sec:power} and~\ref{sec:critical-sharpness} prove sharpness
of the decay and critical summability, respectively.
Section~\ref{sec:quantitative} proves the optimal weight dependence.

\section{Preliminaries and main results}\label{sec:preliminaries}\label{sec:main}
\subsection{Notation, matrix weights and Besov spaces}
Throughout this article, $n,N\in\mathbb N$, and $|\cdot|$ denotes the
Euclidean norm on $\mathbb R^n$ or $\mathbb C^N$.
For a matrix $M$, $\|M\|$
denotes its operator norm. We write $B(x,r)=\{y\in\mathbb R^n:|y-x|<r\}$ for $x\in\mathbb R^n$ and $r>0$,
$\operatorname{dist}(x,E)=\inf_{y\in E}|x-y|$, $\mathbf1_E$ for the indicator
of a measurable set $E$, and $\#E$ for the cardinality of the set $E$.
For $t\in\mathbb R$, $\lceil t\rceil$ denotes the smallest integer greater than or equal to $t$.
The matrix $I_N$ is the identity on $\mathbb C^N$; $M^*$ is the conjugate
transpose of $M$.
For the standard basis $\{\vec e_i\}_{i=1}^N$ of $\mathbb C^N$,
\[
 \max_{1\leq i\leq N}|M\vec e_i|\leq\|M\|
 \leq\left(\sum_{i=1}^N|M\vec e_i|^2\right)^{1/2},\qquad
 \|M\|=\|M^*\|.
\]
All cubes have sides parallel to the coordinate axes. The center and side length of a cube $Q$ are denoted by $c_Q$ and
$\ell(Q)$, respectively, and $\lambda Q$ is its concentric dilation by
$\lambda>0$. We write $\avint_Q g=|Q|^{-1}\int_Qg$. The notation
$X\lesssim Y$ means $X\leq CY$ for a constant independent of the multiplier
and the functions being estimated; $X\asymp Y$ means $X\lesssim Y\lesssim X$.
We write $X\lesssim_{a,b}Y$ if $X\leq CY$ for some $C>0$ depending only on $a$, $b$, and any fixed parameters specified in the context.
We use $a_+=\max\{a,0\}$ and $1/\infty=0$.
We write $\mathbb N_0=\{0\}\cup\mathbb N$ and $\mathbb Z$ for the integers.
For a multi-index $\gamma\in\mathbb N_0^n$, put
$|\gamma|=\gamma_1+\cdots+\gamma_n$ and
$x^\gamma=x_1^{\gamma_1}\cdots x_n^{\gamma_n}$.
For $0<v\leq\infty$, $\ell^v(I)$ denotes the sequence space on the
displayed index set $I$.
Unless another domain is specified, $L^v$ is taken on $\mathbb R^n$
with respect to Lebesgue measure.

For a positive definite Hermitian matrix $H\in\mathbb C^{N\times N}$,
the spectral theorem gives a unitary matrix $U$ and positive eigenvalues
$\lambda_1,\ldots,\lambda_N$ such that
\[
 H=U\operatorname{diag}(\lambda_1,\ldots,\lambda_N)U^*,\qquad
 H^t:=U\operatorname{diag}(\lambda_1^t,\ldots,\lambda_N^t)U^*
 ,\quad t\in\mathbb R.
\]
See \cite[Theorems~2.5.6(c) and~4.1.8]{HJMatrix}.

A matrix weight is a measurable function
$W:\mathbb R^n\to\mathbb C^{N\times N}$ whose entries are locally
integrable and whose values are positive definite Hermitian matrices
almost everywhere. For $0<p<\infty$, $L^p(W)$ consists of all measurable
$\vec f:\mathbb R^n\to\mathbb C^N$ such that
\begin{equation*}
 \|\vec f\|_{L^p(W)}
 :=\left(\int_{\mathbb R^n}|W^{1/p}(x)\vec f(x)|^p\dd x\right)^{1/p}<\infty.
\end{equation*}
We first recall the matrix Muckenhoupt weight class $\mathcal A_p$; see, for example,
\cite[Definition~2.1]{Nielsen}.
\begin{definition}\label{def:ap}
Let $0<p<\infty$, and let $W$ be a matrix weight.
If $1<p<\infty$, define
\[
 [W]_{\mathcal A_p}:=\sup_Q\avint_Q\left(\avint_Q
 \left\|W^{1/p}(x)W^{-1/p}(y)\right\|^{p'}\dd y\right)^{p/p'}\dd x.
\]
If $0<p\leq1$, define
\[
 [W]_{\mathcal A_p}:=\sup_Q\esssup_{y\in Q}\avint_Q
 \left\|W^{1/p}(x)W^{-1/p}(y)\right\|^p\dd x.
\]
We write $W\in\mathcal A_p$ if $[W]_{\mathcal A_p}<\infty$.
The suprema are taken over all cubes in $\mathbb R^n$.
\end{definition}
When $N=1$, $\mathcal A_p=A_{\max\{p,1\}}$, the scalar Muckenhoupt
class introduced in \cite{Muckenhoupt72}. We refer the reader to
\cite[Section~7.1]{Grafakos14} for the theory of scalar $A_p$ weights.
From \cite[Proposition~2.12]{BHYY1}, we have
\[
 \mathcal A_{p_0}\subset\mathcal A_{p_1},\qquad
 [W]_{\mathcal A_{p_1}}\lesssim_{N,p_0,p_1}[W]_{\mathcal A_{p_0}}
 ,\quad 0<p_0<p_1<\infty.
\]
By Definition~\ref{def:ap}, we have
\[
 [W(a+\lambda\cdot)]_{\mathcal A_p}=[W]_{\mathcal A_p}
 ,\quad a\in\mathbb R^n,\ \lambda>0.
\]
For $1<p<\infty$, the dual weight satisfies
\[
 \widetilde W:=W^{-1/(p-1)}\in\mathcal A_{p'},\qquad
 \widetilde W^{1/p'}=W^{-1/p};
\]
see \cite[Section~3]{R03}.
For every $\vec e\in\mathbb C^N\setminus\{0\}$, define
$w_{\vec e}(x):=|W^{1/p}(x)\vec e|^p$. Then
\[
 w_{\vec e}\in A_{\max\{1,p\}},\qquad
 [w_{\vec e}]_{A_{\max\{1,p\}}}\lesssim_p[W]_{\mathcal A_p}
 ,\quad W\in\mathcal A_p,
\]
uniformly in $\vec e$; see \cite[Remark~2.3]{Nielsen}.

Next we recall the notion of $\mathcal A_p$-dimension, introduced by
Bu et al.~\cite{BHYY1}.
\begin{definition}\label{def:dimension}
Let $0<p<\infty$, $\delta\geq0$, and let $W$ be a matrix weight.
We say that $W$ has $\mathcal A_p$-dimension $\delta$ if there is a
constant $C>0$ such that, for every cube $Q\subset\mathbb R^n$ and
every $\lambda\geq1$, the following holds.
If $0<p\leq1$, then
\[
 \esssup_{y\in\lambda Q}\avint_Q
 \left\|W^{1/p}(x)W^{-1/p}(y)\right\|^p\dd x\leq C\lambda^\delta.
\]
If $1<p<\infty$, then
\[
 \avint_Q\left(\avint_{\lambda Q}
 \left\|W^{1/p}(x)W^{-1/p}(y)\right\|^{p'}\dd y\right)^{p/p'}\dd x
 \leq C\lambda^\delta.
\]
\end{definition}
By \cite[Proposition~2.26]{BHYY1}, every $W\in\mathcal A_p$ has an
$\mathcal A_p$-dimension $\delta\in[0,n)$. The infimum of its $\mathcal A_p$-dimensions need
not itself be an $\mathcal A_p$-dimension; see
\cite[Remark~2.34 and Lemma~2.39]{BHYY1}.
For $p>1$, let $\widetilde\delta$ be an $\mathcal A_{p'}$-dimension of
$\widetilde W$.

\begin{definition}\label{def:rh}
Let $0<p<\infty$ and $1\leq\rho<\infty$.
For $W\in\mathcal A_p$, write $W\in\mathrm{RH}_p(\rho)$ if, uniformly
for all cubes $Q$ and $\vec e\in\mathbb C^N$,
\begin{equation}\label{eq:directional-rh}
 \left(\avint_Q|W^{1/p}(x)\vec e|^{p\rho}\dd x\right)^{1/\rho}
 \leq C_\rho\avint_Q|W^{1/p}(x)\vec e|^p\dd x.
\end{equation}
For a scalar weight $w$, write $w\in RH_\rho$ if
\[
 \left(\avint_Qw(x)^\rho\dd x\right)^{1/\rho}
 \lesssim\avint_Qw(x)\dd x\quad\text{for every cube }Q.
\]
The condition $w\in RH_\infty$ means
$\esssup_{x\in Q}w(x)\lesssim\avint_Qw(x)\dd x$ for every cube $Q$.
\end{definition}

\begin{remark}\label{rem:rh}
\noindent$\mathrm{(i)}$ If $W=wI_N\in\mathcal A_p$ for a scalar weight $w$,
then $W\in\mathrm{RH}_p(\rho)$ if and only if $w\in RH_\rho$.

\par\smallskip
\noindent$\mathrm{(ii)}$ Every matrix $\mathcal A_p$ weight satisfies
\eqref{eq:directional-rh} for some $\rho>1$; see
\cite[Lemmas~3.2 and~3.3]{FR21}.

\par\smallskip
\noindent$\mathrm{(iii)}$ Let $W\in\mathrm{RH}_p(\rho)$,
$M\in\mathbb C^{N\times N}$, and let $\{\vec e_i\}_{i=1}^N$ be the
standard basis of $\mathbb C^N$. For every cube $Q$, the equivalence of
matrix and column norms, \eqref{eq:directional-rh} and H\"older's
inequality imply
\begin{align*}
 \left(\avint_Q\|W^{1/p}(x)M\|^{p\rho}\dd x\right)^{1/\rho}
 &\asymp\sum_{i=1}^N
 \left(\avint_Q|W^{1/p}(x)M\vec e_i|^{p\rho}\dd x\right)^{1/\rho}\\
 &\asymp\sum_{i=1}^N\avint_Q|W^{1/p}(x)M\vec e_i|^p\dd x
 \asymp\avint_Q\|W^{1/p}(x)M\|^p\dd x,
\end{align*}
with constants independent of $Q$ and $M$. Thus replacing
$\vec e\in\mathbb C^N$ in \eqref{eq:directional-rh} by
$M\in\mathbb C^{N\times N}$ and using the matrix operator norm yields an
equivalent condition.

\par\smallskip
\noindent$\mathrm{(iv)}$ By H\"older's inequality, we obtain
$\mathrm{RH}_p(\rho_0)\subset\mathrm{RH}_p(\rho)$, where
$1\leq\rho\leq\rho_0<\infty$.
\end{remark}

Let $\mathcal S(\mathbb R^n)$ be the Schwartz space and
$\mathcal S_0(\mathbb R^n)=\{f\in\mathcal S:
\int_{\mathbb R^n}x^\gamma f(x)\dd x=0\text{ for all }
\gamma\in\mathbb N_0^n\}$.
We identify $\mathcal S_0'$ with tempered distributions modulo polynomials.
The Fourier transform is defined by
\begin{equation*}
 \widehat f(\xi)=\int_{\mathbb R^n}f(x)e^{-2\pi ix\cdot\xi}\dd x,
\end{equation*}
and the inverse Fourier transform is defined by $f^\vee(x)=\widehat f(-x)$.

Choose $\phi\in\mathcal S(\mathbb R^n)$ such that
\begin{equation}\label{eq:resolution}
 \supp\widehat\phi\subset\{\xi:1/2\leq|\xi|\leq2\},\qquad
 \sum_{j\in\mathbb Z}\widehat\phi(2^{-j}\xi)=1,\quad \xi\ne0.
\end{equation}
Put $\phi_j(x)=2^{jn}\phi(2^jx)$ for $j\in\mathbb Z$.
Next we recall matrix-weighted Besov spaces, first introduced by Roudenko
\cite{R03} for $1<p<\infty$ and extended to $0<p\leq1$ by Frazier and
Roudenko \cite{FR04}.

\begin{definition}\label{def:besov}
Let $0<p<\infty$, $0<q\leq\infty$, $\alpha\in\mathbb R$ and $W\in \mathcal A_p$.
The homogeneous matrix-weighted Besov space $\dot B_p^{\alpha,q}(W)$ consists of
$\vec f\in(\mathcal S_0'(\mathbb R^n))^N$ such that
\begin{equation}\label{eq:besov}
 \|\vec f\|_{\dot B_p^{\alpha,q}(W)}
 :=\left\|\left\{2^{j\alpha}\|\phi_j*\vec f\|_{L^p(W)}
                    \right\}_{j\in\mathbb Z}\right\|_{\ell^q}<\infty.
\end{equation}
\end{definition}
The definition is independent, up to equivalent quasi-norms, of the choice
of $\phi$ satisfying \eqref{eq:resolution}; see \cite[Theorem~1.8]{R03}
for $1<p<\infty$ and \cite[Theorem~1.1 and p.~1229]{FR04} for $0<p\leq1$.

To formulate the multiplier conditions, we next recall Herz norms;
see Lu, Yang and Hu~\cite{LYH08} for Herz spaces and their applications.

Set $B_0=\{x:|x|\leq2\}$ and
$B_l=\{x:2^l<|x|\leq2^{l+1}\}$ for $l\geq1$.
\begin{definition}\label{def:herz}
For $0<u,t\leq\infty$ and $s\in\mathbb R$, the Herz space $K_u^{s,t}$
consists of measurable functions $h:\mathbb R^n\to\mathbb C$ such that
\begin{equation*}
 \|h\|_{K_u^{s,t}}
 :=\left\|\left\{2^{ls}\|h\|_{L^u(B_l)}\right\}_{l\geq0}\right\|_{\ell^t}<\infty.
\end{equation*}
Fix $\varphi\in C_c^\infty(\mathbb R^n\setminus\{0\})$ such that
$\varphi=1$ in a neighborhood of $\{1/2\leq|\xi|\leq2\}$ and
$\supp\varphi\subset\{1/4\leq|\xi|\leq4\}$. For a function
$m\in L^\infty(\mathbb R^n)$, put
\begin{equation}\label{eq:multiplier-herz}
 \mathcal K_u^{s,t}[m]
 =\sup_{j\in\mathbb Z}\left\|(m(2^j\cdot)\varphi)^\vee\right\|_{K_u^{s,t}}.
\end{equation}
For $\vec f\in(\mathcal S_0(\mathbb R^n))^N$, define
$T_m\vec f=(m\widehat{\vec f})^\vee$ componentwise.
Under the sufficient Herz conditions below, $T_m$ is defined on
$\dot B_p^{\alpha,q}(W)$ for all $0<q\leq\infty$ by
Littlewood--Paley reconstruction; see
Subsection~\ref{subsec:sufficient-proofs}.
\end{definition}
The following Herz embeddings follow from
\cite[Proposition~1.1.1]{LYH08}.
\begin{lemma}\label{lem:herz-embeddings}
Let $s,s_1,s_2\in\mathbb R$ and $0<u,t,t_1,t_2\leq\infty$.
\par\smallskip
\noindent$\mathrm{(i)}$ If $t_1\leq t_2$, then
$K_u^{s,t_1}\hookrightarrow K_u^{s,t_2}$.

\par\smallskip
\noindent$\mathrm{(ii)}$ If $s_1>s_2$, then
$K_u^{s_1,t_1}\hookrightarrow K_u^{s_2,t_2}$.

\par\smallskip
\noindent$\mathrm{(iii)}$ If $0<u_2\leq u_1\leq\infty$, then
$K_{u_1}^{s,t}\hookrightarrow K_{u_2}^{s-n(1/u_2-1/u_1),t}$.
\end{lemma}

 Table~\ref{tab:main-roadmap}
lists the main results and the sections containing their proofs.
\begin{table}[H]
\centering
\caption{Main results and their proofs.}\label{tab:main-roadmap}
\renewcommand{\arraystretch}{1.12}
\begin{tabular}{@{}>{\raggedright\arraybackslash}p{.53\linewidth}>{\raggedright\arraybackslash}p{.27\linewidth}>{\raggedright\arraybackslash}p{.14\linewidth}@{}}
\hline
\textbf{Topic} & \textbf{Statements} & \textbf{Proofs}\\
\hline
Sufficient conditions for boundedness & Theorems~\ref{thm:dimension-sufficient} and~\ref{thm:refined-sufficient}
 & Section~\ref{sec:sufficiency}\\
Sharpness of the Herz decay exponent & Theorem~\ref{thm:power-sharp} & Section~\ref{sec:power}\\
Sharpness of the Herz summability exponent & Theorem~\ref{thm:critical-sharp} & Section~\ref{sec:critical-sharpness}\\
Dependence on the matrix $\mathcal A_p$ characteristic & Theorems~\ref{thm:quantitative} and~\ref{thm:finite-u-quantitative}
 & Section~\ref{sec:quantitative}\\
\hline
\end{tabular}
\end{table}

\subsection{Sufficient conditions}
For $p>1$, let $\delta$ be an $\mathcal A_p$-dimension of $W$ and
$\widetilde\delta$ an $\mathcal A_{p'}$-dimension of
$\widetilde W:=W^{-1/(p-1)}$. Put
\begin{equation}\label{eq:gamma-data}
 \Delta=\frac\delta p+\frac{\widetilde\delta}{p'}.
\end{equation}

We first give sufficient conditions in terms of the weight dimensions. Define
\begin{equation}\label{eq:gamma}
 \Gamma(u)=
 \begin{cases}
 \Delta,&0<u\leq1,\\[1mm]
 \displaystyle\max\left\{
 \Delta+(n-\max\{\delta,\widetilde\delta\})(1-1/u),\quad
 n-\frac{n-\min\{\delta,\widetilde\delta\}}u\right\},&1<u\leq\infty.
 \end{cases}
\end{equation}
For $0<p\leq1$, define
\begin{equation}\label{eq:gamma-quasi}
 \gamma_\delta(u)=
 \begin{cases}
 \delta/p,&0<u\leq p,\\[1mm]
 n/p-(n-\delta)/u,&p<u\leq\infty.
 \end{cases}
\end{equation}

\begin{theorem}\label{thm:dimension-sufficient}
Let $0<p<\infty$, $0<q\leq\infty$, $\alpha\in\mathbb R$,
$0<u\leq\infty$, and let $m$ be as in Definition~\ref{def:herz}.
Suppose that $W\in \mathcal A_p$ has $\mathcal A_p$-dimension $\delta\in[0,n)$.
Use $\Gamma(u)$ and $\gamma_\delta(u)$ in
\eqref{eq:gamma} and \eqref{eq:gamma-quasi}, respectively.
The following estimates hold for every $\vec f\in\dot B_p^{\alpha,q}(W)$.
\par\smallskip
\noindent$\mathrm{(i)}$ If $1<p<\infty$ and $\widetilde W:=W^{-1/(p-1)}$ has
$\mathcal A_{p'}$-dimension $\widetilde\delta\in[0,n)$, then
\begin{equation*}
 \|T_m\vec f\|_{\dot B_p^{\alpha,q}(W)}
 \lesssim_W\mathcal K_u^{\Gamma(u),1}[m]
              \|\vec f\|_{\dot B_p^{\alpha,q}(W)}.
\end{equation*}

\par\smallskip
\noindent$\mathrm{(ii)}$ If $0<p\leq1$, then
\begin{equation*}
 \|T_m\vec f\|_{\dot B_p^{\alpha,q}(W)}
 \lesssim_W\mathcal K_u^{\gamma_\delta(u),p}[m]
              \|\vec f\|_{\dot B_p^{\alpha,q}(W)}.
\end{equation*}

\end{theorem}

We next use reverse H\"older information. For $1<p<\infty$, assume
\begin{equation}\label{eq:banach-parameters}
 0\leq\delta,\widetilde\delta<n,\qquad 1\leq\rho_1,\rho_2<\infty,\qquad
 \delta\rho_1<n,\qquad\widetilde\delta\rho_2<n.
\end{equation}
With $\Delta$ from \eqref{eq:gamma-data}, define $s_p(u)=\Delta$
for $0<u\leq1$. For $1<u\leq\infty$, define
\begin{equation}\label{eq:S}
 \begin{aligned}
 s_p(u)=n\left(1-\frac1u\right)+\max\Biggl\{&
 \Delta-\max\{\delta\rho_1,\widetilde\delta\rho_2\}
                 \left(1-\frac1u\right),\\
 &\min\{\delta\rho_1,\widetilde\delta\rho_2\}
       \left(\frac1{p\rho_1}+\frac1{p'\rho_2}-1+\frac1u\right),\ 0\Biggr\}.
 \end{aligned}
\end{equation}
For $0<p\leq1$, $0\leq\delta<n$, $1\leq\rho<\infty$ and
$\delta\rho<n$, define
\begin{equation}\label{eq:Sp}
 s_p(u)=
 \begin{cases}
 \delta/p,&0<u\leq p,\\[1mm]
 \displaystyle\frac1p\max\left\{
 \delta+(n-\delta\rho)(1-p/u),\quad n(1-p/u)\right\},&p<u\leq\infty.
 \end{cases}
\end{equation}

\begin{theorem}\label{thm:refined-sufficient}
Let $0<p<\infty$, $0<q\leq\infty$, $\alpha\in\mathbb R$ and
$0<u\leq\infty$, and let $m$ be as in Definition~\ref{def:herz}.
Use $s_p(u)$ as defined in \eqref{eq:S} for $p>1$ and in \eqref{eq:Sp} for $p\leq1$.
\par\smallskip
\noindent$\mathrm{(i)}$ Let $1<p<\infty$ and assume \eqref{eq:banach-parameters}.
Suppose that $W\in\mathcal A_p$ has $\mathcal A_p$-dimension $\delta$,
$\widetilde W:=W^{-1/(p-1)}$ has $\mathcal A_{p'}$-dimension $\widetilde\delta$, and
$W\in\mathrm{RH}_p(\rho_1)$ and
$\widetilde W\in\mathrm{RH}_{p'}(\rho_2)$.
For $0<t\leq1$, the following holds for every
$\vec f\in\dot B_p^{\alpha,q}(W)$:
\begin{equation*}
 \|T_m\vec f\|_{\dot B_p^{\alpha,q}(W)}
 \lesssim_W\mathcal K_u^{s_p(u),t}[m]\|\vec f\|_{\dot B_p^{\alpha,q}(W)}.
\end{equation*}
If $1<u<\infty$ and $s_p(u)>n-n/u$, this estimate holds for every $0<t\leq\infty$.

\par\smallskip
\noindent$\mathrm{(ii)}$ Let $0<p\leq1$, $0\leq\delta<n$, $1\leq\rho<\infty$ and
$\delta\rho<n$. Suppose that $W\in\mathcal A_p$ has $\mathcal A_p$-dimension $\delta$ and satisfies
$W\in\mathrm{RH}_p(\rho)$.
For $0<t\leq p$, the following holds for every
$\vec f\in\dot B_p^{\alpha,q}(W)$:
\begin{equation*}
 \|T_m\vec f\|_{\dot B_p^{\alpha,q}(W)}
 \lesssim_W\mathcal K_u^{s_p(u),t}[m]\|\vec f\|_{\dot B_p^{\alpha,q}(W)}.
\end{equation*}
If $p<u<\infty$ and $s_p(u)>n/p-n/u$, this estimate holds for every $0<t\leq\infty$.

\end{theorem}

Theorem~\ref{thm:refined-sufficient} improves Theorem~\ref{thm:dimension-sufficient}.
Indeed, since $(1-\rho x)_+\leq(1-x)_+$ for $\rho\geq1$ and $x\geq0$,
the variational formula \eqref{eq:annular-variational} and
\eqref{eq:Sp} give
\[
 s_p(u)\leq\Gamma(u),\quad p>1,\qquad
 s_p(u)\leq\gamma_\delta(u),\quad 0<p\leq1.
\]
More precisely,
\[
 s_p(u)\big|_{\rho_1=\rho_2=1}=\Gamma(u),\qquad
 s_p(u)\big|_{\rho=1}=\gamma_\delta(u).
\]
Taking $\rho_1=\rho_2=1$ in \textup{(i)} and $\rho=1$ in \textup{(ii)}
recovers Theorem~\ref{thm:dimension-sufficient}; thus we only prove
Theorem~\ref{thm:refined-sufficient} in Section~\ref{sec:sufficiency}.
The improvement can be strict: for
\begin{equation*}
 n=1,\quad p=u=2,\quad\delta=\frac45,\quad
 \widetilde\delta=\frac15,\quad\rho_1=\frac65,\quad\rho_2=2,
\end{equation*}
one obtains $s_2(2)=17/30<\Gamma(2)=3/5$.

\subsection{Sharp Herz conditions}
The next two theorems give sharpness over the classes of weights with
the prescribed dimensions and reverse H\"older exponents. In each
counterexample, $W,m$ are fixed and, for every $\alpha\in\mathbb R$ and
$0<q\leq\infty$, there is a sequence of nonzero test functions
$\{\vec f_k\}_{k\in\mathbb N}$ such that
\[
 \frac{\|T_m\vec f_k\|_{\dot B_p^{\alpha,q}(W)}}
      {\|\vec f_k\|_{\dot B_p^{\alpha,q}(W)}}\xrightarrow{k\to\infty}\infty.
\]

\begin{theorem}\label{thm:power-sharp}
Let $\alpha\in\mathbb R$, $0<q\leq\infty$ and $0<u\leq\infty$,
and use $s_p(u)$ as defined in
\eqref{eq:S} for $p>1$ and in \eqref{eq:Sp} for $p\leq1$.
\par\smallskip
\noindent$\mathrm{(i)}$ Let $1<p<\infty$ and assume \eqref{eq:banach-parameters} with
$\delta+\widetilde\delta>0$. For every $s<s_p(u)$ and every
$0<t\leq\infty$, there exist a fixed scalar-type matrix weight
$W=wI_N\in\mathcal A_p$ and a fixed
$m\in L^\infty$ such that
\begin{equation*}
 \mathcal K_u^{s,t}[m]<\infty,\qquad
 T_m\text{ is unbounded on }\dot B_p^{\alpha,q}(W).
\end{equation*}
$W$ and $\widetilde W:=W^{-1/(p-1)}$ have smallest $\mathcal A_p$- and
$\mathcal A_{p'}$-dimensions $\delta,\widetilde\delta$, respectively, and satisfy
$W\in\mathrm{RH}_p(\rho_1)$ and
$\widetilde W\in\mathrm{RH}_{p'}(\rho_2)$.

\par\smallskip
\noindent$\mathrm{(ii)}$ Fix $0<p\leq1$, $0\leq\delta<n$, $1\leq\rho<\infty$ and
$\delta\rho<n$. For every $s<s_p(u)$ and $0<t\leq\infty$, there exist
$W=wI_N\in\mathcal A_p$ of smallest $\mathcal A_p$-dimension $\delta$
and $m\in L^\infty(\mathbb R^n)$ such that
\[
 W\in\mathrm{RH}_p(\rho),\qquad \mathcal K_u^{s,t}[m]<\infty,\qquad
 T_m\text{ is unbounded on }\dot B_p^{\alpha,q}(W).
\]
\end{theorem}

\begin{theorem}\label{thm:critical-sharp}
Let $\alpha\in\mathbb R$, $0<q\leq\infty$ and $0<u\leq\infty$,
and use $s_p(u)$ as defined in
\eqref{eq:S} for $p>1$ and in \eqref{eq:Sp} for $p\leq1$.
\par\smallskip
\noindent$\mathrm{(i)}$ Let $1<p<\infty$ and assume \eqref{eq:banach-parameters},
$\delta+\widetilde\delta>0$ and $N\geq2$. Suppose that
\[
 0<u\leq1,\qquad\text{or}\qquad
 1<u\leq\infty\ \text{and}\ s_p(u)=n-n/u.
\]
For every $1<t\leq\infty$, there exist a fixed weight
$W\in\mathcal A_p$ and a fixed bounded symbol $m$ such that
\begin{equation*}
 \mathcal K_u^{s_p(u),t}[m]<\infty,\qquad
 T_m\text{ is unbounded on }\dot B_p^{\alpha,q}(W).
\end{equation*}
$W$ and $\widetilde W:=W^{-1/(p-1)}$ have smallest $\mathcal A_p$- and
$\mathcal A_{p'}$-dimensions $\delta,\widetilde\delta$, respectively, and satisfy
$W\in\mathrm{RH}_p(\rho_1)$ and
$\widetilde W\in\mathrm{RH}_{p'}(\rho_2)$.

\par\smallskip
\noindent$\mathrm{(ii)}$ Let $0<p\leq1$, $0\leq\delta<n$, $1\leq\rho<\infty$ and
$\delta\rho<n$. Suppose that
\[
 0<u\leq p,\qquad\text{or}\qquad
 p<u\leq\infty\ \text{and}\bigl[\delta=0\ \text{or}\ \rho(1-p/u)\geq1\bigr].
\]
For every $p<t\leq\infty$, there exist a fixed scalar-type weight
$W=wI_N\in\mathcal A_p$ of smallest $\mathcal A_p$-dimension $\delta$,
with $W\in\mathrm{RH}_p(\rho)$, and a fixed bounded symbol $m$ such that
\begin{equation*}
 \mathcal K_u^{s_p(u),t}[m]<\infty,\qquad
 T_m\text{ is unbounded on }\dot B_p^{\alpha,q}(W).
\end{equation*}
\end{theorem}

The following corollary identifies the optimal Herz decay exponent over
the full matrix $\mathcal A_p$ class.
\begin{corollary}\label{cor:whole-ap}
Let $0<p<\infty$, $0<q\leq\infty$, $\alpha\in\mathbb R$,
$W\in \mathcal A_p$.
Let $m$ and its Herz quantities be as in Definition~\ref{def:herz}.
The estimates in \textup{(i)} and \textup{(ii)} hold for every
$\vec f\in\dot B_p^{\alpha,q}(W)$.
\par\smallskip
\noindent$\mathrm{(i)}$ If $0<u<\infty$, then
\[
 \|T_m\vec f\|_{\dot B_p^{\alpha,q}(W)}
 \lesssim_W\mathcal K_u^{n/\min\{1,p\},\infty}[m]\|\vec f\|_{\dot B_p^{\alpha,q}(W)}.
\]

\par\smallskip
\noindent$\mathrm{(ii)}$ We have
\[
 \|T_m\vec f\|_{\dot B_p^{\alpha,q}(W)}
 \lesssim_W\mathcal K_\infty^{n/\min\{1,p\},\min\{1,p\}}[m]
             \|\vec f\|_{\dot B_p^{\alpha,q}(W)}.
\]

\par\smallskip
\noindent$\mathrm{(iii)}$ For every $s<n/\min\{1,p\}$ and
$0<u,t\leq\infty$, there exist $W=wI_N\in\mathcal A_p$ and
$m\in L^\infty(\mathbb R^n)$ such that
\[
 \mathcal K_u^{s,t}[m]<\infty,\qquad
 T_m\text{ is unbounded on }\dot B_p^{\alpha,q}(W).
\]

\par\smallskip
\noindent$\mathrm{(iv)}$ For every $\min\{1,p\}<t\leq\infty$,
there exist $W=wI_N\in\mathcal A_p$ and $m\in L^\infty(\mathbb R^n)$ such that
\[
 \mathcal K_\infty^{n/\min\{1,p\},t}[m]<\infty,\qquad
 T_m\text{ is unbounded on }\dot B_p^{\alpha,q}(W).
\]

\end{corollary}

\begin{remark}\label{rem:park}
When $W=I_N$, take $\delta=\widetilde\delta=0$. The exponents in
\eqref{eq:gamma} and \eqref{eq:gamma-quasi} reduce to
\begin{equation*}
 s_0(u)=\begin{cases}0,&0<u\leq\min\{1,p\},\\n/\min\{1,p\}-n/u,&\min\{1,p\}<u\leq\infty.\end{cases}
\end{equation*}
The sufficient Herz condition is $\mathcal K_u^{s_0(u),\min\{1,p\}}[m]<\infty$,
which agrees with the Besov assertion of \cite[Theorem~2.1]{Park} for
$p<\infty$.
\end{remark}

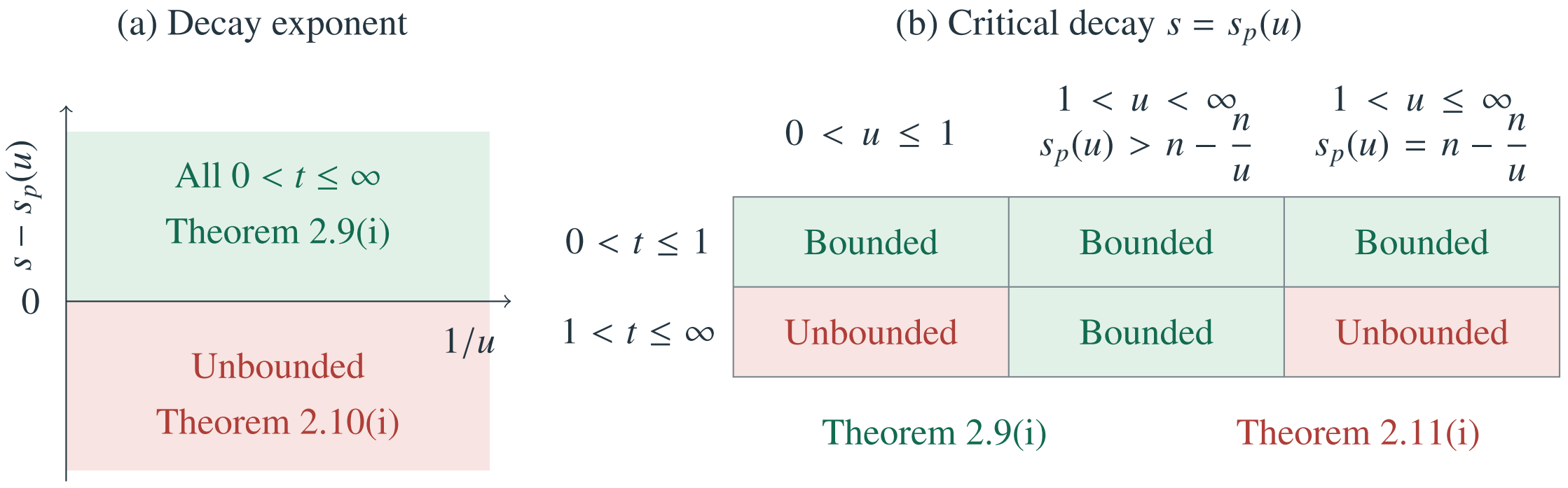
\begin{figure}[H]
\centering
{\small $n,N\in\mathbb N$, $1<p<\infty$, parameters as in \eqref{eq:banach-parameters}.\par}
\medskip
\begin{minipage}[t]{.33\textwidth}
\vspace{0pt}
\centering
\begin{tikzpicture}[x=1cm,y=1cm,font=\footnotesize]
\node[text=herzink] at (2.25,2.6) {(a) Decay exponent};
\fill[herzgoodfill] (.4,0) rectangle (4.4,1.6);
\fill[herzbadfill] (.4,-1.6) rectangle (4.4,0);
\draw[->,draw=herzink] (.4,-1.7)--(.4,1.85);
\draw[->,draw=herzink] (.4,0)--(4.6,0);
\node[rotate=90,text=herzink] at (0,.9) {$s-s_p(u)$};
\node[anchor=east,text=herzink] at (.3,0) {$0$};
\node[anchor=north east,text=herzink] at (4.6,-.1) {$1/u$};
\node[align=center,text=herzgood] at (2.4,.9)
 {All $0<t\leq\infty$\\[3pt]Theorem~\ref*{thm:refined-sufficient}\textup{(i)}};
\node[align=center,text=herzbad] at (2.4,-.9)
 {Unbounded\\[3pt]Theorem~\ref*{thm:power-sharp}\textup{(i)}};
\end{tikzpicture}
\end{minipage}\hfill
\begin{minipage}[t]{.66\textwidth}
\vspace{0pt}
\centering
\begin{tikzpicture}[x=1cm,y=1cm,font=\footnotesize]
\node[text=herzink] at (4.75,2.6) {(b) Critical decay $s=s_p(u)$};
\node[align=center,text width=2.55cm,text=herzink] at (2.6,1.6)
 {$0<u\leq 1$};
\node[align=center,text width=2.55cm,text=herzink] at (5.2,1.6)
 {$1<u<\infty$\\$\displaystyle s_p(u)>n-\frac nu$};
\node[align=center,text width=2.55cm,text=herzink] at (7.8,1.6)
 {$1<u\leq\infty$\\$\displaystyle s_p(u)=n-\frac nu$};
\fill[herzgoodfill] (1.3,-.7) rectangle (9.1,1);
\fill[herzbadfill] (1.3,-.7) rectangle (3.9,.15);
\fill[herzbadfill] (6.5,-.7) rectangle (9.1,.15);
\draw[draw=herzink!60] (1.3,-.7) rectangle (9.1,1);
\draw[draw=herzink!60] (3.9,-.7)--(3.9,1);
\draw[draw=herzink!60] (6.5,-.7)--(6.5,1);
\draw[draw=herzink!60] (1.3,.15)--(9.1,.15);
\node[text width=1.65cm,align=center,text=herzink] at (.4,.575)
 {$0<t\leq 1$};
\node[text width=1.65cm,align=center,text=herzink] at (.4,-.275)
 {$1<t\leq\infty$};
\node[text=herzgood] at (2.6,.575) {Bounded};
\node[text=herzgood] at (5.2,.575) {Bounded};
\node[text=herzgood] at (7.8,.575) {Bounded};
\node[text=herzbad] at (2.6,-.275) {Unbounded};
\node[text=herzgood] at (5.2,-.275) {Bounded};
\node[text=herzbad] at (7.8,-.275) {Unbounded};
\node[align=center,text=herzgood] at (3.2,-1.25)
 {Theorem~\ref*{thm:refined-sufficient}\textup{(i)}};
\node[align=center,text=herzbad] at (7.2,-1.25)
 {Theorem~\ref*{thm:critical-sharp}\textup{(i)}};
\end{tikzpicture}
\end{minipage}

\caption{General parameter regions for $1<p<\infty$.
The weight and its dual satisfy the hypotheses of
Theorem~\ref{thm:refined-sufficient}~\textup{(i)}.
The red region in \textup{(a)} requires $\delta+\widetilde\delta>0$;
the red cells in \textup{(b)} additionally require $N\geq2$.}
\label{fig:herz-banach-regions}
\end{figure}

\begin{figure}[H]
\centering
{\small $n,N\in\mathbb N$, $0<p\leq1$, $0\leq\delta<n$, $1\leq\rho<\infty$, $\delta\rho<n$.\par}
\medskip
\begin{minipage}[t]{.33\textwidth}
\vspace{0pt}
\centering
\begin{tikzpicture}[x=1cm,y=1cm,font=\footnotesize]
\node[text=herzink] at (2.25,2.6) {(a) Decay exponent};
\fill[herzgoodfill] (.4,0) rectangle (4.4,1.6);
\fill[herzbadfill] (.4,-1.6) rectangle (4.4,0);
\draw[->,draw=herzink] (.4,-1.7)--(.4,1.85);
\draw[->,draw=herzink] (.4,0)--(4.6,0);
\node[rotate=90,text=herzink] at (0,.9) {$s-s_p(u)$};
\node[anchor=east,text=herzink] at (.3,0) {$0$};
\node[anchor=north east,text=herzink] at (4.6,-.1) {$1/u$};
\node[align=center,text=herzgood] at (2.4,.9)
 {All $0<t\leq\infty$\\[3pt]Theorem~\ref*{thm:refined-sufficient}\textup{(ii)}};
\node[align=center,text=herzbad] at (2.4,-.9)
 {Unbounded\\[3pt]Theorem~\ref*{thm:power-sharp}\textup{(ii)}};
\end{tikzpicture}
\end{minipage}\hfill
\begin{minipage}[t]{.66\textwidth}
\vspace{0pt}
\centering
\begin{tikzpicture}[x=1cm,y=1cm,font=\footnotesize]
\node[text=herzink] at (4.75,2.6) {(b) Critical decay $s=s_p(u)$};
\node[align=center,text width=2.55cm,text=herzink] at (2.6,1.6)
 {$0<u\leq p$};
\node[align=center,text width=2.55cm,text=herzink] at (5.2,1.6)
 {$p<u<\infty$\\$\displaystyle s_p(u)>\frac np-\frac nu$};
\node[align=center,text width=2.55cm,text=herzink] at (7.8,1.6)
 {$p<u\leq\infty$\\$\displaystyle s_p(u)=\frac np-\frac nu$};
\fill[herzgoodfill] (1.3,-.7) rectangle (9.1,1);
\fill[herzbadfill] (1.3,-.7) rectangle (3.9,.15);
\fill[herzbadfill] (6.5,-.7) rectangle (9.1,.15);
\draw[draw=herzink!60] (1.3,-.7) rectangle (9.1,1);
\draw[draw=herzink!60] (3.9,-.7)--(3.9,1);
\draw[draw=herzink!60] (6.5,-.7)--(6.5,1);
\draw[draw=herzink!60] (1.3,.15)--(9.1,.15);
\node[text width=1.65cm,align=center,text=herzink] at (.4,.575)
 {$0<t\leq p$};
\node[text width=1.65cm,align=center,text=herzink] at (.4,-.275)
 {$p<t\leq\infty$};
\node[text=herzgood] at (2.6,.575) {Bounded};
\node[text=herzgood] at (5.2,.575) {Bounded};
\node[text=herzgood] at (7.8,.575) {Bounded};
\node[text=herzbad] at (2.6,-.275) {Unbounded};
\node[text=herzgood] at (5.2,-.275) {Bounded};
\node[text=herzbad] at (7.8,-.275) {Unbounded};
\node[align=center,text=herzgood] at (3.2,-1.25)
 {Theorem~\ref*{thm:refined-sufficient}\textup{(ii)}};
\node[align=center,text=herzbad] at (7.2,-1.25)
 {Theorem~\ref*{thm:critical-sharp}\textup{(ii)}};
\end{tikzpicture}
\end{minipage}

\caption{General parameter regions for $0<p\leq1$.
The weight has $\mathcal A_p$-dimension $\delta$ and belongs to
$\mathrm{RH}_p(\rho)$, as in Theorem~\ref{thm:refined-sufficient}~\textup{(ii)}.}
\label{fig:herz-quasi-regions}
\end{figure}
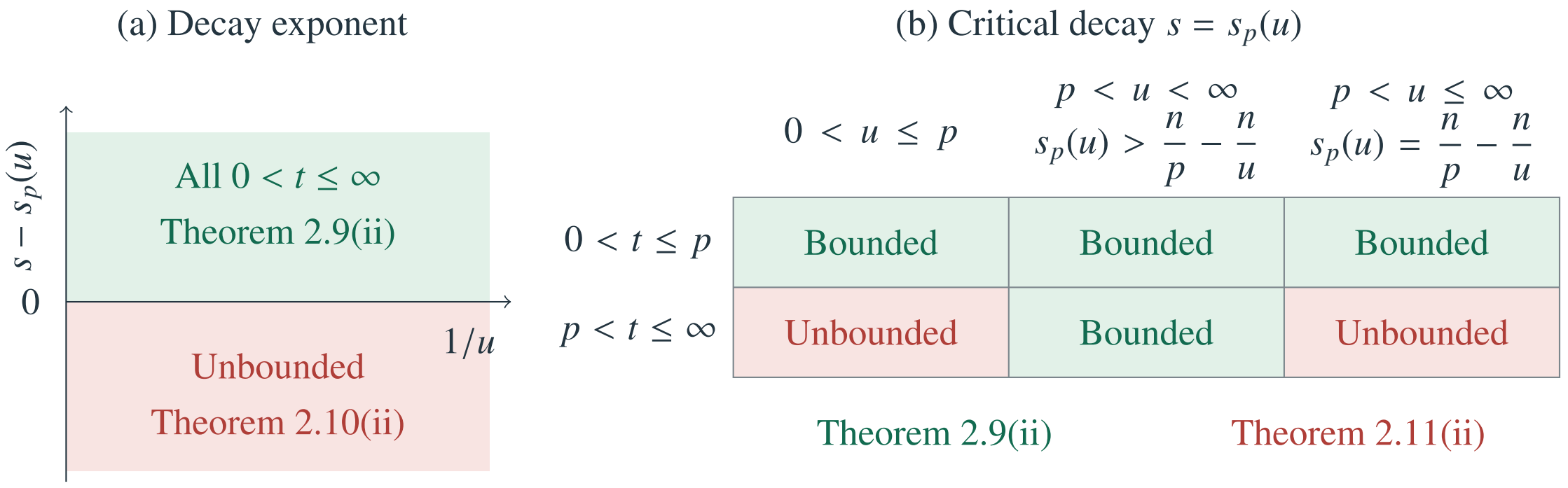

% BEGIN HERZ REGION FIGURES
Figures~\ref{fig:herz-banach-regions} and~\ref{fig:herz-quasi-regions}
summarize Theorems~\ref{thm:refined-sufficient}, \ref{thm:power-sharp}
and~\ref{thm:critical-sharp} for general parameters under their respective
hypotheses. Green denotes boundedness under the finite Herz condition
for every weight in the prescribed class; red denotes a counterexample.
In both figures, the left ordinate is $s-s_p(u)$. The right panels list
the cases at critical decay.

% END HERZ REGION FIGURES

\subsection{Optimal dependence on the weight characteristic}
Throughout this subsection, $\phi$ is the Littlewood--Paley function in
\eqref{eq:resolution} defining the Besov quasi-norm, and $\varphi$ is the
frequency cutoff used in the multiplier Herz quantity \eqref{eq:multiplier-herz}.
For fixed $n,N\in\mathbb N$, $0<p<\infty$, $0<q\leq\infty$,
$\alpha\in\mathbb R$ and
$m\in L^\infty(\mathbb R^n)$, define
\begin{equation}\label{eq:quantitative-phi}
 \Phi_m(A):=
 \sup_{\substack{W\in \mathcal A_p\\{}[W]_{\mathcal A_p}\leq A}}
 \|T_m\|_{\dot B_p^{\alpha,q}(W)\to\dot B_p^{\alpha,q}(W)},
 \qquad A\geq1.
\end{equation}
\begin{theorem}\label{thm:quantitative}
Let $0<p<\infty$, $0<q\leq\infty$, $\alpha\in\mathbb R$ and
$N\in\mathbb N$. Suppose that
$m\in L^\infty(\mathbb R^n)$ satisfies
$\mathcal K_\infty^{n/\min\{1,p\},\min\{1,p\}}[m]<\infty$.
\par\smallskip
\noindent$\mathrm{(i)}$ For every $W\in \mathcal A_p$ and
$\vec f\in\dot B_p^{\alpha,q}(W)$,
\begin{equation}\label{eq:quantitative-upper}
 \|T_m\vec f\|_{\dot B_p^{\alpha,q}(W)}
 \leq C[W]_{\mathcal A_p}^{1/p}\mathcal K_\infty^{n/\min\{1,p\},\min\{1,p\}}[m]
       \|\vec f\|_{\dot B_p^{\alpha,q}(W)},
\end{equation}
where $C$ is independent of $W$ and depends only on
$n,N,p,q,\alpha,\phi,\varphi$.

\par\smallskip
\noindent$\mathrm{(ii)}$ Suppose in addition that $N\geq3$ and that $m$ is not almost
everywhere equal to a constant. There is $c_m>0$, depending on $m$ and
the fixed parameters but independent of $A$,
such that the function in \eqref{eq:quantitative-phi} satisfies
\[
 c_m A^{1/p}\leq\Phi_m(A)
 \leq C\mathcal K_\infty^{n/\min\{1,p\},\min\{1,p\}}[m]A^{1/p},\qquad A\geq2.
\]
\end{theorem}
For finite $u$, the optimal uniform power is $2/p$.
\begin{theorem}\label{thm:finite-u-quantitative}\label{thm:sharp-finite-herz-banach}
Let $0<p<\infty$, $0<u<\infty$, $0<q\leq\infty$, $\alpha\in\mathbb R$
and $N\in\mathbb N$. Use the fixed resolution and $\Phi_m$ in
\eqref{eq:quantitative-phi}.
\par\smallskip
\noindent$\mathrm{(i)}$ If $m\in L^\infty(\mathbb R^n)$ and
$\mathcal K_u^{n/\min\{1,p\},\infty}[m]<\infty$, then
\begin{equation}\label{eq:finite-u-quantitative-upper}
 \|T_m\vec f\|_{\dot B_p^{\alpha,q}(W)}
 \leq C[W]_{\mathcal A_p}^{2/p}
 \mathcal K_u^{n/\min\{1,p\},\infty}[m]\|\vec f\|_{\dot B_p^{\alpha,q}(W)}
\end{equation}
for every $W\in\mathcal A_p$ and $\vec f\in\dot B_p^{\alpha,q}(W)$.
Here $C$ depends only on $n,N,p,q,\alpha,u,\phi,\varphi$.
\par\smallskip
\noindent$\mathrm{(ii)}$ For each $0<p<\infty$, there is a fixed bounded
nonconstant continuous symbol $m$, compactly supported away from zero,
such that
\[
 \mathcal K_u^{n/\min\{1,p\},\infty}[m]<\infty,\qquad 0<u<\infty,
 \qquad \Phi_m(A)\gtrsim A^{2/p}
 \quad\text{for all sufficiently large }A.
\]
The lower bound uses weights $W=wI_N$.
\par\smallskip
\noindent$\mathrm{(iii)}$ If $0<p\leq1$, then for every $0\leq\beta\leq1/p$
there is a fixed bounded nonconstant symbol $m_\beta$, continuous and
compactly supported away from zero, with
$\mathcal K_u^{n/p,\infty}[m_\beta]<\infty$ for every finite $u>0$, such that
\begin{equation}\label{eq:finite-u-fixed-growth}
 \Phi_{m_\beta}(A)\asymp
 \begin{cases}
 A^{2/p-\beta},&0\leq\beta<1/p,\\
 A^{1/p}[\log(e+A)]^{1/p},&\beta=1/p,
 \end{cases}
 \qquad A\longrightarrow\infty.
\end{equation}
Neither $m_\beta$ nor its test function depends on $A$.
\end{theorem}

\section{Proofs of the sufficient conditions}\label{sec:sufficiency}
\subsection{Annular and convolution estimates}\label{subsec:single-scale-estimates}
\begin{definition}\label{def:reducing}
Let $0<p<\infty$, $W\in\mathcal A_p$ and $Q\subset\mathbb R^n$ be a cube.
A positive definite Hermitian matrix $A_Q\in\mathbb C^{N\times N}$ is
called a reducing operator of order $p$ for $W$ on $Q$ if
\begin{equation}\label{eq:reducing-property}
 |A_Q\vec e|\asymp\left(\avint_Q|W^{1/p}(x)\vec e|^p\dd x\right)^{1/p}
 ,\qquad \vec e\in\mathbb C^N,
\end{equation}
where the equivalence constants depend only on $p,N$.
\end{definition}
Such operators exist for every cube $Q$; see \cite[p.~1237]{FR04} for
$0<p\leq1$ and \cite[Proposition~1.2]{Goldberg03} for $p>1$.

The following characterizations are given in
\cite[Lemmas~2.14 and~2.18\textup{(i)}]{BHYY1}.
\begin{lemma}\label{lem:reducing-characteristic}
Let $0<p<\infty$, $W\in\mathcal A_p$, and let $\{A_Q\}_Q$ be
reducing operators of order $p$ for $W$ as in
Definition~\ref{def:reducing}. If $0<p\leq1$, then
\[
 [W]_{\mathcal A_p}^{1/p}\asymp
 \sup_Q\esssup_{x\in Q}\|A_QW^{-1/p}(x)\|.
\]
If $p>1$, let $\widetilde W:=W^{-1/(p-1)}$ and let
$\widetilde A_Q$ be a reducing operator of order $p'=p/(p-1)$ for
$\widetilde W$ on $Q$. Then
\[
 [W]_{\mathcal A_p}^{1/p}\asymp
 \sup_Q\|A_Q\widetilde A_Q\|.
\]
The suprema are taken over all cubes, and the equivalence constants depend
only on $N,p$.
\end{lemma}
For all $p\in(0,\infty)$, we have
\[
 \avint_Q\|A_QW^{-1/p}(x)\|\dd x
 \lesssim_{N,p}[W]_{\mathcal A_p}^{1/p}
 \quad\text{for every cube }Q.
\]
The inverse reducing-operator estimates follow from
\cite[Lemma~5.4]{FR04} for $0<p\leq1$ and
\cite[Lemma~2.14]{BHYY1} for $p>1$.
\begin{lemma}\label{lem:inverse-reducing}
Let $0<p<\infty$, $W\in\mathcal A_p$, and let $A_Q$ be a reducing
operator of order $p$ for $W$ on a cube $Q$. When $p>1$, let
$\widetilde A_Q$ be a reducing operator of order $p'=p/(p-1)$ for
$\widetilde W:=W^{-1/(p-1)}$ on $Q$. For every $\vec e\in\mathbb C^N$,
\begin{equation}\label{eq:inverse-reducing}
 \begin{aligned}
 |A_Q^{-1}\vec e|&\asymp\esssup_{x\in Q}|W^{-1/p}(x)\vec e|,
 &&0<p\leq1,\\
 |A_Q^{-1}\vec e|&\asymp|\widetilde A_Q\vec e|,
 &&p>1.
 \end{aligned}
\end{equation}
The equivalence constants depend only on $N,p,[W]_{\mathcal A_p}$.
\end{lemma}

The following comparison of reducing operators follows from
\cite[Lemma~2.28 and Corollary~2.31]{BHYY1}.
\begin{lemma}\label{lem:comparison}
Let $0<p<\infty$, and let $\{A_Q\}_Q$ be reducing operators of order $p$
for $W\in\mathcal A_p$ as in \eqref{eq:reducing-property}.
Suppose that $W$ has $\mathcal A_p$-dimension $\delta\in[0,n)$ and,
when $p>1$, that $\widetilde W:=W^{-1/(p-1)}$ has $\mathcal A_{p'}$-dimension
$\widetilde\delta\in[0,n)$. For $p>1$, set
$\Delta=\delta/p+\widetilde\delta/p'$. For $0<p\leq1$, interpret
$\widetilde\delta/p'$ as zero and set $\Delta=\delta/p$.
Then, for all cubes $Q,R$,
\begin{equation}\label{eq:reducing-comparison}
 \|A_QA_R^{-1}\|\lesssim
 \max\left\{\left[\frac{\ell(R)}{\ell(Q)}\right]^{\delta/p},
            \left[\frac{\ell(Q)}{\ell(R)}\right]^{\widetilde\delta/p'}\right\}
 \left[1+\frac{|c_Q-c_R|}{\max\{\ell(Q),\ell(R)\}}\right]^\Delta.
\end{equation}
\end{lemma}

Part \textup{(i)} of the next lemma follows from the arguments in the
proofs of \cite[Theorem~3.5 and Corollary~3.9]{FR21}, after modulation
and dilation.

\begin{lemma}\label{lem:single-scale}
Let $0<p<\infty$, $W\in\mathcal A_p$ and $C_0>0$. Choose a sufficiently
small sampling step $h>0$, depending only on $n,C_0$, and put
$Q_{j,k,h}=2^{-j}h(k+[0,1)^n)$, $j\in\mathbb Z$, $k\in\mathbb Z^n$.
\par\smallskip
\noindent$\mathrm{(i)}$ If $\vec g\in(\mathcal S'(\mathbb R^n))^N\cap L^p(W)$ and
$\supp\widehat{\vec g}\subset B(0,C_02^j)$, then
\begin{align}
 \|\vec g\|_{L^p(W)}
 &\asymp\left\|\sum_{k\in\mathbb Z^n} A_{Q_{j,k,h}}\vec g\,\mathbf1_{Q_{j,k,h}}\right\|_{L^p},
 \label{eq:single-scale-average}\\*
 (2^{-j}h)^{n/p}
 \left\|\{A_{Q_{j,k,h}}\vec g(2^{-j}hk)\}_{k\in\mathbb Z^n}\right\|_{\ell^p}
 &\lesssim\|\vec g\|_{L^p(W)}.
 \label{eq:single-scale-samples}
\end{align}

\par\smallskip
\noindent$\mathrm{(ii)}$ Let $s\in\mathbb R$ and $0<u,t\leq\infty$.
If $\kappa\in\mathcal S'(\mathbb R^n)$ satisfies
$\supp\widehat\kappa\subset B(0,C_0)$ and $\|\kappa\|_{K_u^{s,t}}<\infty$, set
$I_l=\{\nu\in\mathbb Z^n:h(\nu+[0,1]^n)\cap B_l\ne\varnothing\}$,
$l\geq0$. Then
\begin{equation}\label{eq:kernel-sampling}
 \left\|\left\{2^{ls}
 \left\|\left\{\sup_{x\in h(\nu+[0,1]^n)}|\kappa(x)|\right\}_{\nu\in I_l}\right\|_{\ell^u}
                 \right\}_{l\geq0}\right\|_{\ell^t}
 \lesssim\|\kappa\|_{K_u^{s,t}}.
\end{equation}

The constants are independent of $j$ and remain unchanged when $W$
is replaced by $W(\lambda\cdot)$, $\lambda>0$.
\end{lemma}
\begin{proof}[Proof of \textup{(ii)}]
Fix $s\in\mathbb R$ and $0<u,t\leq\infty$.
First let $u<\infty$, and choose $M>n+|su|+2$.
By the scalar bandlimited submean inequality
\cite[proof of Theorem~2.4]{FR21}, we have
\begin{equation}\label{eq:submean}
 |\kappa(x)|^u\lesssim_M\int_{\mathbb R^n}
 (1+|x-y|)^{-M}|\kappa(y)|^u\dd y.
\end{equation}
Taking the supremum over $x\in h(\nu+[0,1]^n)$ in
\eqref{eq:submean}, we obtain
\[
 \sup_{x\in h(\nu+[0,1]^n)}|\kappa(x)|^u\lesssim\int_{\mathbb R^n}
       (1+|h\nu-y|)^{-M}|\kappa(y)|^u\dd y.
\]
Since $M>n$, we have
\[
 \sup_{y\in\mathbb R^n}\sum_{\nu\in\mathbb Z^n}
 (1+|h\nu-y|)^{-M}\lesssim1.
\]
If $|k-l|>C$ for a sufficiently large fixed $C>0$, then
$|h\nu-y|\asymp2^{\max\{k,l\}}$ for $\nu\in I_l$ and $y\in B_k$.
Using $\#I_l\lesssim2^{ln}$, we obtain
\[
 \sup_{y\in B_k}\sum_{\nu\in I_l}(1+|h\nu-y|)^{-M}
 \lesssim
 \begin{cases}
 1,&|k-l|\leq C,\\
 2^{-l(M-n)},&l\geq k+C,\\
 2^{ln-kM},&k\geq l+C.
 \end{cases}
\]
Thus,
\[
 \begin{split}
 2^{lsu}\sum_{\nu\in I_l}\sup_{x\in h(\nu+[0,1]^n)}|\kappa(x)|^u
 &\lesssim\sum_{k=0}^{\infty}\int_{B_k}|\kappa(y)|^u\dd y\,
       2^{lsu}\sup_{y\in B_k}
       \sum_{\nu\in I_l}(1+|h\nu-y|)^{-M}\\
 &\lesssim\sum_{k=0}^{\infty}2^{-\varepsilon|l-k|}
       \bigl(2^{ks}\|\kappa\|_{L^u(B_k)}\bigr)^u
 \end{split}
\]
for some $\varepsilon>0$. Using Young's inequality for $t/u\geq1$
and the $t/u$-triangle inequality for $t/u<1$, we obtain
\[
 \left\|\left\{2^{lsu}\sum_{\nu\in I_l}\sup_{x\in h(\nu+[0,1]^n)}|\kappa(x)|^u\right\}_{l\geq0}
       \right\|_{\ell^{t/u}}
 \lesssim\left\|\left\{\bigl(2^{ks}\|\kappa\|_{L^u(B_k)}\bigr)^u
             \right\}_{k\geq0}\right\|_{\ell^{t/u}}
 =\|\kappa\|_{K_u^{s,t}}^u.
\]
This proves \eqref{eq:kernel-sampling} for $u<\infty$.
For $u=\infty$, we have
\[
 2^{ls}\sup_{\nu\in I_l}\sup_{x\in h(\nu+[0,1]^n)}|\kappa(x)|
 \lesssim_s\max_{\substack{k\geq0\\|k-l|\leq C}}
       2^{ks}\|\kappa\|_{L^\infty(B_k)}.
\]
Taking the $\ell^t$ quasi-norm over $l\geq0$, we obtain
\[
 \left\|\left\{2^{ls}\sup_{\nu\in I_l}\sup_{x\in h(\nu+[0,1]^n)}|\kappa(x)|
       \right\}_{l\geq0}\right\|_{\ell^t}
 \lesssim\|\kappa\|_{K_\infty^{s,t}},\qquad0<t\leq\infty.\qedhere
\]
\end{proof}

Let $Q_{0,k}=k+[0,1)^n$, $k\in\mathbb Z^n$.
The next lemma combines the comparison estimates of Bu et al.
in Lemma~\ref{lem:comparison} with the directional
reverse H\"older inequalities to obtain summability estimates.
The proof also uses the reducing-operator argument in
\cite[Lemmas~3.2 and~3.3]{FR21} with the exponents in
\eqref{eq:directional-rh}.

\begin{lemma}\label{lem:coarse-moments}
Let $0<p<\infty$, $W\in\mathcal A_p$, and let $\{A_Q\}_Q$ be reducing
operators of order $p$ for $W$. Let $P\subset\mathbb R^n$ be a cube
with $\ell(P)\geq1$. Let $Q_{0,k}=k+[0,1)^n$, $k\in\mathbb Z^n$.
Suppose that $W$ has $\mathcal A_p$-dimension $\delta\geq0$ and,
when $p>1$, that $\widetilde W:=W^{-1/(p-1)}$ has
$\mathcal A_{p'}$-dimension $\widetilde\delta\geq0$.
\par\smallskip
\noindent$\mathrm{(i)}$ If $1<p<\infty$, $1\leq\rho_1,\rho_2<\infty$,
$W\in\mathrm{RH}_p(\rho_1)$ and
$\widetilde W\in\mathrm{RH}_{p'}(\rho_2)$, then
\begin{equation}\label{eq:BC-moments}
 \sum_{Q_{0,k}\subset P}\|A_{Q_{0,k}}A_P^{-1}\|^{p\rho_1}\lesssim |P|,\qquad
 \sum_{Q_{0,k}\subset P}\|A_PA_{Q_{0,k}}^{-1}\|^{p'\rho_2}\lesssim |P|.
\end{equation}
Consequently, for $0\leq a\leq1/p$ and $0\leq b\leq1/p'$ (with $1/0=\infty$),
\begin{equation}\label{eq:BC-interpolation}
 \begin{gathered}
\begin{aligned}
 \left\|\left\{\|A_{Q_{0,k}}A_P^{-1}\|\right\}_{Q_{0,k}\subset P}\right\|_{\ell^{1/a}}
 &\lesssim\ell(P)^{na+(\delta/p)(1-p\rho_1a)_+},
\end{aligned}\\
\text{and}\\
\begin{aligned} \left\|\left\{\|A_PA_{Q_{0,k}}^{-1}\|\right\}_{Q_{0,k}\subset P}\right\|_{\ell^{1/b}}
 &\lesssim\ell(P)^{nb+(\widetilde\delta/p')(1-p'\rho_2b)_+}.
\end{aligned}
\end{gathered}
\end{equation}

\par\smallskip
\noindent$\mathrm{(ii)}$ If $0<p\leq1$, $1\leq\rho<\infty$ and
$W\in\mathrm{RH}_p(\rho)$, then
\[
 \sum_{Q_{0,k}\subset P}\|A_{Q_{0,k}}A_P^{-1}\|^{p\rho}\lesssim|P|.
\]
In particular, for $1\leq v\leq\infty$,
\begin{equation}\label{eq:quasi-moment}
 \left\|\left\{\|A_{Q_{0,k}}A_P^{-1}\|^p\right\}_{Q_{0,k}\subset P}\right\|_{\ell^v}
 \lesssim\ell(P)^{n/v+\delta(1-\rho/v)_+}.
\end{equation}

\end{lemma}
\begin{proof}
\noindent$\mathrm{(i)}$
Apply \eqref{eq:directional-rh}, with exponent $\rho_1\geq1$, to the
columns of $A_P^{-1}$. Using the reducing property and Jensen's
inequality, we obtain
\begin{equation*}
 \begin{split}
 \sum_{Q_{0,k}\subset P}\|A_{Q_{0,k}}A_P^{-1}\|^{p\rho_1}
 &\lesssim\sum_{Q_{0,k}\subset P}
   \left(\avint_{Q_{0,k}}\|W^{1/p}(x)A_P^{-1}\|^p\dd x\right)^{\rho_1}\\
 &\leq\int_P\|W^{1/p}(x)A_P^{-1}\|^{p\rho_1}\dd x\\
 &\lesssim |P|\left(\avint_P\|W^{1/p}(x)A_P^{-1}\|^p\dd x\right)^{\rho_1}
 \lesssim |P|.
 \end{split}
\end{equation*}
Using the self-adjointness of the reducing
operators and \eqref{eq:inverse-reducing}, we have
\[
 \begin{aligned}
 \|A_PA_{Q_{0,k}}^{-1}\|&=\|A_{Q_{0,k}}^{-1}A_P\|
          \lesssim\|\widetilde A_{Q_{0,k}}A_P\|,\\
 \sum_{Q_{0,k}\subset P}\|A_PA_{Q_{0,k}}^{-1}\|^{p'\rho_2}
 &\lesssim\int_P\|\widetilde W^{1/p'}(x)A_P\|^{p'\rho_2}\dd x.
 \end{aligned}
\]
Apply \eqref{eq:directional-rh} to the columns of $A_P$ for
$\widetilde W$, with exponent $\rho_2\geq1$. Since
$|\widetilde A_P\vec e|\asymp|A_P^{-1}\vec e|$ by \eqref{eq:inverse-reducing},
\[
 \int_P\|\widetilde W^{1/p'}(x)A_P\|^{p'\rho_2}\dd x
 \lesssim |P|\left(\avint_P
       \|\widetilde W^{1/p'}(x)A_P\|^{p'}\dd x\right)^{\rho_2}
 \lesssim |P|\|\widetilde A_PA_P\|^{p'\rho_2}\lesssim|P|.
\]
Combining Lemma~\ref{lem:comparison} with \eqref{eq:BC-moments} by interpolation for
$v\geq p\rho_1$, and applying H\"older's inequality for
$0<v<p\rho_1$, we obtain
\[
 \begin{split}
 \left\|\left\{\|A_{Q_{0,k}}A_P^{-1}\|\right\}_{Q_{0,k}\subset P}\right\|_{\ell^v}
 &\lesssim
 \begin{cases}
 (\ell(P)^{\delta/p})^{1-p\rho_1/v}|P|^{1/v},&p\rho_1\leq v\leq\infty,\\
 \bigl(\#\{k:Q_{0,k}\subset P\}\bigr)^{1/v-1/(p\rho_1)}|P|^{1/(p\rho_1)},&0<v<p\rho_1,
 \end{cases}\\
 &\lesssim\ell(P)^{n/v+(\delta/p)(1-p\rho_1/v)_+}.
 \end{split}
\]
Similarly, we have
\[
 \begin{aligned}
 \left\|\left\{\|A_PA_{Q_{0,k}}^{-1}\|\right\}_{Q_{0,k}\subset P}\right\|_{\ell^v}
 &\lesssim
 \begin{cases}
 \ell(P)^{(\widetilde\delta/p')(1-p'\rho_2/v)}|P|^{1/v},&p'\rho_2\leq v\leq\infty,\\
 \bigl(\#\{k:Q_{0,k}\subset P\}\bigr)^{1/v-1/(p'\rho_2)}|P|^{1/(p'\rho_2)},&0<v<p'\rho_2,
 \end{cases}\\
 &\lesssim\ell(P)^{n/v+(\widetilde\delta/p')(1-p'\rho_2/v)_+}.
 \end{aligned}
\]
Taking $v=1/a$ and $v=1/b$, respectively, we obtain \eqref{eq:BC-interpolation}.

\par\medskip
\noindent$\mathrm{(ii)}$ The same argument as in the first estimate
of \textup{(i)}, with $\rho_1$ replaced by $\rho$, gives
\[
 \sum_{Q_{0,k}\subset P}
 \|A_{Q_{0,k}}A_P^{-1}\|^{p\rho}\lesssim|P|.
\]
Combining this sum estimate with Lemma~\ref{lem:comparison} by
interpolation for $v\geq\rho$ and H\"older's inequality for
$1\leq v<\rho$, we obtain
\[
 \begin{split}
 \left\|\left\{\|A_{Q_{0,k}}A_P^{-1}\|^p\right\}_{Q_{0,k}\subset P}\right\|_{\ell^v}
 &\lesssim
 \begin{cases}
 (\ell(P)^\delta)^{1-\rho/v}|P|^{1/v},&\rho\leq v\leq\infty,\\
 \bigl(\#\{k:Q_{0,k}\subset P\}\bigr)^{1/v-1/\rho}|P|^{1/\rho},&1\leq v<\rho,
 \end{cases}\\
 &\lesssim\ell(P)^{n/v+\delta(1-\rho/v)_+}.\qedhere
 \end{split}
\]
\end{proof}

\begin{proposition}\label{prop:annular}
Let $0<p<\infty$, $0<u\leq\infty$, and $W\in\mathcal A_p$, and let
$\{A_Q\}_Q$ be reducing operators of order $p$ for $W$.
Let $Q_{0,k}=k+[0,1)^n$ for $k\in\mathbb Z^n$.
Given $L\geq1$ and $C_1>0$, let $c=\{c_\nu\}_{\nu\in\mathbb Z^n}$
be a scalar sequence supported in $\{\nu\in\mathbb Z^n:|\nu|\leq C_1L\}$
and let $\vec v=\{\vec v_k\}_{k\in\mathbb Z^n}\in(\ell^p(\mathbb Z^n))^N$.
Use $s_p(u)$ as defined in \eqref{eq:S} for $p>1$ and in \eqref{eq:Sp} for $p\leq1$.
\par\smallskip
\noindent$\mathrm{(i)}$ Let $1<p<\infty$. Under \eqref{eq:banach-parameters}, if
$W$ has $\mathcal A_p$-dimension $\delta$,
$\widetilde W:=W^{-1/(p-1)}$ has $\mathcal A_{p'}$-dimension $\widetilde\delta$, and
$W\in\mathrm{RH}_p(\rho_1)$ and
$\widetilde W\in\mathrm{RH}_{p'}(\rho_2)$, then
\begin{equation*}
 \left(\sum_{k\in\mathbb Z^n}\left(\sum_{\nu\in\mathbb Z^n}|c_\nu|\,\bigl|A_{Q_{0,k}}A_{Q_{0,k-\nu}}^{-1}\vec v_{k-\nu}\bigr|\right)^p\right)^{1/p}
 \lesssim L^{s_p(u)}\|c\|_{\ell^u}\|\vec v\|_{\ell^p}.
\end{equation*}

\par\smallskip
\noindent$\mathrm{(ii)}$ If $0<p\leq1$, $0\leq\delta<n$, $1\leq\rho<\infty$,
$\delta\rho<n$, and $W$ has $\mathcal A_p$-dimension $\delta$ and satisfies
$W\in\mathrm{RH}_p(\rho)$, then
\begin{equation*}
 \left(\sum_{k\in\mathbb Z^n}\left(\sum_{\nu\in\mathbb Z^n}|c_\nu|\,\bigl|A_{Q_{0,k}}A_{Q_{0,k-\nu}}^{-1}\vec v_{k-\nu}\bigr|\right)^p\right)^{1/p}
 \lesssim L^{s_p(u)}\|c\|_{\ell^u}\|\vec v\|_{\ell^p}.
\end{equation*}

\end{proposition}
\begin{proof}
We partition $\mathbb Z^n$ into the blocks
\[
 \mathbb Z^n=\bigsqcup_{\mu\in\mathbb Z^n}\mathcal I_\mu,
 \qquad
 \mathcal I_\mu:=\lceil L\rceil\mu+\{0,\ldots,\lceil L\rceil-1\}^n.
\]
Here $\bigsqcup$ denotes a disjoint union: every $k\in\mathbb Z^n$
belongs to exactly one $\mathcal I_\mu$.
Choose $P_\mu$ containing every $Q_{0,k}$ for
$k\in\mathcal I_\mu$ and every $Q_{0,k-\nu}$ with
$k\in\mathcal I_\mu$, $|\nu|\leq C_1L$, such that
\[
 \ell(P_\mu)\asymp L,\qquad
 \sum_{\mu\in\mathbb Z^n}\mathbf1_{P_\mu}\lesssim1.
\]
Fix $\mu$.
For $Q_{0,k},Q_{0,l}\subset P_\mu$, we have
\begin{equation}\label{eq:factorization}
 |A_{Q_{0,k}}A_{Q_{0,l}}^{-1}\vec v_l|
 \leq\|A_{Q_{0,k}}A_{P_\mu}^{-1}\|\,\|A_{P_\mu}A_{Q_{0,l}}^{-1}\|\,|\vec v_l|.
\end{equation}

\par\medskip
\noindent$\mathrm{(i)}$ Let $p>1$ and $1\leq u\leq\infty$. Choose
\begin{equation}\label{eq:holder-parameters}
 a+b=1-\frac1u,\qquad0\leq a\leq\frac1p,\qquad0\leq b\leq\frac1{p'}.
\end{equation}
Define $v_1,v_2\in[1,\infty]$ by
\[
 \frac1{v_1}=\frac1p+b,\qquad \frac1{v_2}=\frac1p-a.
\]
Then we have
\[
 \frac1p=a+\frac1{v_2},\qquad
 1+\frac1{v_2}=\frac1u+\frac1{v_1}.
\]
Using \eqref{eq:factorization} and applying H\"older's, Young's and
H\"older's inequalities successively, we obtain
\begin{equation*}
 \begin{split}
 &\left(\sum_{k\in\mathcal I_\mu}\left(\sum_{\nu\in\mathbb Z^n}|c_\nu|\,\bigl|A_{Q_{0,k}}A_{Q_{0,k-\nu}}^{-1}\vec v_{k-\nu}\bigr|\right)^p\right)^{1/p}\\
 &\leq\left\|\left\{\|A_{Q_{0,k}}A_{P_\mu}^{-1}\|\right\}_{Q_{0,k}\subset P_\mu}\right\|_{\ell^{1/a}}\\
 &\quad\times\left\|\left\{
       \sum_{Q_{0,l}\subset P_\mu}|c_{k-l}|\,\|A_{P_\mu}A_{Q_{0,l}}^{-1}\|\,|\vec v_l|
                    \right\}_{k\in\mathcal I_\mu}\right\|_{\ell^{v_2}}\\
 &\leq\left\|\left\{\|A_{Q_{0,k}}A_{P_\mu}^{-1}\|\right\}_{Q_{0,k}\subset P_\mu}\right\|_{\ell^{1/a}}
       \|c\|_{\ell^u}
       \left\|\left\{\|A_{P_\mu}A_{Q_{0,k}}^{-1}\|\,|\vec v_k|
                    \right\}_{Q_{0,k}\subset P_\mu}\right\|_{\ell^{v_1}}\\
 &\leq\left\|\left\{\|A_{Q_{0,k}}A_{P_\mu}^{-1}\|\right\}_{Q_{0,k}\subset P_\mu}\right\|_{\ell^{1/a}}
       \left\|\left\{\|A_{P_\mu}A_{Q_{0,k}}^{-1}\|\right\}_{Q_{0,k}\subset P_\mu}\right\|_{\ell^{1/b}}\|c\|_{\ell^u}\left(\sum_{Q_{0,k}\subset P_\mu}|\vec v_k|^p\right)^{1/p}.
 \end{split}
\end{equation*}
Using \eqref{eq:BC-interpolation} and $\ell(P_\mu)\asymp L$, we have
\[
 \begin{aligned}
 \left\|\left\{\|A_{Q_{0,k}}A_{P_\mu}^{-1}\|\right\}_{Q_{0,k}\subset P_\mu}\right\|_{\ell^{1/a}}
 &\lesssim L^{na+(\delta/p)(1-p\rho_1a)_+},
\end{aligned}\]
and
\[
\begin{aligned} \left\|\left\{\|A_{P_\mu}A_{Q_{0,k}}^{-1}\|\right\}_{Q_{0,k}\subset P_\mu}\right\|_{\ell^{1/b}}
 &\lesssim L^{nb+(\widetilde\delta/p')(1-p'\rho_2b)_+}.
\end{aligned}
\]
Substituting these estimates and using $a+b=1-1/u$, we obtain
\[
 \begin{split}
 & \left(\sum_{k\in\mathcal I_\mu}\left(\sum_{\nu\in\mathbb Z^n}|c_\nu|\,\bigl|A_{Q_{0,k}}A_{Q_{0,k-\nu}}^{-1}\vec v_{k-\nu}\bigr|\right)^p\right)^{1/p}\\
 &\lesssim L^{n(1-1/u)+(\delta/p)(1-p\rho_1a)_+
                    +(\widetilde\delta/p')(1-p'\rho_2b)_+}
       \|c\|_{\ell^u}
       \left(\sum_{Q_{0,k}\subset P_\mu}|\vec v_k|^p\right)^{1/p}.
 \end{split}
\]
Minimizing the power of $L$ over the parameters in
\eqref{eq:holder-parameters}, we obtain
\begin{equation}\label{eq:annular-variational}
 n(1-1/u)+\min_{\substack{a+b=1-\frac1u\\0\leq a\leq1/p,\ 0\leq b\leq1/p'}}
 \left\{\frac\delta p(1-p\rho_1a)_+
       +\frac{\widetilde\delta}{p'}(1-p'\rho_2b)_+\right\}.
\end{equation}
To evaluate it, suppose $\delta\rho_1\geq\widetilde\delta\rho_2$.
Since $a+b=1-1/u$, the expression in braces satisfies
\[
 \begin{split}
 \frac\delta p(1-p\rho_1a)_++\frac{\widetilde\delta}{p'}(1-p'\rho_2b)_+
 &\geq\Delta-\delta\rho_1a-\widetilde\delta\rho_2b
 \geq\Delta-\delta\rho_1(1-1/u),\\
 \frac\delta p(1-p\rho_1a)_++\frac{\widetilde\delta}{p'}(1-p'\rho_2b)_+
 &\geq\widetilde\delta\rho_2\left[
       \left(\frac1{p\rho_1}-a\right)_+
       +\left(\frac1{p'\rho_2}-b\right)_+\right]\\
 &\geq\widetilde\delta\rho_2\left(\frac1{p\rho_1}+\frac1{p'\rho_2}-1+\frac1u\right).
 \end{split}
\]
Choose $b=1-1/u-a$ and
\[
 a=
 \begin{cases}
 1-\frac1u,&1-\frac1u\leq\frac1{p\rho_1},\\
 \frac1{p\rho_1},&\frac1{p\rho_1}\leq 1-\frac1u\leq\frac1{p\rho_1}+\frac1{p'\rho_2},\\
 \min\{1/p,1-\frac1u-\frac1{p'\rho_2}\},&\frac1{p\rho_1}+\frac1{p'\rho_2}\leq 1-\frac1u.
 \end{cases}
\]
These pairs satisfy \eqref{eq:holder-parameters} and attain the lower
bounds. Thus the minimum in \eqref{eq:annular-variational} is
\begin{equation*}
 \begin{cases}
 \Delta-\delta\rho_1(1-1/u),&1-\frac1u\leq\frac1{p\rho_1},\\
 \widetilde\delta\rho_2(\frac1{p\rho_1}+\frac1{p'\rho_2}-1+\frac1u),
                         &\frac1{p\rho_1}\leq 1-\frac1u\leq\frac1{p\rho_1}+\frac1{p'\rho_2},\\
 0,&\frac1{p\rho_1}+\frac1{p'\rho_2}\leq 1-\frac1u.
 \end{cases}
\end{equation*}
If $\widetilde\delta\rho_2\geq\delta\rho_1$, interchange
$(\delta,p,\rho_1,a)$ and $(\widetilde\delta,p',\rho_2,b)$ in this calculation.
Adding $n(1-1/u)$, we obtain \eqref{eq:S}. Sum over $\mu\in\mathbb Z^n$ and
use the bounded overlap of $P_\mu$ to obtain
\[
 \begin{split}
 \sum_{k\in\mathbb Z^n}\left(\sum_{\nu\in\mathbb Z^n}|c_\nu|\,\bigl|A_{Q_{0,k}}A_{Q_{0,k-\nu}}^{-1}\vec v_{k-\nu}\bigr|\right)^p
 &=\sum_{\mu\in\mathbb Z^n}\sum_{k\in\mathcal I_\mu}\left(\sum_{\nu\in\mathbb Z^n}|c_\nu|\,\bigl|A_{Q_{0,k}}A_{Q_{0,k-\nu}}^{-1}\vec v_{k-\nu}\bigr|\right)^p\\
 &\lesssim L^{p s_p(u)}\|c\|_{\ell^u}^p
       \sum_{\mu\in\mathbb Z^n}\sum_{Q_{0,k}\subset P_\mu}|\vec v_k|^p
 \lesssim L^{p s_p(u)}\|c\|_{\ell^u}^p\|\vec v\|_{\ell^p}^p.
 \end{split}
\]
If $u<1$, use the $u=1$ estimate and
$\|c\|_{\ell^1}\leq\|c\|_{\ell^u}$.

\par\medskip
\noindent$\mathrm{(ii)}$ Let $0<p\leq1$ and $u>p$. Put $\zeta=1-p/u>0$. Take $p$th powers in
\eqref{eq:factorization} before summing and use
$\|A_{P_\mu}A_{Q_{0,l}}^{-1}\|\lesssim1$.
By H\"older's inequality, we obtain
\[
 \begin{split}
 \sum_{k\in\mathcal I_\mu}\left(\sum_{\nu\in\mathbb Z^n}|c_\nu|\,\bigl|A_{Q_{0,k}}A_{Q_{0,k-\nu}}^{-1}\vec v_{k-\nu}\bigr|\right)^p
 &\lesssim\sum_{Q_{0,l}\subset P_\mu}|\vec v_l|^p
       \sum_{k\in\mathcal I_\mu}|c_{k-l}|^p\|A_{Q_{0,k}}A_{P_\mu}^{-1}\|^p\\
 &\leq\sum_{Q_{0,l}\subset P_\mu}|\vec v_l|^p
       \|\{c_{k-l}\}_{k\in\mathcal I_\mu}\|_{\ell^u}^p
       \left\|\left\{\|A_{Q_{0,k}}A_{P_\mu}^{-1}\|^p\right\}_{k\in\mathcal I_\mu}\right\|_{\ell^{1/\zeta}}\\
 &\leq\|c\|_{\ell^u}^p
       \left\|\left\{\|A_{Q_{0,k}}A_{P_\mu}^{-1}\|^p\right\}_{Q_{0,k}\subset P_\mu}\right\|_{\ell^{1/\zeta}}
       \|\{\vec v_l\}_{Q_{0,l}\subset P_\mu}\|_{\ell^p}^p.
 \end{split}
\]
Using \eqref{eq:quasi-moment} and $\ell(P_\mu)\asymp L$, we obtain
\[
 \left\|\left\{\|A_{Q_{0,k}}A_{P_\mu}^{-1}\|^p\right\}_{Q_{0,k}\subset P_\mu}\right\|_{\ell^{1/\zeta}}
 \lesssim\ell(P_\mu)^{n\zeta+\delta(1-\rho\zeta)_+}
 \lesssim L^{p s_p(u)}.
\]
Summing over $\mu\in\mathbb Z^n$, we obtain
\[
 \sum_{k\in\mathbb Z^n}\left(\sum_{\nu\in\mathbb Z^n}|c_\nu|\,\bigl|A_{Q_{0,k}}A_{Q_{0,k-\nu}}^{-1}\vec v_{k-\nu}\bigr|\right)^p
 \lesssim L^{p s_p(u)}\|c\|_{\ell^u}^p
 \sum_{\mu\in\mathbb Z^n}\sum_{Q_{0,l}\subset P_\mu}|\vec v_l|^p
 \lesssim L^{p s_p(u)}\|c\|_{\ell^u}^p\|\vec v\|_{\ell^p}^p.
\]
If $u\leq p$, then $s_p(u)=\delta/p$. Using
\eqref{eq:reducing-comparison}, we obtain
\[
 \begin{split}
 \sum_{k\in\mathbb Z^n}\left(\sum_{\nu\in\mathbb Z^n}|c_\nu|\,\bigl|A_{Q_{0,k}}A_{Q_{0,k-\nu}}^{-1}\vec v_{k-\nu}\bigr|\right)^p
 &\lesssim L^\delta\sum_{k,\nu\in\mathbb Z^n}
       |c_\nu|^p|\vec v_{k-\nu}|^p\\
 &=L^\delta\|c\|_{\ell^p}^p\|\vec v\|_{\ell^p}^p
 \leq L^\delta\|c\|_{\ell^u}^p\|\vec v\|_{\ell^p}^p.\qedhere
 \end{split}
\]
\end{proof}

We use the sampling formula of \cite[Lemma~3.15]{BHYY1}, in the Fourier
normalization of this paper. See also \cite[proof of Theorem~2.4]{FR21}.
\begin{lemma}\label{lem:oversampling}
Suppose that $f\in\mathcal S'(\mathbb R^n)$ and
$\gamma\in\mathcal S(\mathbb R^n)$ satisfy
$\widehat\gamma=1$ on a neighborhood of $\supp\widehat f$ and
$\supp\widehat\gamma\subset B(0,1/(2h))$ for $h>0$. Then, for every $x,z\in\mathbb R^n$,
\[
 f(x)=h^n\sum_{k\in\mathbb Z^n}f(hk+z)\gamma(x-hk-z)
 \quad\text{pointwise}.
\]
\end{lemma}

We now combine the lattice estimates with Lemma~\ref{lem:oversampling}
to obtain the following convolution estimate.
\begin{lemma}\label{lem:bandlimited-convolution}
Let $0<p<\infty$, $0<u\leq\infty$ and $C_0>0$.
For $p>1$, assume \eqref{eq:banach-parameters} and that
$W\in\mathcal A_p$ has $\mathcal A_p$-dimension $\delta$,
$\widetilde W:=W^{-1/(p-1)}$ has $\mathcal A_{p'}$-dimension $\widetilde\delta$, and
$W\in\mathrm{RH}_p(\rho_1)$ and
$\widetilde W\in\mathrm{RH}_{p'}(\rho_2)$.
For $p\leq1$, assume $0\leq\delta<n$, $1\leq\rho<\infty$, $\delta\rho<n$,
and that $W\in\mathcal A_p$ has $\mathcal A_p$-dimension $\delta$ and satisfies
$W\in\mathrm{RH}_p(\rho)$.
Use $s_p(u)$ as defined in \eqref{eq:S} for $p>1$ and \eqref{eq:Sp} for $p\leq1$.
Let $\kappa:\mathbb R^n\to\mathbb C$ be bounded, with
$\supp\widehat\kappa\subset B(0,C_0)$
and $\|\kappa\|_{K_u^{s_p(u),\min\{1,p\}}}<\infty$.
If $\vec g\in(\mathcal S(\mathbb R^n))^N$ and
$\supp\widehat{\vec g}\subset B(0,C_0)$, then
\begin{equation}\label{eq:bandlimited-convolution}
 \|\kappa*\vec g\|_{L^p(W)}
 \lesssim_W\|\kappa\|_{K_u^{s_p(u),\min\{1,p\}}}\|\vec g\|_{L^p(W)}.
\end{equation}
The estimate extends to $\vec g\in(\mathcal S'(\mathbb R^n))^N$
with the same Fourier support and finite $L^p(W)$ quasi-norm.
The implicit constant in \eqref{eq:bandlimited-convolution} is uniform for $W(\lambda\cdot)$ with $\lambda>0$.
\end{lemma}

\begin{proof}
First suppose that $\kappa,\vec g$ are Schwartz functions.
Fix $h>0$ small enough for Lemma~\ref{lem:single-scale} and
$h^{-1}>4C_0$.
Write $Q_{0,i,h}=h(i+[0,1)^n)$, $i\in\mathbb Z^n$, and
$\vec v_k=A_{Q_{0,k,h}}\vec g(hk)$. For $x\in Q_{0,i,h}$, we have
$x-hk\in h(i-k+[0,1)^n)$.
For fixed $x$, the Fourier transform with respect to $y$ satisfies
\[
 \mathcal F_y[\kappa(x-y)](\eta)
 =e^{-2\pi i x\cdot\eta}\widehat\kappa(-\eta).
\]
Then
\[
 \mathcal F_y[\kappa(x-y)\vec g(y)](\xi)
 =\int_{\mathbb R^n}e^{-2\pi i x\cdot\eta}\widehat\kappa(-\eta)
       \widehat{\vec g}(\xi-\eta)\dd\eta,
\]
and hence
\[
 \supp\mathcal F_y[\kappa(x-y)\vec g(y)]
 \subset(-\supp\widehat\kappa)+\supp\widehat{\vec g}
 \subset B(0,2C_0).
\]
Here $E+F=\{\eta+\zeta:\eta\in E,\ \zeta\in F\}$.
Since $2C_0<1/(2h)$, choose $\gamma\in\mathcal S(\mathbb R^n)$ such that
$\widehat\gamma=1$ on a neighborhood of $\overline{B(0,2C_0)}$ and
$\supp\widehat\gamma\subset B(0,1/(2h))$.
Apply Lemma~\ref{lem:oversampling} componentwise to
$y\mapsto\kappa(x-y)\vec g(y)$ with $z=0$ and integrate in $y$.
Using $\int_{\mathbb R^n}\gamma(y-hk)\dd y=\widehat\gamma(0)=1$, we obtain
\begin{equation}\label{eq:oversampling}
 (\kappa*\vec g)(x)=h^n\sum_{k\in\mathbb Z^n}\kappa(x-hk)\vec g(hk).
\end{equation}
By \eqref{eq:oversampling}, we obtain
\[
 |A_{Q_{0,i,h}}(\kappa*\vec g)(x)|
 \leq h^n\sum_{k\in\mathbb Z^n}
       \left(\sup_{y\in h(i-k+[0,1]^n)}|\kappa(y)|\right)
             |A_{Q_{0,i,h}}A_{Q_{0,k,h}}^{-1}\vec v_k|.
\]
Use $I_l$ from Lemma~\ref{lem:single-scale}~(ii).
Apply Proposition~\ref{prop:annular} to
$\left\{\mathbf1_{I_l}(\nu)\sup_{y\in h(\nu+[0,1]^n)}|\kappa(y)|
 \right\}_{\nu\in\mathbb Z^n}$ with $L=2^{l+2}$.
The change of variables $x=hy$ takes $Q_{0,k,h}$ to $Q_{0,k}$,
so the proposition applies with the weight $W(h\cdot)$. Using \eqref{eq:single-scale-average}, the
$\min\{1,p\}$-triangle inequality, \eqref{eq:single-scale-samples}
and \eqref{eq:kernel-sampling}, we obtain
\begin{align*}
 \|\kappa*\vec g\|_{L^p(W)}
 &\lesssim h^{n/p}\|\vec v\|_{\ell^p}
 \left\|\left\{2^{l s_p(u)}
 \left\|\left\{\sup_{y\in h(\nu+[0,1]^n)}|\kappa(y)|\right\}_{\nu\in I_l}\right\|_{\ell^u}
       \right\}_{l\geq0}\right\|_{\ell^{\min\{1,p\}}}\\
 &\lesssim\|\kappa\|_{K_u^{s_p(u),\min\{1,p\}}}\|\vec g\|_{L^p(W)}.
\end{align*}
For a bounded bandlimited $\kappa$, choose nonnegative
$\eta\in C_c^\infty(B(0,1))$ with $\int_{\mathbb R^n}\eta(x)\dd x=1$ and put
$\kappa_\varepsilon(x)=\kappa(x)\widehat\eta(\varepsilon x)$,
$0<\varepsilon<1$. These functions belong to $\mathcal S(\mathbb R^n)$ and have uniformly
bounded Fourier supports. Since $|\widehat\eta|\leq1$,
\[
 \|\kappa_\varepsilon\|_{K_u^{s_p(u),\min\{1,p\}}}
 \leq\|\kappa\|_{K_u^{s_p(u),\min\{1,p\}}},\qquad
 |\kappa_\varepsilon(x-y)\vec g(y)|
 \leq\|\kappa\|_{L^\infty}|\vec g(y)|.
\]
Since $\vec g\in L^1(\mathbb R^n;\mathbb C^N)$, dominated convergence and Fatou's lemma yield
\[
 \kappa_\varepsilon*\vec g(x)\longrightarrow\kappa*\vec g(x),\qquad
 \|\kappa*\vec g\|_{L^p(W)}^p
 \leq\liminf_{\varepsilon\downarrow0}
       \|\kappa_\varepsilon*\vec g\|_{L^p(W)}^p.
\]
For bandlimited $\vec g\in L^p(W)$, put
$\vec g_\varepsilon=\vec g\,\widehat\eta(\varepsilon\cdot)$.
These are Schwartz functions with uniformly bounded Fourier supports.
By dominated convergence, we have
\[
 \|\vec g_\varepsilon-\vec g\|_{L^p(W)}^p
 =\int_{\mathbb R^n}|\widehat\eta(\varepsilon x)-1|^p
       |W^{1/p}(x)\vec g(x)|^p\dd x\longrightarrow0.
\]
Applying \eqref{eq:bandlimited-convolution} to
$\vec g_\varepsilon-\vec g_{\varepsilon'}$, we see that
$\kappa*\vec g_\varepsilon$ converges in $L^p(W)$. We denote $\lim_{\varepsilon\downarrow0}\kappa*\vec g_\varepsilon$
by $\kappa*\vec g$. The same estimate on differences shows that the
limit is independent of the choice of Schwartz approximation with
uniformly bounded Fourier supports.

The constants in the sampling and annular estimates depend on $W$
through its $\mathcal A_p$ characteristic and the constants in the dimension
and reverse H\"older estimates. These quantities are invariant under
dilation. Since the approximation preserves the estimate, the same
constant applies to $W(\lambda\cdot)$ for every $\lambda>0$.
\end{proof}

\begin{lemma}\label{lem:annular-besov}
Let $0<p<\infty$, $0<q\leq\infty$, $\alpha\in\mathbb R$ and
$W\in \mathcal A_p$. Let $\vec e_1=(1,0,\ldots,0)\in\mathbb R^n$.
If $R>0$ and
$\vec g\in(\mathcal S'(\mathbb R^n))^N$ satisfies
$\supp\widehat{\vec g}\subset B(R\vec e_1,R/100)$, then there exists
a constant $C\geq1$, independent of $R$ and $\vec g$, such that
\begin{equation}\label{eq:annular-besov}
 C^{-1}R^\alpha\|\vec g\|_{L^p(W)}
 \leq\|\vec g\|_{\dot B_p^{\alpha,q}(W)}
 \leq C R^\alpha\|\vec g\|_{L^p(W)}.
\end{equation}
\end{lemma}
Indeed, put
\[
 \mathcal J_R=\{j\in\mathbb Z:
 \supp\widehat\phi_j\cap B(R\vec e_1,R/100)\ne\varnothing\},\quad R>0.
\]
Then $\#\mathcal J_R\lesssim1$ and $2^j\asymp R$ for
$j\in\mathcal J_R$. The norm equivalence follows from
\cite[Proposition~2.4]{Nielsen} for $0<p\leq1$ and
\cite[Lemma~4.4]{FR21} for $p>1$, together with the finite reconstruction
$\vec g=\sum_{j\in\mathcal J_R}\phi_j*\vec g$.

\subsection{Besov multiplier estimates}\label{subsec:sufficient-proofs}
The following properties use the standard Fourier identities in
\cite[Proposition~2.3.22, parts (3), (11) and (12)]{Grafakos14}.
We only verify their compatibility with the weighted approximation.
\begin{lemma}\label{lem:bandlimited-convolution-properties}
Under the assumptions of Lemma~\ref{lem:bandlimited-convolution},
let $\vec g\in(\mathcal S'(\mathbb R^n))^N\cap L^p(W)$ satisfy
$\supp\widehat{\vec g}\subset B(0,C_0)$.
Define $\kappa*\vec g$ by the approximation in that lemma. Then
\[
 \supp\widehat{\kappa*\vec g}
 \subset\supp\widehat\kappa\cap\supp\widehat{\vec g}.
\]
For every $\theta\in\mathcal S(\mathbb R^n)$ with compact Fourier support,
\begin{equation}\label{eq:bandlimited-commutation}
 \theta*(\kappa*\vec g)=\kappa*(\theta*\vec g).
\end{equation}
\end{lemma}
\begin{proof}
Let $\vec g_\varepsilon=\vec g\,\widehat\eta(\varepsilon\cdot)$ be the
approximation from Lemma~\ref{lem:bandlimited-convolution}.
That lemma gives $\kappa*\vec g_\varepsilon\to\kappa*\vec g$ in $L^p(W)$.
For functions with Fourier supports in a fixed compact set, the
sampling estimates in \cite[proof of Theorem~2.4]{FR21} also give
convergence in $(\mathcal S'(\mathbb R^n))^N$.
By \cite[Proposition~2.3.22\textup{(3), (11), (12)}]{Grafakos14},
\[
 \supp\widehat{\kappa*\vec g_\varepsilon}
 \subset\supp\widehat\kappa\cap
 \bigl(\supp\widehat{\vec g}+\overline{B(0,\varepsilon)}\bigr).
\]
Passing to the limit proves the support inclusion.
For the commutation identity, the Schwartz approximations satisfy
$\theta*(\kappa*\vec g_\varepsilon)=\kappa*(\theta*\vec g_\varepsilon)$.
By Lemma~\ref{lem:bandlimited-convolution},
\[
 \theta*(\kappa*\vec g_\varepsilon)\longrightarrow
 \theta*(\kappa*\vec g),\qquad
 \kappa*(\theta*\vec g_\varepsilon)\longrightarrow
 \kappa*(\theta*\vec g)
 \quad\text{in }L^p(W).
\]
This proves \eqref{eq:bandlimited-commutation}.
\end{proof}

We first establish the common sufficient estimate with Herz summability
$\min\{1,p\}$.
\begin{proposition}\label{thm:rh-sufficient}
Let $0<p<\infty$, $\alpha\in\mathbb R$, $0<q\leq\infty$, $0<u\leq\infty$, and let
$m$ and $\mathcal K_u^{s,t}[m]$ be as in Definition~\ref{def:herz}.
Use $s_p(u)$ as defined in \eqref{eq:S} for $p>1$ and in \eqref{eq:Sp} for $p\leq1$.
The following estimates hold for every $\vec f\in\dot B_p^{\alpha,q}(W)$.
\par\smallskip
\noindent$\mathrm{(i)}$ Let $1<p<\infty$. Under \eqref{eq:banach-parameters}, if
$W\in\mathcal A_p$ has $\mathcal A_p$-dimension $\delta$,
$\widetilde W:=W^{-1/(p-1)}$ has $\mathcal A_{p'}$-dimension $\widetilde\delta$, and
$W\in\mathrm{RH}_p(\rho_1)$ and
$\widetilde W\in\mathrm{RH}_{p'}(\rho_2)$, then
\begin{equation*}
 \|T_m\vec f\|_{\dot B_p^{\alpha,q}(W)}
 \lesssim_W\mathcal K_u^{s_p(u),1}[m]
              \|\vec f\|_{\dot B_p^{\alpha,q}(W)}.
\end{equation*}

\par\smallskip
\noindent$\mathrm{(ii)}$ If $0<p\leq1$, $0\leq\delta<n$, $1\leq\rho<\infty$,
$\delta\rho<n$, and $W\in\mathcal A_p$ has $\mathcal A_p$-dimension $\delta$ and satisfies
$W\in\mathrm{RH}_p(\rho)$, then
\begin{equation*}
 \|T_m\vec f\|_{\dot B_p^{\alpha,q}(W)}
 \lesssim_W\mathcal K_u^{s_p(u),p}[m]
              \|\vec f\|_{\dot B_p^{\alpha,q}(W)}.
\end{equation*}

\end{proposition}
\begin{proof}
Let $\vec f\in\dot B_p^{\alpha,q}(W)$.
Under the finiteness assumptions below, define for $j\in\mathbb Z$
\[
 K_j=(m\varphi(2^{-j}\cdot))^\vee,\qquad
 \vec F_j=K_j*(\phi_j*\vec f),\qquad
 \vec g_j(y)=(\phi_j*\vec f)(2^{-j}y),
\]
where the convolution is defined by
Lemma~\ref{lem:bandlimited-convolution}. By a change of variables, we have
\[
 \|\vec g_j\|_{L^p(W(2^{-j}\cdot))}
 =2^{jn/p}\|\phi_j*\vec f\|_{L^p(W)},\qquad
 \vec F_j(2^{-j}y)=\left[(m(2^j\cdot)\varphi)^\vee*\vec g_j\right](y).
\]

\par\medskip
\noindent$\mathrm{(i)}$ Let $p>1$ and assume $\mathcal K_u^{s_p(u),1}[m]<\infty$.
Applying \eqref{eq:bandlimited-convolution} with the weight
$W(2^{-j}\cdot)$ and using the uniformity in Lemma~\ref{lem:bandlimited-convolution}, we obtain
\[
 \left\|\left\{2^{j\alpha}\|\vec F_j\|_{L^p(W)}\right\}_{j\in\mathbb Z}\right\|_{\ell^q}
 \lesssim_W\mathcal K_u^{s_p(u),1}[m]\|\vec f\|_{\dot B_p^{\alpha,q}(W)}.
\]

\par\medskip
\noindent$\mathrm{(ii)}$ Let $0<p\leq1$ and assume $\mathcal K_u^{s_p(u),p}[m]<\infty$.
Applying Lemma~\ref{lem:bandlimited-convolution} with the weight $W(2^{-j}\cdot)$, we obtain
\[
 \left\|\left\{2^{j\alpha}\|\vec F_j\|_{L^p(W)}\right\}_{j\in\mathbb Z}\right\|_{\ell^q}
 \lesssim_W\mathcal K_u^{s_p(u),p}[m]\|\vec f\|_{\dot B_p^{\alpha,q}(W)}.
\]

By Lemma~\ref{lem:bandlimited-convolution-properties}, in both cases,
$\supp\widehat{\vec F_j}\subset\supp\widehat\phi_j$.
We now define $T_m\vec f$ from these blocks. Fix $j,l\in\mathbb Z$ and put
$\vec h=\phi_l*\phi_j*\vec f$. Let $\eta$ be the smooth function used in
the proof of Lemma~\ref{lem:bandlimited-convolution}.
If $|j-l|>1$, the support condition for $\widehat\phi$ gives
$\widehat\phi_j\widehat\phi_l=0$, so $\vec h=0$ and hence
$(K_j-K_l)*(\vec h\,\widehat\eta(\varepsilon\cdot))
=(K_j-K_l)*\vec h=0$.
It remains to consider $|j-l|\leq1$. In this case,
\[
 \supp\widehat{\vec h}
 \subset\supp\widehat\phi_j\cap\supp\widehat\phi_l.
\]
By the choice of $\varphi$ in Definition~\ref{def:herz},
$\varphi(2^{-j}\xi)=\varphi(2^{-l}\xi)=1$ on a neighborhood of
$\supp\widehat{\vec h}$.
For sufficiently small $\varepsilon>0$, using the approximation in the proof of Lemma~\ref{lem:bandlimited-convolution}, we obtain
\[
 (K_j-K_l)*(\vec h\,\widehat\eta(\varepsilon\cdot))=0,
 \qquad (K_j-K_l)*\vec h=0.
\]
Using \eqref{eq:bandlimited-commutation}, we obtain
\begin{equation}\label{eq:block-compatibility}
 \phi_l*\vec F_j=K_j*(\phi_l*\phi_j*\vec f)
 =K_l*(\phi_j*\phi_l*\vec f)=\phi_j*\vec F_l.
\end{equation}
We justify convergence using \cite[Lemma~3.33]{BHYY1}, with $s=\alpha$
and $\tau=0$.
Choose $\theta\in\mathcal S_0(\mathbb R^n)$ such that
$\widehat\theta=1$ near $\supp\widehat\phi$ and
$\supp\widehat\theta\subset\{\xi:1/4<|\xi|<4\}$, and put
$\theta_j=2^{jn}\theta(2^j\cdot)$.
Choose an integer $a\geq5$ so that $h=2^{-a}$ is also small enough for
Lemma~\ref{lem:single-scale}. By Lemma~\ref{lem:oversampling}, applied componentwise with grid step $2^{-j}h$ and kernel $\theta_j$, we obtain
\[
 \vec F_j(x)=\sum_{k\in\mathbb Z^n}|Q_{j,k,h}|
 \vec F_j(2^{-j}hk)\theta_j(x-2^{-j}hk),\qquad j\in\mathbb Z.
\]
For $Q=Q_{j,k,h}$, define
\[
 \vec t_Q=|Q|^{1/2}\vec F_j(2^{-j}hk),\qquad
 \psi(x)=h^n\theta(hx),\qquad
 \psi_Q(x)=|Q|^{-1/2}\psi\bigl((x-2^{-j}hk)/(2^{-j}h)\bigr).
\]
Since $h=2^{-a}$, these $Q$ are the standard dyadic cubes at level $j+a$,
and $\psi\in\mathcal S_0(\mathbb R^n)$. By
\eqref{eq:single-scale-samples} and the defining property of reducing
operators, we obtain
\[
 \left\|\left\{2^{(j+a)\alpha}
 \left\|\sum_{k\in\mathbb Z^n}|Q_{j,k,h}|^{-1/2}
 W^{1/p}\vec t_{Q_{j,k,h}}\mathbf1_{Q_{j,k,h}}
 \right\|_{L^p}\right\}_{j\in\mathbb Z}\right\|_{\ell^q}\lesssim
 \left\|\left\{2^{j\alpha}\|\vec F_j\|_{L^p(W)}
 \right\}_{j\in\mathbb Z}\right\|_{\ell^q}<\infty.
\]
The left-hand side is the Besov sequence norm required in
\cite[Lemma~3.33]{BHYY1}. That lemma applies for every $0<p<\infty$ and
$0<q\leq\infty$ and proves convergence of
$\sum_Q\vec t_Q\psi_Q$ in $(\mathcal S_0'(\mathbb R^n))^N$.
Its proof also gives
$\sum_Q|\vec t_Q|\,|\langle\psi_Q,\chi\rangle|<\infty$
for every $\chi\in\mathcal S_0(\mathbb R^n)$, so we may group the terms
by $j$. Thus we define
\[
 T_m\vec f=\sum_{j\in\mathbb Z}\vec F_j
 \quad\text{in }(\mathcal S_0'(\mathbb R^n))^N.
\]
After convolution with $\phi_l$, only finitely many terms remain.
By \eqref{eq:block-compatibility} and \eqref{eq:resolution},
\begin{equation}\label{eq:block-identity}
 \phi_l*T_m\vec f
 =\sum_{j\in\mathbb Z}\phi_l*\vec F_j
 =\sum_{j\in\mathbb Z}\phi_j*\vec F_l
 =\vec F_l=K_l*(\phi_l*\vec f).
\end{equation}
Thus the bounds in \textup{(i)} and \textup{(ii)} are the asserted Besov
estimates. The blocks determine the output uniquely modulo polynomials,
and this definition agrees with $(m\widehat{\vec f})^\vee$ on
$(\mathcal S_0(\mathbb R^n))^N$.
\end{proof}

\begin{proof}[Proof of Theorem~\ref{thm:refined-sufficient}]
For $\rho>1$, using Gehring's lemma \cite{Gehring} and
\eqref{eq:directional-rh}, we obtain
\[
 W\in\mathrm{RH}_p(\rho)
 \quad\Longrightarrow\quad W\in\mathrm{RH}_p(\rho+\varepsilon)
 \quad\text{for some }\varepsilon>0.
\]
For $\rho=1$, \cite[Lemma~3.2]{FR21} for $p>1$ and
\cite[Lemma~3.3]{FR21} for $0<p\leq1$ imply
\[
 W\in\mathcal A_p
 \quad\Longrightarrow\quad W\in\mathrm{RH}_p(1+\varepsilon)
 \quad\text{for some }\varepsilon>0.
\]
In both cases, $\varepsilon$ and the reverse H\"older
constant are independent of the direction $\vec e$. The improvement may depend on $W$.

\par\medskip
\noindent$\mathrm{(i)}$ Proposition~\ref{thm:rh-sufficient}~\textup{(i)}
and Lemma~\ref{lem:herz-embeddings}~\textup{(i)} give the estimate
for $0<t\leq1$.
Assume $1<u<\infty$ and $s_p(u)>n-n/u$. Choose $c>1$ sufficiently close to one that
\[
 W\in\mathrm{RH}_p(c\rho_1),\quad
 \widetilde W\in\mathrm{RH}_{p'}(c\rho_2),\quad
 c\delta\rho_1<n,\quad c\widetilde\delta\rho_2<n.
\]
Write $s_{p,c}(u)$ for \eqref{eq:S} with $\rho_i$ replaced by $c\rho_i$.
Then
\[
 \begin{aligned}
 s_{p,c}(u)=n(1-1/u)+\max\Biggl\{&\Delta-c\max\{\delta\rho_1,\widetilde\delta\rho_2\}(1-1/u),\\
 &\min\{\delta\rho_1,\widetilde\delta\rho_2\}
       \left(\frac1{p\rho_1}+\frac1{p'\rho_2}-c(1-1/u)\right),\ 0\Biggr\}.
 \end{aligned}
\]
Since $1-1/u>0$ and $s_p(u)>n(1-1/u)$, each positive entry attaining the maximum
strictly decreases when $c>1$. Hence
$\varepsilon:=s_p(u)-s_{p,c}(u)>0$.
By Lemma~\ref{lem:herz-embeddings}~\textup{(ii)} and the definition of the Herz quasi-norm,
\[
 \mathcal K_u^{s_{p,c}(u),1}[m]
 \lesssim_{\varepsilon,p}\mathcal K_u^{s_p(u),\infty}[m]
 \leq\mathcal K_u^{s_p(u),t}[m],\qquad 0<t\leq\infty.
\]
Using Proposition~\ref{thm:rh-sufficient}~\textup{(i)}, we obtain
\[
 \|T_m\vec f\|_{\dot B_p^{\alpha,q}(W)}
 \lesssim_W\mathcal K_u^{s_p(u),t}[m]\|\vec f\|_{\dot B_p^{\alpha,q}(W)}.
\]

\par\medskip
\noindent$\mathrm{(ii)}$ Proposition~\ref{thm:rh-sufficient}~\textup{(ii)}
and Lemma~\ref{lem:herz-embeddings}~\textup{(i)} give the estimate
for $0<t\leq p$.
Assume $p<u<\infty$ and $s_p(u)>n/p-n/u$. Choose $c>1$ such that
$W\in\mathrm{RH}_p(c\rho)$ and $c\delta\rho<n$. The hypothesis $s_p(u)>n(1/p-1/u)$ implies $\delta[1-\rho(1-p/u)]>0$. Consequently,
\[
 s_{p,c}(u)=\frac1p\max\{\delta+(n-c\delta\rho)(1-p/u),n(1-p/u)\}
 <s_p(u).
\]
With $\varepsilon=s_p(u)-s_{p,c}(u)>0$, the same Herz embedding gives
\[
 \mathcal K_u^{s_{p,c}(u),p}[m]
 \lesssim_{\varepsilon,p}\mathcal K_u^{s_p(u),\infty}[m]
 \leq\mathcal K_u^{s_p(u),t}[m],\qquad 0<t\leq\infty.
\]
Using Proposition~\ref{thm:rh-sufficient}~\textup{(ii)}, we obtain
\[
 \|T_m\vec f\|_{\dot B_p^{\alpha,q}(W)}
 \lesssim_W\mathcal K_u^{s_p(u),\infty}[m]
             \|\vec f\|_{\dot B_p^{\alpha,q}(W)}.\qedhere
\]
\end{proof}

\section{Sharpness of the Herz exponent}\label{sec:power}
We prove Theorem~\ref{thm:power-sharp} using $W=wI_N$ and a fixed
$m\in L^\infty(\mathbb R^n)$.
The proof proceeds by constructing $m$ with $\mathcal K_u^{s,t}[m]<\infty$
and nonzero scalar test functions $f_R$ whose Fourier supports, together
with those of $T_mf_R$, lie in $B(R\vec e_1,R/100)$, where
$\vec e_1=(1,0,\ldots,0)\in\mathbb R^n$.
By \eqref{eq:annular-besov}, it then suffices to show that
$\|T_mf_R\|_{L^p(w)}/\|f_R\|_{L^p(w)}\to\infty$ as $R\to\infty$.
The case $0<p\leq1$ and $\delta=0$ is handled at the end of the proof using
the endpoint counterexamples from Section~\ref{sec:critical-sharpness}.

We first construct a scalar weight $w$ so that
$W=wI_N$ has the required dimension and reverse H\"older properties.

\subsection{Construction of weights}
For $W=wI_N$, the dimension condition in
Definition~\ref{def:dimension} reduces to
\begin{equation*}
 \begin{aligned}
 \left(\avint_Qw(x)\dd x\right)\esssup_{y\in\lambda Q}w(y)^{-1}
 &\lesssim\lambda^\delta&&,\quad 0<p\leq1,\\
 \left(\avint_Qw(x)\dd x\right)\left(\avint_{\lambda Q}w(y)^{-1/(p-1)}\dd y\right)^{p-1}
 &\lesssim\lambda^\delta&&,\quad 1<p<\infty,
 \end{aligned}
\end{equation*}
for all cubes $Q$ and $\lambda\geq1$.

We recall the geometric notions used in the construction.
\begin{definition}
A nonempty compact set $E\subset\mathbb R^n$
is self-similar if, for some integer $J\geq2$,
\[
 E=\bigcup_{i=1}^{J}S_i(E),\qquad
 S_i(x)=r_iO_ix+b_i,\quad 0<r_i<1,\quad
 O_i\in\mathbb R^{n\times n},\quad O_i^{\mathsf T}O_i=I_n,\quad b_i\in\mathbb R^n.
\]
Thus each $S_i(E)$ is obtained by shrinking, rotating or reflecting, and
translating $E$. Here $I_n$ is the identity matrix. The strong separation
condition means that these compact pieces are pairwise disjoint:
\[
 S_i(E)\cap S_j(E)=\varnothing,\quad 1\leq i<j\leq J.
\]
In particular, the distance between any two distinct pieces is positive.
\end{definition}

For completeness, for $s>0$ the Hausdorff measure and dimension are defined by
\[
 \mathcal H^s(E)=\lim_{\varepsilon\downarrow0}
 \inf_{\substack{E\subset\bigcup_{k=1}^{\infty}U_k\\
                 \operatorname{diam}U_k\leq\varepsilon}}
 \sum_{k=1}^{\infty}(\operatorname{diam}U_k)^s,
 \qquad
 \dim_{\mathrm H}E=\inf\{s>0:\mathcal H^s(E)=0\},
\]
where the infimum in the first formula is over countable covers by nonempty
sets $U_k\subset\mathbb R^n$, and
$\operatorname{diam}U=\sup_{x,y\in U}|x-y|$.
Under strong separation, $h:=\dim_{\mathrm H}E$ satisfies
\[
 \sum_{i=1}^{J}r_i^h=1;
\]
see \cite[Theorem~5.3(1)]{Hutchinson}.
For $0<h<n$, let $E\subset\mathbb R^n$ be a compact self-similar set
satisfying the strong separation condition, with Hausdorff dimension $h$.
When $h=0$, let $E$ be a singleton.
Its distance function and its open $\varepsilon$-neighborhood are
\[
 \operatorname{dist}(x,E)=\inf_{y\in E}|x-y|,\qquad
 \{x\in\mathbb R^n:\operatorname{dist}(x,E)<\varepsilon\},\quad\varepsilon>0.
\]
For $h>0$, \cite[Theorem~5.3(1) and its proof]{Hutchinson} imply
\[
 \mathcal H^h(E\cap B(x,r))\asymp r^h,
 \qquad x\in E,\quad 0<r\leq\operatorname{diam}E.
\]
Consequently, for every cube $Q$ and $0<\varepsilon\leq\ell(Q)$, the portion
$E\cap\{y:\operatorname{dist}(y,Q)<\varepsilon\}$ can be covered by at most
$C_E(\ell(Q)/\varepsilon)^h$ balls of radius $\varepsilon$, where $C_E$
is independent of $Q,\varepsilon$. For a singleton the same statement holds
with $h=0$. Thus
\begin{equation}\label{eq:tube}
 |\{x\in Q:\operatorname{dist}(x,E)<\varepsilon\}|
 \lesssim\ell(Q)^h\varepsilon^{n-h},\qquad0<\varepsilon\leq\ell(Q).
\end{equation}
Let $c_Q$ denote the center of $Q$.
If $\operatorname{dist}(c_Q,E)\geq2\sqrt n\,\ell(Q)$,
then $\operatorname{dist}(x,E)\asymp\ell(Q)+\operatorname{dist}(c_Q,E)$
on $Q$. Otherwise $\ell(Q)+\operatorname{dist}(c_Q,E)\asymp\ell(Q)$,
and for $0<a<n-h$, \eqref{eq:tube} gives
\[
 \begin{split}
 \int_Q\operatorname{dist}(x,E)^{-a}\dd x
 &\lesssim |Q|\ell(Q)^{-a}
       +a\int_0^{\ell(Q)}t^{-a-1}|Q\cap\{x:\operatorname{dist}(x,E)<t\}|\dd t\\
 &\lesssim \ell(Q)^{n-a}
       +\ell(Q)^h\int_0^{\ell(Q)}t^{n-h-a-1}\dd t
 \lesssim\ell(Q)^{n-a}.
 \end{split}
\]
The lower bound follows from
$\operatorname{dist}(x,E)\lesssim\ell(Q)+\operatorname{dist}(c_Q,E)$ on $Q$.
Thus
\begin{equation}\label{eq:distance-average}
 \avint_Q\operatorname{dist}(x,E)^{-a}\dd x
 \asymp(\ell(Q)+\operatorname{dist}(c_Q,E))^{-a}.
\end{equation}
If $1\leq\rho<\infty$ and $a\rho<n-h$, applying
\eqref{eq:distance-average} at $a\rho$ and $a$ yields
\[
 \left(\avint_Q\operatorname{dist}(x,E)^{-a\rho}\dd x\right)^{1/\rho}
 \asymp\bigl(\ell(Q)+\operatorname{dist}(c_Q,E)\bigr)^{-a}
 \asymp\avint_Q\operatorname{dist}(x,E)^{-a}\dd x.
\]
For $\lambda\geq1$, the cubes $Q$ and $\lambda Q$ have the same center.
Thus $\operatorname{dist}(y,E)\lesssim\lambda\ell(Q)+\operatorname{dist}(c_Q,E)$
for $y\in\lambda Q$, and \eqref{eq:distance-average} gives
\[
 \left(\avint_Q\operatorname{dist}(x,E)^{-a}\dd x\right)
       \esssup_{y\in\lambda Q}\operatorname{dist}(y,E)^a
 \lesssim
 \left(\frac{\lambda\ell(Q)+\operatorname{dist}(c_Q,E)}
             {\ell(Q)+\operatorname{dist}(c_Q,E)}\right)^a
 \leq\lambda^a.
\]
Thus $\operatorname{dist}(\cdot,E)^{-a}\in A_1$ has $A_1$-dimension $a$;
see also \cite{ACDT} for distance weights.

\begin{lemma}\label{lem:separated-weight}
Let $1<p<\infty$, $\delta,\widetilde \delta\in[0,n)$, and $\rho_1,\rho_2\in[1,\infty)$ satisfy
\[
 \delta+\widetilde \delta>0,\qquad \delta\rho_1<n,\qquad\widetilde \delta\rho_2<n.
\]
Choose $0\leq a\leq \delta$, $0\leq b\leq\widetilde \delta$, $a+b>0$, and two compact self-similar sets $E,F$ satisfying strong separation, with
$\operatorname{dist}(E,F)>0$ and the same Hausdorff dimension $h$
(singletons when $h=0$), such that
\[
 0\leq h<n-\max\{a\rho_1,b\rho_2\}.
\]
Choose points $z_1,z_2$ separated from each other and from $E\cup F$. Define
\begin{equation}\label{eq:patched-weight}
 \begin{gathered}
 v_1(x)=1+\operatorname{dist}(x,E)^{-a}+|x-z_1|^{-\delta},\qquad
 v_2(x)=1+\operatorname{dist}(x,F)^{-b}+|x-z_2|^{-\widetilde\delta},\\
 w(x)=v_1(x)v_2(x)^{1-p},\qquad x\in\mathbb R^n.
 \end{gathered}
\end{equation}
In the definitions of $v_1$ and $v_2$, we omit the corresponding term
whenever $a$, $b$, $\delta$, or $\widetilde\delta$ is zero. Then the following hold.
\par\smallskip
\noindent$\mathrm{(i)}$ $w\in A_p$, and $w,w^{-1/(p-1)}$ have smallest
$A_p$- and $A_{p'}$-dimensions $\delta,\widetilde\delta$, respectively.

\par\smallskip
\noindent$\mathrm{(ii)}$ $w\in RH_{\rho_1}$ and $w^{-1/(p-1)}\in RH_{\rho_2}$.

\par\smallskip
\noindent$\mathrm{(iii)}$ Near $E$ and $F$, respectively,
\[
 w(x)\asymp\operatorname{dist}(x,E)^{-a},\qquad
 w(x)\asymp\operatorname{dist}(x,F)^{(p-1)b}.
\]
\end{lemma}

\begin{proof}
\noindent$\mathrm{(i)}$ Finite sums of $A_1$ weights belong to $A_1$.
If $L\in\mathbb N$ and $v=\sum_{\nu=1}^{L}v_\nu$, where each $v_\nu$ has
$A_1$-dimension $a_\nu$, then
\[
 \left(\avint_Qv(x)\dd x\right)\esssup_{y\in\lambda Q}v(y)^{-1}
 \leq\sum_{\nu=1}^{L}\left(\avint_Qv_\nu(x)\dd x\right)
                 \esssup_{y\in\lambda Q}v_\nu(y)^{-1}
 \lesssim\lambda^{\max_{1\leq\nu\leq L}a_\nu}.
\]
Consequently $v_1,v_2\in A_1$ with $A_1$-dimensions $\delta,\widetilde\delta$.
For a cube $Q$ and $P=\lambda Q$, $\lambda\geq1$,
\begin{align*}
 &\left(\avint_Qw(x)\dd x\right)\left(\avint_Pw(y)^{-1/(p-1)}\dd y\right)^{p-1}\\
 &\quad\leq\Bigl[\left(\avint_Qv_1(x)\dd x\right)\esssup_{y\in P}v_1(y)^{-1}\Bigr]
 \Bigl[\left(\avint_Pv_2(y)\dd y\right)\esssup_{x\in Q}v_2(x)^{-1}\Bigr]^{p-1}
 \lesssim\lambda^\delta.
\end{align*}
Indeed, $Q\subset P$ and $v_2\in A_1$ give
\[
 \left(\avint_Pv_2(y)\dd y\right)\esssup_{x\in Q}v_2(x)^{-1}
 \leq\left(\avint_Pv_2(y)\dd y\right)\esssup_{x\in P}v_2(x)^{-1}
 \leq[v_2]_{A_1}.
\]
Taking $\lambda=1$ proves $w\in A_p$. Since
$w^{-1/(p-1)}=v_2v_1^{1-p'}$, the same calculation with
$(v_1,v_2,p)$ replaced by $(v_2,v_1,p')$ gives the $A_{p'}$-dimension bound for $w^{-1/(p-1)}$.

If $\delta>0$, let $Q_r$ be centered at $z_1$ with side length $r$ and
let $P=\lambda Q_r$ have fixed side length. Then
\[
 \left(\avint_{Q_r}w(x)\dd x\right)\left(\avint_Pw(y)^{-1/(p-1)}\dd y\right)^{p-1}\asymp r^{-\delta}
 \asymp\lambda^\delta.
\]
Thus $w$ has no smaller $A_p$-dimension. The calculation at $z_2$
with $(w,p,\delta)$ replaced by $(w^{-1/(p-1)},p',\widetilde\delta)$
proves the $A_{p'}$-dimension assertion.

\par\medskip
\noindent$\mathrm{(ii)}$ Each summand of $v_i$ satisfies the reverse H\"older
estimate with exponent $\rho_i$, by \eqref{eq:distance-average} and
$\delta\rho_1,\widetilde\delta\rho_2<n$. Minkowski's inequality,
with $\rho_i\geq1$, gives
\[
 \left(\avint_Qv_i(x)^{\rho_i}\dd x\right)^{1/\rho_i}
 \lesssim\avint_Qv_i(x)\dd x,\qquad i=1,2.
\]

We also need negative powers of $A_1$ weights. If $v\in A_1$,
$c>0$ and $C=[v]_{A_1}$, then
$\avint_Qv(x)\dd x\leq C\essinf_{x\in Q}v(x)$. Chebyshev's inequality yields
\[
 |\{x\in Q:v(x)\leq2C\essinf_{y\in Q}v(y)\}|\geq|Q|/2.
\]
Consequently,
\[
 \avint_Qv(x)^{-c}\dd x
 \geq \frac{1}{2(2C)^c}\left(\essinf_{x\in Q}v(x)\right)^{-c}
 = \frac{1}{2(2C)^c}\esssup_{x\in Q}v(x)^{-c}.
\]
Thus $v^{-c}\in RH_\infty$.
Choose $\varepsilon>0$ such that
$4\varepsilon<\operatorname{dist}(E\cup\{z_1\},F\cup\{z_2\})$.
For $\ell(Q)<\varepsilon/\sqrt n$, the cube meets at most one of
their $\varepsilon$-neighborhoods, and
\[
 w\asymp
 \begin{cases}
 v_1,&\operatorname{dist}(Q,E\cup\{z_1\})<\varepsilon,\\
 v_2^{1-p},&\operatorname{dist}(Q,F\cup\{z_2\})<\varepsilon,\\
 1,&\text{otherwise}.
 \end{cases}
\]
The already proved inclusions $v_1\in RH_{\rho_1}$ and
$v_2^{1-p}\in RH_\infty$ give $w\in RH_{\rho_1}$ on these cubes.
For the remaining cubes, integrability of the singularities and
boundedness at infinity give
$\avint_Qv_1(x)^{\rho_1}\dd x+\avint_Qv_2(x)\dd x\lesssim1$.
Since $v_1,v_2\geq1$, Jensen's inequality for the convex function
$t\mapsto t^{1-p}$ gives
\[
 \begin{aligned}
 \avint_Qw(x)^{\rho_1}\dd x
 &\leq\avint_Qv_1(x)^{\rho_1}\dd x\lesssim1,
\end{aligned}\]
and
\[
\begin{aligned} \avint_Qw(x)\dd x
 &\geq\avint_Qv_2(x)^{1-p}\dd x
 \geq\left(\avint_Qv_2(x)\dd x\right)^{1-p}\gtrsim1.
\end{aligned}
\]
This proves $w\in RH_{\rho_1}$. Interchange $v_1,v_2$ and replace
$p$ by $p'$ to obtain $w^{-1/(p-1)}\in RH_{\rho_2}$.

\par\medskip
\noindent$\mathrm{(iii)}$ Separation of the singular sets gives, on fixed
neighborhoods of $E$ and $F$, respectively,
\[
 v_1\asymp\operatorname{dist}(\cdot,E)^{-a},\quad v_2\asymp1;
 \qquad v_1\asymp1,\quad v_2\asymp\operatorname{dist}(\cdot,F)^{-b}.
\]
Substitution into $w=v_1v_2^{1-p}$ proves $\mathrm{(iii)}$.
\end{proof}

For $0<p\leq1$, the corresponding one-sided construction is
\begin{equation}\label{eq:patched-quasi}
 w=1+\operatorname{dist}(\cdot,E)^{-a}+|\cdot-z_1|^{-\delta},
 \quad0<a\leq \delta,\quad \delta\rho<n,\quad a\rho<n-h.
\end{equation}
The same calculation gives
\[
 w\in A_1\cap RH_\rho,\qquad
 w(x)\asymp\operatorname{dist}(x,E)^{-a}\ \text{near }E,
 \qquad w(x)\asymp1\ \text{away from }E\cup\{z_1\},
\]
and $\delta$ is its smallest $A_1$-dimension. In particular, $wI_N\in\mathcal A_p$.

\subsection{Cantor packet trains and a bounded symbol}\label{subsec:cantor-packets}
Let $\vec e_1=(1,0,\ldots,0)\in\mathbb R^n$.
Choose a sufficiently large dyadic integer $L$ and choose $K\in\mathbb N$ with $2\leq K<L/4$. Put
\[
 \mathcal C_K=\left\{\sum_{r=1}^{\infty}\epsilon_rL^{-r}:\epsilon_r\in\{0,\ldots,K-1\}\right\}.
\]
Set
\[
 E=\left\{(x_1,\ldots,x_n)\in\mathbb R^n:
 x_i\in\mathcal C_K\text{ for }i=1,\ldots,n\right\},\qquad F=8\vec e_1+E.
\]
Both sets have Hausdorff dimension $h=n\log K/\log L$.
Take $z_1=16\vec e_1$, $z_2=24\vec e_1$ in \eqref{eq:patched-weight}.
For $k\in\mathbb N$, define
\[
 \mathcal E_k=\left\{\sum_{r=1}^k\varepsilon_rL^{k-r}:
       \varepsilon_r\in\{0,\ldots,K-1\}^n\right\},\qquad
 \mathcal F_k=8L^k\vec e_1+\mathcal E_k.
\]
Then $L^{-k}\mathcal E_k\subset E$, $L^{-k}\mathcal F_k\subset F$, and
\begin{equation*}
 \#\mathcal E_k=\#\mathcal F_k=L^{kh},
 \quad D_k=\mathcal E_k-\mathcal F_k,
 \quad\#D_k\leq(2K-1)^{nk}=L^{kH},
 \quad H=\frac{n\log(2K-1)}{\log L}.
\end{equation*}
All $\nu\in D_k$ satisfy $|\nu|\asymp L^k$, and $0\leq H-h\leq n\log2/\log L$. Any target $h_*\in(0,n)$ can be approached from below while $H-h\to0$, by first taking $L$ sufficiently large and choosing $K$ accordingly. The constants may depend on this eventual choice, but not on $k$.

Choose an even nonnegative nonzero $g_0\in\mathcal S(\mathbb R^n)$, with $\supp\widehat g_0\subset B(0,1/100)$. Then $(g_0*g_0)(x)\geq c>0$ for $|x|<\varepsilon_0$, where $0<\varepsilon_0<1/10$. For example, take the square of an even real bandlimited Schwartz function. The next lemma records the kernel and norm estimates for this packet
family. The weight is supplied by Lemma~\ref{lem:separated-weight}.

\begin{lemma}\label{lem:packet-family}
Use the sets $\mathcal E_k,\mathcal F_k,D_k$ and the numbers $h,H$
defined above, and let $g_0$ be the fixed Schwartz function chosen above.
Let $0<u,t\leq\infty$, $s\in\mathbb R$, $\sigma>0$ and,
for each $k\in\mathbb N$, put
\begin{equation}\label{eq:packet-kernel}
 A_k=L^{k(-\sigma-H/u)},\quad
 \kappa_k(x)=A_k e^{2\pi ix\cdot \vec e_1}\sum_{\nu\in D_k}g_0(x-\nu),
 \quad m_k(\xi)=\widehat\kappa_k(\xi/L^k).
\end{equation}
Then the following hold.
\par\smallskip
\noindent$\mathrm{(i)}$ Uniformly in $k\in\mathbb N$,
\[
 \|\kappa_k\|_{K_u^{s,t}}\lesssim L^{k(s-\sigma)},\qquad
 \|m_k\|_{L^\infty(\mathbb R^n)}\lesssim L^{k(H(1-1/u)-\sigma)}.
\]
If $\sigma\geq\max\{s,H(1-1/u),0\}$, the single symbol
\begin{equation}\label{eq:fixed-symbol}
 m=\sum_{k=1}^{\infty}m_k
 \quad\text{satisfies}\quad m\in L^\infty,\qquad
 \mathcal K_u^{s,t}[m]<\infty.
\end{equation}
\par\smallskip
\noindent$\mathrm{(ii)}$ Let $1<p<\infty$ and let $w,a,b$ be as in
Lemma~\ref{lem:separated-weight}, with the sets $E,F$ above.
Under the condition on $\sigma$ in $\mathrm{(i)}$, set
\[
 f_k(x)=e^{2\pi iL^kx\cdot \vec e_1}\sum_{l\in\mathcal F_k}g_0(L^kx-l),\qquad
 G=\frac ap+\frac b{p'}+h-\frac Hu.
\]
Then
\begin{equation}\label{eq:input-train}
 \|f_k\|_{L^p(w)}\lesssim L^{k([h-n-(p-1)b]/p)},
\end{equation}
and
\begin{equation}\label{eq:sharpness-growth}
 \frac{\|T_mf_k\|_{L^p(w)}}{\|f_k\|_{L^p(w)}}
 \gtrsim L^{k(G-\sigma)}.
\end{equation}
\end{lemma}
\begin{proof}
\noindent$\mathrm{(i)}$ The symbols $m_k$ are supported in
$B(L^k\vec e_1,L^k/100)$, and these balls are disjoint for distinct $k$. Since $D_k\subset\mathbb Z^n$, periodization gives
$\sup_{x\in\mathbb R^n}\sum_{\nu\in D_k}|g_0(x-\nu)|\lesssim1$.
By the $u$-triangle inequality for $0<u\leq1$ and the uniform lattice
bound for $1<u<\infty$, we have
\[
 \left|\sum_{\nu\in D_k}g_0(x-\nu)\right|^u
 \lesssim_u
 \begin{cases}
  \displaystyle\sum_{\nu\in D_k}|g_0(x-\nu)|^u,&0<u\leq1,\\[4pt]
  \displaystyle\sum_{\nu\in D_k}|g_0(x-\nu)|,&1<u<\infty.
 \end{cases}
\]
Thus
\begin{equation}\label{eq:packet-global-bounds}
 \begin{split}
 \int_{\mathbb R^n}\left|\sum_{\nu\in D_k}g_0(x-\nu)\right|^u\dd x
 &\lesssim\#D_k,\qquad 0<u<\infty,\\
 \left\|\sum_{\nu\in D_k}g_0(\cdot-\nu)\right\|_{L^\infty}
 &\lesssim1.
 \end{split}
\end{equation}
Each packet center $\nu\in D_k$ satisfies $|\nu|\asymp L^k$.
On annuli separated from these centers,
Schwartz decay gives, for every $M>0$,
\[
 2^{ls}\|\kappa_k\|_{L^u(B_l)}
 \lesssim_M A_k\#D_k\,2^{l(s+n/u)}
       (1+\max\{2^l,L^k\})^{-M}.
\]
Since $\#D_k\lesssim L^{kn}$, choosing
$M>2|s|+2n+2n/u+2$ and using \eqref{eq:packet-global-bounds} on the
remaining annuli yields, for some $\varepsilon>0$,
\begin{equation}\label{eq:packet-annular-decay}
 2^{ls}\|\kappa_k\|_{L^u(B_l)}
 \lesssim A_k L^{ks}(\#D_k)^{1/u}
       2^{-\varepsilon|l-k\log_2 L|}.
\end{equation}
Thus
\begin{equation*}
 \|\kappa_k\|_{K_u^{s,t}}\lesssim A_k L^{k(s+H/u)}=L^{k(s-\sigma)},
 \qquad\|m_k\|_{L^\infty(\mathbb R^n)}\lesssim A_k\#D_k
 \leq L^{k(H(1-1/u)-\sigma)}.
\end{equation*}
By \eqref{eq:packet-kernel} and $\nu\in\mathbb Z^n$,
\[
 \bigl[m_k(2^j\cdot)\varphi\bigr]^\vee(x)
 = A_k\sum_{\nu\in D_k}
 \left[
 \left(\left(\frac{L^k}{2^j}\right)^n
 e^{2\pi i(L^k/2^j)(\,\cdot\,)\cdot\vec e_1}
 g_0\!\left(\frac{L^k}{2^j}\,\cdot\,\right)\right)*\varphi^\vee
 \right]\!\left(x-\frac{L^k}{2^j}\nu\right).
\]
The support of $m_k(2^j\cdot)$ lies in the ball centered at
$(L^k/2^j)\vec e_1$ with radius $(L^k/2^j)/100$. Since $\varphi$
is supported in a fixed annulus, the product is zero unless
$L^k/2^j\asymp1$. As $L^k/2^j$ is a power of two, it takes only
finitely many values for which the product can be nonzero.

For each possible value of $L^k/2^j$, the convolution inside the square
brackets is a fixed Schwartz function. For each $M>0$, we can therefore
choose a single constant $C_M$ so that all these functions are bounded
in absolute value by $C_M(1+|x|)^{-M}$. For distinct $\nu,\nu'\in D_k$,
the corresponding centers satisfy
\[
 \left|\frac{L^k}{2^j}\nu-\frac{L^k}{2^j}\nu'\right|
 =\frac{L^k}{2^j}|\nu-\nu'|\gtrsim1,
 \qquad
 \left|\frac{L^k}{2^j}\nu\right|\asymp L^k,
\]
because $L^k/2^j\asymp1$, $|\nu-\nu'|\geq1$, and $|\nu|\asymp L^k$.
We can therefore repeat the argument for
\eqref{eq:packet-annular-decay} to obtain
\[
 \left\|\bigl[m_k(2^j\cdot)\varphi\bigr]^\vee\right\|_{K_u^{s,t}}
 \lesssim L^{k(s-\sigma)}
\]
uniformly in $j$ and $k$.

The supports of the $m_k$ are disjoint, and every normalized
cutoff meets only a bounded number of them. Therefore
\[
 \|m\|_{L^\infty(\mathbb R^n)}\lesssim\sup_{k\geq1}L^{k[H(1-1/u)-\sigma]},\qquad
 \mathcal K_u^{s,t}[m]\lesssim\sup_{k\geq1}L^{k(s-\sigma)}.
\]
Both are finite under the condition in $\mathrm{(i)}$.

\par\medskip
\noindent$\mathrm{(ii)}$ Near $F$, the weight in Lemma~\ref{lem:separated-weight}
is comparable to $\operatorname{dist}(x,F)^{(p-1)b}$. Since
$\mathcal F_k\subset\mathbb Z^n$ and $g_0$ is a nonnegative Schwartz function,
\[
 |f_k(x)|=\sum_{l\in\mathcal F_k}g_0(L^kx-l)
 \leq\sup_{y\in\mathbb R^n}\sum_{l\in\mathbb Z^n}g_0(y-l)<\infty,
 \qquad x\in\mathbb R^n,\quad k\in\mathbb N.
\]
Also, since $L^{-k}l\in F$ for $l\in\mathcal F_k$,
\begin{equation}\label{eq:packet-input-distance}
 \operatorname{dist}(x,F)^{(p-1)b}
 \leq L^{-k(p-1)b}|L^kx-l|^{(p-1)b},\qquad l\in\mathcal F_k.
\end{equation}
Let $U_F$ be a sufficiently small fixed neighborhood of $F$, with
positive distance from $E\cup\{z_1,z_2\}$, where $z_1=16\vec e_1$ and
$z_2=24\vec e_1$ are the two points used for the point singularities
in \eqref{eq:patched-weight}. The uniform bound on $|f_k|$ and
\eqref{eq:packet-input-distance} give
\[
 \begin{split}
 \int_{U_F}|f_k(x)|^pw(x)\dd x
 &\lesssim L^{-k(p-1)b}\sum_{l\in\mathcal F_k}
       \int_{\mathbb R^n}g_0(L^kx-l)|L^kx-l|^{(p-1)b}\dd x\\
 &=L^{k(-n-(p-1)b)}\#\mathcal F_k
       \int_{\mathbb R^n}g_0(y)|y|^{(p-1)b}\dd y
 \lesssim L^{k(h-n-(p-1)b)}.
 \end{split}
\]
On $U_F^c$, Schwartz decay gives
$|f_k(x)|\lesssim_M L^{k(h-M)}(1+|x|)^{-M}$.
Since $w$ is locally integrable and bounded at infinity, choosing $M$ large gives
\[
 \int_{U_F^c}|f_k(x)|^pw(x)\dd x
 \lesssim_M L^{kp(h-M)}\int_{\mathbb R^n}(1+|x|)^{-Mp}w(x)\dd x
 \lesssim L^{k(h-n-(p-1)b)}.
\]
Adding the integrals over $U_F$ and $U_F^c$ proves
\eqref{eq:input-train}.

The output is exactly
\[
 T_mf_k(x)=A_k e^{2\pi iL^kx\cdot \vec e_1}
 \sum_{l\in\mathcal F_k}\sum_{\nu\in D_k}(g_0*g_0)(L^kx-l-\nu).
\]
Since $\vec e-l\in D_k$ for $\vec e\in\mathcal E_k$, $l\in\mathcal F_k$,
$|T_mf_k(x)|\geq cA_k L^{kh}$ on each disjoint ball
$|L^kx-\vec e|<\varepsilon_0$, where $w(x)\gtrsim L^{ka}$. Consequently,
\[
 \|T_mf_k\|_{L^p(w)}^p
 \geq\sum_{\vec e\in\mathcal E_k}
       \int_{|L^kx-\vec e|<\varepsilon_0}|T_mf_k(x)|^pw(x)\dd x
 \gtrsim\#\mathcal E_k\,(A_k L^{kh})^p L^{k(a-n)}
 =A_k^p L^{k(ph+h+a-n)}.
\]
Using \eqref{eq:input-train} and $A_k=L^{k(-\sigma-H/u)}$, we obtain
\[
 \frac{\|T_mf_k\|_{L^p(w)}}{\|f_k\|_{L^p(w)}}
 \gtrsim A_k L^{k(h+a/p+b/p')}=L^{k(G-\sigma)},
\]
which is \eqref{eq:sharpness-growth}.
\end{proof}

\begin{proof}[Proof of Theorem~\ref{thm:power-sharp}]
Let $\vec e_1=(1,0,\ldots,0)\in\mathbb R^n$.
Use the function $g_0$ chosen before Lemma~\ref{lem:packet-family}.
\par\medskip
\noindent$\mathrm{(i)}$ Let $1<p<\infty$.

\smallskip
\noindent\textbf{Case 1.} $0<u\leq1$.
In this case, $s_p(u)=\Delta$.
In \eqref{eq:patched-weight}, take
\[
 E=\{0\},\quad F=\{8\vec e_1\},\quad a=\delta,\quad
 b=\widetilde\delta,\quad z_1=16\vec e_1,\quad z_2=24\vec e_1.
\]
Let $w$ be the weight constructed in Lemma~\ref{lem:separated-weight}
with these choices. Then $wI_N\in\mathcal A_p$ has smallest
$\mathcal A_p$-dimension $\delta$; its dual has smallest
$\mathcal A_{p'}$-dimension $\widetilde\delta$. Moreover,
$w\in RH_{\rho_1}$ and $w^{-1/(p-1)}\in RH_{\rho_2}$. Near $0$ and $8\vec e_1$,
respectively,
\begin{equation}\label{eq:point-weight-local}
 w(x)\asymp|x|^{-\delta},\qquad
 w(x)\asymp|x-8\vec e_1|^{(p-1)\widetilde\delta}.
\end{equation}
Take $\psi\in C_c^\infty$ equal to one on
$\supp\widehat g_0(\cdot-\vec e_1)$, with support in a slightly larger ball
about $\vec e_1$. Fix $\max\{s,0\}<\sigma<\Delta$ and set
\begin{equation}\label{eq:point-symbol}
 m(\xi)=\sum_{k=1}^{\infty}L^{-k\sigma}
             e^{16\pi i\xi_1}\psi(\xi/L^k).
\end{equation}
The supports in frequency are disjoint, so $m\in L^\infty$. Let $m_k$
denote the $k$th summand in \eqref{eq:point-symbol}. Then
\[
 \bigl[m_k(2^j\cdot)\varphi\bigr]^\vee(x)
 =L^{-k\sigma}
 \bigl[\psi((2^j/L^k)\cdot)\varphi\bigr]^\vee
       (x+8\cdot2^j\vec e_1).
\]
The product is zero unless $2^j\asymp L^k$. For these pairs $(j,k)$,
$2^j/L^k$ takes only finitely many values, so the functions
$[\psi((2^j/L^k)\cdot)\varphi]^\vee$ have uniform Schwartz bounds.
Since $|8\cdot2^j\vec e_1|\asymp L^k$, the annular estimate
\eqref{eq:packet-annular-decay} for a single center gives
\[
 \left\|\bigl[m_k(2^j\cdot)\varphi\bigr]^\vee\right\|_{K_u^{s,t}}
 \lesssim L^{k(s-\sigma)}.
\]
Hence
$\mathcal K_u^{s,t}[m]\lesssim\sup_{k\geq1}L^{k(s-\sigma)}<\infty$.
Take
\[
 f_k(x)=e^{2\pi iL^kx_1}g_0(L^k(x-8\vec e_1)),\qquad
 T_mf_k(x)=L^{-k\sigma}f_k(x+8\vec e_1).
\]
Fix $r>0$ small enough that \eqref{eq:point-weight-local} holds on
$B(0,r)$ and $B(8\vec e_1,r)$, respectively. For
$z\in\{0,8\vec e_1\}$ and any sufficiently large $M$, the Schwartz
decay of $g_0$ gives
\[
 \begin{aligned}
 \int_{|x-z|\geq r}|g_0(L^k(x-z))|^p w(x)\dd x
 &\lesssim_{M,r} L^{-kM}
 \int_{\mathbb R^n}(1+|x-z|)^{-M}w(x)\dd x
 \lesssim_{M,r} L^{-kM},
\end{aligned}\]
and
\[
\begin{aligned} \int_{|x|\geq r}|T_mf_k(x)|^p w(x)\dd x
 &=L^{-kp\sigma}\int_{|x|\geq r}|g_0(L^kx)|^p w(x)\dd x
 \lesssim_{M,r} L^{-k(M+p\sigma)},
\end{aligned}
\]
since $w$ is locally integrable and bounded outside a sufficiently
large ball by \eqref{eq:patched-weight}. By \eqref{eq:point-weight-local}
and a change of variables, we obtain
\[
 \begin{aligned}
 \int_{B(8\vec e_1,r)} |f_k(x)|^p w(x)\dd x
 &\asymp L^{-k[n+(p-1)\widetilde\delta]}
     \int_{|y|<rL^k}|g_0(y)|^p|y|^{(p-1)\widetilde\delta}\dd y,
\end{aligned}\]
and
\[
\begin{aligned} \int_{B(0,r)} |T_mf_k(x)|^p w(x)\dd x
 &\asymp L^{k(-p\sigma-n+\delta)}
     \int_{|y|<rL^k}|g_0(y)|^p|y|^{-\delta}\dd y.
\end{aligned}
\]
By monotone convergence, for each
$\gamma\in\{(p-1)\widetilde\delta,-\delta\}$ and all sufficiently large $k$,
\[
 \tfrac12\int_{\mathbb R^n}|g_0(y)|^p|y|^\gamma\dd y
 \leq\int_{|y|<rL^k}|g_0(y)|^p|y|^\gamma\dd y
 \leq\int_{\mathbb R^n}|g_0(y)|^p|y|^\gamma\dd y.
\]
Taking $M>n+(p-1)\widetilde\delta$ and using the estimates above, we have
\[
 \begin{aligned}
 \frac{\int_{|x-8\vec e_1|\geq r}|f_k(x)|^p w(x)\dd x}
      {\int_{B(8\vec e_1,r)}|f_k(x)|^p w(x)\dd x}
 &\lesssim L^{-k(M-n-(p-1)\widetilde\delta)}\xrightarrow{k\to\infty}0,
\end{aligned}\]
and
\[
\begin{aligned} \frac{\int_{|x|\geq r}|T_mf_k(x)|^p w(x)\dd x}
      {\int_{B(0,r)}|T_mf_k(x)|^p w(x)\dd x}
 &\lesssim L^{-k(M-n+\delta)}\xrightarrow{k\to\infty}0.
\end{aligned}
\]
Adding the two contributions for each norm gives
\[
 \begin{aligned}
 \|f_k\|_{L^p(w)}^p
 &\asymp L^{k(-n-(p-1)\widetilde\delta)}
       \int_{\mathbb R^n}|g_0(y)|^p|y|^{(p-1)\widetilde\delta}\dd y,
\end{aligned}\]
and
\[
\begin{aligned} \|T_mf_k\|_{L^p(w)}^p
 &\asymp L^{k(-p\sigma-n+\delta)}
       \int_{\mathbb R^n}|g_0(y)|^p|y|^{-\delta}\dd y.
\end{aligned}
\]
Both integrals are finite and positive, since $\delta<n$ and
$g_0\in\mathcal S\setminus\{0\}$. Therefore
\[
 \frac{\|T_mf_k\|_{L^p(w)}}{\|f_k\|_{L^p(w)}}
 \asymp L^{k([\delta+(p-1)\widetilde\delta]/p-\sigma)}
 =L^{k(\Delta-\sigma)}\xrightarrow{k\to\infty}\infty.
\]
Using \eqref{eq:annular-besov}, we obtain the same divergence in every
$\dot B_p^{\alpha,q}(w)$.

\par\medskip
\noindent\textbf{Case 2.} $u>1$.
An equivalent formula for
\eqref{eq:S} is
\begin{equation*}
 \begin{gathered}
 F(\lambda)=\frac{\min\{\delta,\lambda/\rho_1\}}p
       +\frac{\min\{\widetilde\delta,\lambda/\rho_2\}}{p'}
       +(n-\lambda)(1-1/u),\\
 s_p(u)=\max_{0\leq\lambda\leq\max\{\delta\rho_1,\widetilde\delta\rho_2\}}F(\lambda).
 \end{gathered}
\end{equation*}
The function $F$ is affine between its possible breakpoints, and
\[
 \begin{split}
 F(0)&=n(1-1/u),\\
 F(\min\{\delta\rho_1,\widetilde\delta\rho_2\})
 &=\min\{\delta\rho_1,\widetilde\delta\rho_2\}
   \left(\frac1{p\rho_1}+\frac1{p'\rho_2}\right)\\
 &\quad +(n-\min\{\delta\rho_1,\widetilde\delta\rho_2\})(1-1/u),\\
 F(\max\{\delta\rho_1,\widetilde\delta\rho_2\})
 &=\Delta+(n-\max\{\delta\rho_1,\widetilde\delta\rho_2\})(1-1/u).
 \end{split}
\]
Their maximum is \eqref{eq:S}. Choose $\lambda\in(0,\max\{\delta\rho_1,\widetilde\delta\rho_2\}]$ with
$F(\lambda)>s$; if the maximum is at zero, choose a sufficiently small
positive $\lambda$. Set
\begin{equation*}
 a=\min\{\delta,\lambda/\rho_1\},\qquad
 b=\min\{\widetilde\delta,\lambda/\rho_2\}.
\end{equation*}
Then $a+b>0$ and $\max\{a\rho_1,b\rho_2\}=\lambda<n$.
Choose the Cantor parameters from Subsection~\ref{subsec:cantor-packets}
so that $h$ approaches $n-\lambda$ from below and $H-h\to0$. Then
\[
 \begin{aligned}
 G&=\frac ap+\frac b{p'}+h-\frac Hu
 \xrightarrow[H-h\to0]{h\uparrow n-\lambda}F(\lambda)>s,
\end{aligned}\]
and
\[
\begin{aligned} G-H(1-1/u)&=\frac ap+\frac b{p'}+h-H
 \xrightarrow[H-h\to0]{h\uparrow n-\lambda}\frac ap+\frac b{p'}>0.
\end{aligned}
\]
Fix the Cantor parameters so that $G>s$ and $G>H(1-1/u)\geq0$,
and choose
\[
 \max\{s,H(1-1/u),0\}<\sigma<G.
\]
Now take $w$ from Lemma~\ref{lem:separated-weight} and the fixed symbol
$m$ from \eqref{eq:fixed-symbol}. Parts \textup{(i)} and \textup{(ii)} of
Lemma~\ref{lem:packet-family} give
\[
 \mathcal K_u^{s,t}[m]+\|m\|_{L^\infty(\mathbb R^n)}<\infty,\qquad
 \frac{\|T_mf_k\|_{L^p(w)}}{\|f_k\|_{L^p(w)}}
 \gtrsim L^{k(G-\sigma)}\xrightarrow{k\to\infty}\infty.
\]
The $\mathcal A_p$- and $\mathcal A_{p'}$-dimensions are attained by
Lemma~\ref{lem:separated-weight}~\textup{(i)};
\eqref{eq:annular-besov} transfers the divergence to every
$\dot B_p^{\alpha,q}(w)$.

\par\medskip
\noindent$\mathrm{(ii)}$ Let $0<p\leq1$.

\smallskip
\noindent\textbf{Case 1.} $\delta>0$ and $0<u\leq p$.
Take $w(x)=1+|x|^{-\delta}$. The power weight
$|x|^{-\delta}$ has smallest $A_1$-dimension $\delta$;
see \cite[Section~2.2]{BHYY1}. Adding the constant weight preserves
the dimension upper bound, by the finite-sum estimate in the proof of
Lemma~\ref{lem:separated-weight}.
Since $\delta\rho<n$, the power-weight averages in
\eqref{eq:distance-average} and Minkowski's inequality give
$w\in RH_\rho$.
For a unit cube $P$ centered at the origin and $Q=\lambda^{-1}P$,
\[
 \left(\avint_Qw(x)\dd x\right)
 \esssup_{y\in P}w(y)^{-1}\asymp\lambda^\delta,
 \qquad\lambda\geq1.
\]
Thus no smaller $A_1$-dimension is possible.

Fix $\max\{s,0\}<\sigma<\delta/p$ and use \eqref{eq:point-symbol}
and the input $f_k$ from \textup{(i)}. The same change of variables gives
\[
 \|f_k\|_{L^p(w)}^p\asymp L^{-kn},\qquad
 \|T_mf_k\|_{L^p(w)}^p\asymp L^{k(-p\sigma-n+\delta)},\qquad
 \frac{\|T_mf_k\|_{L^p(w)}}{\|f_k\|_{L^p(w)}}
 \asymp L^{k(\delta/p-\sigma)}\xrightarrow{k\to\infty}\infty.
\]

\par\medskip
\noindent\textbf{Case 2.} $\delta>0$ and $u>p$.
Observe that
\begin{equation}\label{eq:dual-Sp}
 s_p(u)=\max_{0\leq\lambda\leq\delta\rho}
       \frac1p\left[\lambda/\rho+(n-\lambda)(1-p/u)\right].
\end{equation}
Choose $0<\lambda\leq\delta\rho$ for which the expression in
\eqref{eq:dual-Sp} exceeds $s$, and put $a=\lambda/\rho$.
Take the Cantor set $E$ from Subsection~\ref{subsec:cantor-packets}, with
$h<n-\lambda$ sufficiently close to $n-\lambda$.
For $k\in\mathbb N$, put
\[
 D_k=\mathcal E_k-8L^k\vec e_1,\qquad H=h,\qquad
 G=\frac ap+h\left(\frac1p-\frac1u\right).
\]
Then, as $L\to\infty$ with $L$ and $K$ chosen as at the beginning of
Subsection~\ref{subsec:cantor-packets} so that $h$ approaches
$n-\lambda$ from below,
\[
 G\longrightarrow\frac1p[\lambda/\rho+(n-\lambda)(1-p/u)]>s.
\]
Moreover,
\[
 G-h(1-1/u)=\frac ap+h\left(\frac1p-1\right)>0.
\]
Choose $L$ and $K$ so that $G>s$, and then take
$\max\{s,h(1-1/u),0\}<\sigma<G$.
Let $w$ be as in \eqref{eq:patched-quasi}, with $z_1=16\vec e_1$.
Use the kernel formula \eqref{eq:packet-kernel} with
$D_k=\mathcal E_k-8L^k\vec e_1$ and
$A_k=L^{k(-\sigma-h/u)}$, and set $m=\sum_{k=1}^\infty m_k$.
The proof of Lemma~\ref{lem:packet-family}~\textup{(i)} applies to these
separated centers and gives $m\in L^\infty$ and
$\mathcal K_u^{s,t}[m]<\infty$.

For $f_k(x)=e^{2\pi iL^kx_1}g_0(L^k(x-8\vec e_1))$, the output is
\[
 T_mf_k(x)=A_k e^{2\pi iL^kx_1}
       \sum_{\vec e\in\mathcal E_k}(g_0*g_0)(L^kx-\vec e).
\]
The input $f_k$ is centered at $8\vec e_1$. Since $8\vec e_1$ is separated
from $E\cup\{z_1\}$, we have $w\asymp1$ in a fixed neighborhood of
$8\vec e_1$. For each $\vec e\in\mathcal E_k$, consider the ball
$B(L^{-k}\vec e,\varepsilon_0 L^{-k})$, whose center lies in $E$.
The centers are at least $L^{-k}$ apart, so the balls are pairwise
disjoint because $2\varepsilon_0<1$. On each ball,
$w(x)\gtrsim L^{ka}$ and $|T_mf_k(x)|\gtrsim A_k$. Hence
\[
 \|f_k\|_{L^p(w)}^p\lesssim L^{-kn},\qquad
 \|T_mf_k\|_{L^p(w)}^p\gtrsim A_k^p L^{k(h+a-n)},\qquad
 \frac{\|T_mf_k\|_{L^p(w)}}{\|f_k\|_{L^p(w)}}
 \gtrsim L^{k(G-\sigma)}\xrightarrow{k\to\infty}\infty.
\]
The weight has smallest $A_1$-dimension $\delta$ and belongs to $RH_\rho$
by \eqref{eq:patched-quasi}; \eqref{eq:annular-besov} gives the Besov assertion.

\par\medskip
\noindent\textbf{Case 3.} $\delta=0$.
We complete this case after the proof of Theorem~\ref{thm:critical-sharp}~\textup{(ii)} in Subsection~\ref{sec:quasi-necessity}.
\end{proof}

\section{Sharpness at the critical summability index}\label{sec:critical-sharpness}
We prove Theorem~\ref{thm:critical-sharp} in this section. For \textup{(i)}, a
$2\times2$ matrix weight treats $0<u\leq1$ in Subsection~\ref{sec:small-u};
a scalar periodic weight treats $1<u\leq\infty$ with $s_p(u)=n-n/u$
in Subsection~\ref{sec:baseline}. Subsection~\ref{sec:quasi-necessity}
proves \textup{(ii)} for $0<p\leq1$.

\subsection{The case \texorpdfstring{$0<u\leq1$ and $1<p<\infty$}{0 < u <= 1 and 1 < p < infinity}}\label{sec:small-u}
To prove Theorem~\ref{thm:critical-sharp}~\textup{(i)} for $0<u\leq1$,
we construct a $2\times2$
weight from a thin Cantor set.

\begin{lemma}\label{lem:separated-profile-estimates}
Let $\Lambda\subset\mathbb R^n$ have pairwise distances at least $d>0$,
and let $\{g_\nu\}_{\nu\in\Lambda}$ satisfy uniform Schwartz bounds.
For $0<p<\infty$, $M>0$, and finitely supported coefficients $c_\nu$,
\[
 \left|\sum_{\nu\in\Lambda}c_\nu g_\nu(x-\nu)\right|^p
 \lesssim\sum_{\nu\in\Lambda}|c_\nu|^p(1+|x-\nu|)^{-M}.
\]
The constant is independent of the coefficients and the number of centers.
\end{lemma}
\begin{proof}
Separation gives
$\sup_x\sum_{\nu\in\Lambda}(1+|x-\nu|)^{-n-1}\lesssim1$.
For $p\leq1$, use subadditivity. For $p>1$, H\"older's inequality gives
\[
 \left(\sum_\nu|c_\nu g_\nu(x-\nu)|\right)^p
 \leq\left(\sum_\nu(1+|x-\nu|)^{-n-1}\right)^{p-1}
 \sum_\nu |c_\nu|^p|g_\nu(x-\nu)|^p
                  (1+|x-\nu|)^{(n+1)(p-1)}.
\]
Uniform Schwartz decay proves the estimate.
\end{proof}

\begin{proposition}\label{prop:cantor}
Fix $n\geq1$, $1<p<\infty$, $0\leq \delta,\widetilde \delta<n$ with
$\delta+\widetilde \delta>0$, and $1\leq\rho_1,\rho_2<\infty$ such that
\[
 \delta\rho_1<n,\qquad \widetilde \delta\rho_2<n.
\]
Set $\Delta=\delta/p+\widetilde\delta/p'>0$.
There exist a fixed real $2\times2$ matrix weight $W\in \mathcal A_p$ and a fixed
bounded symbol $m$ with the following properties:
\par\smallskip
\noindent$\mathrm{(i)}$ The smallest $\mathcal A_p$-dimension of $W$ is exactly $\delta$ and
the smallest $\mathcal A_{p'}$-dimension of
$\widetilde W:=W^{-1/(p-1)}$ is exactly $\widetilde \delta$.

\par\smallskip
\noindent$\mathrm{(ii)}$ $W\in\mathrm{RH}_p(\rho_1)$ and
$\widetilde W\in\mathrm{RH}_{p'}(\rho_2)$.

\par\smallskip
\noindent$\mathrm{(iii)}$ For every $0<u\leq1$ and every $1<t\leq\infty$, $\mathcal K_u^{\Delta,t}[m]<\infty$.

\par\smallskip
\noindent$\mathrm{(iv)}$ $T_m$ is unbounded on every $\dot B_p^{\alpha,q}(W)$,
$\alpha\in\mathbb R$, $0<q\leq\infty$. For $N>2$, set
\[
 W_N(x)=W(x)\oplus I_{N-2}
 =\begin{pmatrix}
 W(x)&0\\
 0&I_{N-2}
 \end{pmatrix}.
\]
Then the same multiplier $T_m$ is unbounded on $\dot B_p^{\alpha,q}(W_N)$
for every $\alpha\in\mathbb R$ and $0<q\leq\infty$.
\end{proposition}
\begin{proof}
Set $a=\delta/p$ and $b=\widetilde\delta/p'$, so that $\Delta=a+b$.

\noindent$\mathrm{(i)}$
Let $\vec e_1=(1,0,\ldots,0)\in\mathbb R^n$.
Choose a sufficiently large dyadic integer $L_0\geq16$ such that
\[
 h:=\frac{\log2}{\log L_0}
 <\min\{1,n-\delta\rho_1,n-\widetilde \delta\rho_2\},
 \qquad L_0^{\Delta}\geq4.
\]
Let
\[
 E=\left\{\sum_{j=1}^{\infty}\varepsilon_jL_0^{-j}\vec e_1:
              \varepsilon_j\in\{0,1\}\right\}\subset\mathbb R^n,
 \qquad d_E(x)=\operatorname{dist}(x,E).
\]
On $E$ define the real-valued function
\[
 \beta_E\left(\sum_{j=1}^{\infty}\varepsilon_jL_0^{-j}\vec e_1\right)
 =\sum_{j=1}^{\infty}\varepsilon_jL_0^{-j\Delta}.
\]
For each $x\in\mathbb R^n$, choose $\pi_E(x)\in E$ such that
$|x-\pi_E(x)|=d_E(x)$. If several points attain this distance, choose
the one with the smallest first coordinate. Since $E$ lies on the first
coordinate axis, the first coordinate of $\pi_E(x)$ depends only on
$x_1$ and is nondecreasing in $x_1$. Thus $\pi_E$ is measurable. Set
$\beta(x)=\beta_E(\pi_E(x))$.
For $x\notin E$ put
\begin{equation*}
 F(x)=\begin{pmatrix}
 d_E(x)^{-a}&\beta(x)d_E(x)^{-a}\\
 0&d_E(x)^b
 \end{pmatrix},\qquad W(x)=(F(x)^*F(x))^{p/2}.
\end{equation*}
The values of $W$ on the null set $E$ may be chosen positive definite.

Let $c_Q$ denote the center of $Q$. By \eqref{eq:distance-average} for
$\gamma<0$ and the covering argument below for $\gamma\geq0$, we have
\begin{equation}\label{eq:ct-moments}
 \avint_Q d_E(x)^\gamma\dd x
 \asymp \bigl(\ell(Q)+d_E(c_Q)\bigr)^\gamma,
 \qquad \gamma>-(n-h).
\end{equation}
Indeed, if $d_E(c_Q)\geq2\sqrt n\,\ell(Q)$, then $d_E(x)\asymp\ell(Q)+d_E(c_Q)$
for every $x\in Q$.
If $d_E(c_Q)<2\sqrt n\,\ell(Q)$, then
$\ell(Q)+d_E(c_Q)\asymp\ell(Q)$. Thus, by these comparisons and
\eqref{eq:tube},
\[
 |Q\cap\{d_E<\tau \bigl(\ell(Q)+d_E(c_Q)\bigr)\}|\leq C\tau^{n-h}|Q|
 \qquad \text{for every cube }Q\text{ and }0<\tau<1.
\]
Choose $\tau_0>0$ so that $C\tau_0^{n-h}\leq1/2$ and set
$G_Q=\{x\in Q:d_E(x)\geq\tau_0\bigl(\ell(Q)+d_E(c_Q)\bigr)\}$. Since $d_E(x)\lesssim \bigl(\ell(Q)+d_E(c_Q)\bigr)$ on $Q$,
\[
 \begin{gathered}
 |G_Q|\geq|Q|/2,\qquad
 \tau_0\bigl(\ell(Q)+d_E(c_Q)\bigr)\leq d_E(x)\leq C\bigl(\ell(Q)+d_E(c_Q)\bigr),\quad x\in G_Q,\\
 \avint_Qd_E(x)^\gamma\dd x\asymp \bigl(\ell(Q)+d_E(c_Q)\bigr)^\gamma,\quad \gamma\geq0.
 \end{gathered}
\]

Let $x,y\in E$ be distinct. Let $j\in\mathbb N$ be such that their
first $j-1$ digits agree and their $j$th digits differ. Then
\[
 |x-y|\asymp L_0^{-j},\qquad
 |\beta_E(x)-\beta_E(y)|
 \leq\sum_{l=j}^{\infty}L_0^{-l\Delta}
 =\frac{L_0^{-j\Delta}}{1-L_0^{-\Delta}}
 \lesssim|x-y|^\Delta.
\]
For every $z\in E$,
\begin{equation}\label{eq:ct-flat}
 |\beta(x)-\beta_E(z)|\leq C|x-z|^{\Delta},
\end{equation}
since $|\pi_E(x)-z|\leq2|x-z|$.
If $P=\lambda Q$, $\lambda\geq1$, then
\begin{equation}\label{eq:ct-cube-osc}
 |\beta(x)-\beta(y)|\leq C\bigl(\lambda\ell(Q)+d_E(c_Q)\bigr)^{\Delta},
 \qquad x\in Q,\quad y\in P.
\end{equation}
Indeed $|\pi_E(x)-\pi_E(y)|\leq d_E(x)+|x-y|+d_E(y)\lesssim \bigl(\lambda\ell(Q)+d_E(c_Q)\bigr)$.
\par\medskip
Since $\beta$ is bounded and $ap=\delta<n-h$,
$\|W(x)\|\lesssim d_E(x)^{-ap}+d_E(x)^{bp}$ is locally integrable by
\eqref{eq:ct-moments}.
By polar decomposition, $F(x)=U(x)W^{1/p}(x)$ for $x\notin E$,
where $U(x)$ is unitary. Hence
$(F(x)^{-1})^*=U(x)W^{-1/p}(x)$ and
$F(x)F(y)^{-1}=U(x)W^{1/p}(x)W^{-1/p}(y)U(y)^*$ for $x,y\notin E$.
Since unitary matrices preserve vector norms and multiplication on
either side by a unitary matrix preserves the operator norm, we obtain
\begin{equation}\label{eq:ct-polar}
 \begin{gathered}
 |W^{1/p}(x)\vec e|=|F(x)\vec e|,\qquad
 |W^{-1/p}(x)\vec e|=\left|\bigl(F(x)^{-1}\bigr)^*\vec e\right|,\\
 \|W^{1/p}(x)W^{-1/p}(y)\|=\|F(x)F(y)^{-1}\|.
 \end{gathered}
\end{equation}
Direct multiplication yields
\[
 F(x)F(y)^{-1}=
 \begin{pmatrix}
 d_E(x)^{-a}d_E(y)^a&
 d_E(x)^{-a}d_E(y)^{-b}(\beta(x)-\beta(y))\\
 0&d_E(x)^bd_E(y)^{-b}
 \end{pmatrix}.
\]
For $P=\lambda Q$, \eqref{eq:ct-moments} and \eqref{eq:ct-cube-osc}
give the following normalized mixed norms for the three entries:
\[
 \begin{split}
 &\left(\avint_Qd_E(x)^{-ap}\dd x\right)^{1/p}
  \left(\avint_Pd_E(y)^{ap'}\dd y\right)^{1/p'}
 \asymp \bigl(\ell(Q)+d_E(c_Q)\bigr)^{-a}\bigl(\lambda\ell(Q)+d_E(c_Q)\bigr)^a,\\
 &\left(\avint_Qd_E(x)^{-ap}\dd x\right)^{1/p}
  \left(\avint_Pd_E(y)^{-bp'}\dd y\right)^{1/p'}\bigl(\lambda\ell(Q)+d_E(c_Q)\bigr)^\Delta
 \lesssim
 \left(\frac{\lambda\ell(Q)+d_E(c_Q)}{\ell(Q)+d_E(c_Q)}\right)^a,\\
 &\left(\avint_Qd_E(x)^{bp}\dd x\right)^{1/p}
  \left(\avint_Pd_E(y)^{-bp'}\dd y\right)^{1/p'}
 \asymp \bigl(\ell(Q)+d_E(c_Q)\bigr)^b\bigl(\lambda\ell(Q)+d_E(c_Q)\bigr)^{-b}.
 \end{split}
\]

Since $1\leq \bigl(\lambda\ell(Q)+d_E(c_Q)\bigr)/\bigl(\ell(Q)+d_E(c_Q)\bigr)\leq\lambda$, this proves
\begin{equation}\label{eq:ct-dimension}
 \avint_Q\left(\avint_{\lambda Q}
  \|W^{1/p}(x)W^{-1/p}(y)\|^{p'}\dd y\right)^{p/p'}\dd x
 \leq C\lambda^{ap}=C\lambda^\delta.
\end{equation}
In particular, \eqref{eq:ct-dimension} gives $W\in \mathcal A_p$ and shows that $W$ has
$\mathcal A_p$-dimension $\delta$. For the dual weight,
\[
 \|\widetilde W^{1/p'}(x)\widetilde W^{-1/p'}(y)\|
 =\|\bigl(F(x)^{-1}\bigr)^*F(y)^*\|=\|F(y)F(x)^{-1}\|.
\]
Using the same moment estimates and $\Delta=a+b$, its normalized
$L^{p'}(Q;L^p(P))$ norm is bounded up to a constant by
\[
 2\left(\frac{\lambda\ell(Q)+d_E(c_Q)}{\ell(Q)+d_E(c_Q)}\right)^b
 +\left(\frac{\ell(Q)+d_E(c_Q)}{\lambda\ell(Q)+d_E(c_Q)}\right)^a
 \lesssim\left(\frac{\lambda\ell(Q)+d_E(c_Q)}{\ell(Q)+d_E(c_Q)}\right)^b.
\]
Taking the $p'$th power shows that $\widetilde W$ has
$\mathcal A_{p'}$-dimension $bp'=\widetilde\delta$.
To show that $\delta$ and $\widetilde\delta$ are the smallest possible
dimensions, let $Q_\varepsilon$ be centered at $0\in E$ with
side length $\varepsilon$, and let $P=\varepsilon^{-1}Q_\varepsilon$
have side length one. The diagonal entries and \eqref{eq:ct-moments} give
\begin{align*}
 \left\{\avint_{Q_\varepsilon}\left(\avint_P
 \|F(x)F(y)^{-1}\|^{p'}\dd y\right)^{p/p'}\dd x\right\}^{1/p}
 &\gtrsim \varepsilon^{-a},\\
 \left\{\avint_{Q_\varepsilon}\left(\avint_P
 \|F(y)F(x)^{-1}\|^p\dd y\right)^{p'/p}\dd x\right\}^{1/p'}
 &\gtrsim \varepsilon^{-b}.
\end{align*}
Thus $\delta$ and $\widetilde\delta$ are the smallest
$\mathcal A_p$- and $\mathcal A_{p'}$-dimensions of $W$ and
$\widetilde W$, respectively.

\par\medskip
\noindent$\mathrm{(ii)}$ To prove the directional reverse H\"older inequalities, choose
$z_Q\in E$ nearest $c_Q$.
Let $\vec e=(\zeta_1,\zeta_2)\in\mathbb C^2$.
For $x\in Q$, $|\beta(x)-\beta_E(z_Q)|\lesssim
\bigl(\ell(Q)+d_E(c_Q)\bigr)^{\Delta}$ and
$d_E(x)\lesssim\ell(Q)+d_E(c_Q)$.
For all $x\in Q$,
\[
 \begin{aligned}
 |F(x)\vec e|
 &\lesssim \left[1+\left(\frac{\ell(Q)+d_E(c_Q)}{d_E(x)}\right)^a\right]\\
 &\quad{}\times\left(
 \bigl(\ell(Q)+d_E(c_Q)\bigr)^{-a}|\zeta_1+\beta_E(z_Q)\zeta_2|
 +\bigl(\ell(Q)+d_E(c_Q)\bigr)^b|\zeta_2|
 \right).
 \end{aligned}
\]
Since $ap\rho_1<n-h$, \eqref{eq:ct-moments} gives
\[
 \avint_Q\bigl[1+(\bigl(\ell(Q)+d_E(c_Q)\bigr)/d_E(x))^a\bigr]^{p\rho_1}\dd x
 \lesssim1+\bigl(\ell(Q)+d_E(c_Q)\bigr)^{ap\rho_1}\avint_Qd_E(x)^{-ap\rho_1}\dd x
 \lesssim1.
\]
It follows that
\begin{equation}\label{eq:ct-directional-upper}
 \left(\avint_Q|F(x)\vec e|^{p\rho_1}\dd x\right)^{1/\rho_1}
 \lesssim \left(\bigl(\ell(Q)+d_E(c_Q)\bigr)^{-a}|\zeta_1+\beta_E(z_Q)\zeta_2|+\bigl(\ell(Q)+d_E(c_Q)\bigr)^b|\zeta_2|\right)^p.
\end{equation}
Recall that $G_Q=\{x\in Q:d_E(x)\geq\tau_0(\ell(Q)+d_E(c_Q))\}$.
For $x\in G_Q$, we have
\[
 \begin{aligned}
 F(x)\vec e
 &=\begin{pmatrix}
 \left(\dfrac{\ell(Q)+d_E(c_Q)}{d_E(x)}\right)^a&
 (\beta(x)-\beta_E(z_Q))\bigl(\ell(Q)+d_E(c_Q)\bigr)^{-b}d_E(x)^{-a}\\[4pt]
 0&\left(\dfrac{d_E(x)}{\ell(Q)+d_E(c_Q)}\right)^b
 \end{pmatrix}\\
 &\quad{}\times\begin{pmatrix}
 \bigl(\ell(Q)+d_E(c_Q)\bigr)^{-a}(\zeta_1+\beta_E(z_Q)\zeta_2)\\
 \bigl(\ell(Q)+d_E(c_Q)\bigr)^b\zeta_2
 \end{pmatrix}.
 \end{aligned}
\]
This matrix and its inverse are uniformly bounded on $G_Q$. Using $|G_Q|\geq|Q|/2$, we obtain
\[
 \begin{aligned}
 \avint_Q|F(x)\vec e|^p\dd x
 &\geq\frac1{|Q|}\int_{G_Q}|F(x)\vec e|^p\dd x\\
 &\gtrsim\left(
 \bigl(\ell(Q)+d_E(c_Q)\bigr)^{-a}|\zeta_1+\beta_E(z_Q)\zeta_2|
 +\bigl(\ell(Q)+d_E(c_Q)\bigr)^b|\zeta_2|
 \right)^p.
 \end{aligned}
\]
Together with \eqref{eq:ct-directional-upper} and \eqref{eq:ct-polar},
this proves $W\in\mathrm{RH}_p(\rho_1)$ uniformly in $Q,\vec e$.
For the dual weight, we have
\[
 \begin{pmatrix}0&1\\1&0\end{pmatrix}
 \bigl(F(x)^{-1}\bigr)^*
 \begin{pmatrix}0&1\\1&0\end{pmatrix}
 =\begin{pmatrix}d_E(x)^{-b}&-\beta(x)d_E(x)^{-b}\\0&d_E(x)^a\end{pmatrix}.
\]
Apply the argument above with
$(p,a,b,\beta,\rho_1)$ replaced by $(p',b,a,-\beta,\rho_2)$;
its integrability condition is $bp'\rho_2<n-h$.
By \eqref{eq:ct-polar},
\[
 \left(\avint_Q|\widetilde W^{1/p'}(x)\vec e|^{p'\rho_2}\dd x\right)^{1/\rho_2}
 \lesssim\avint_Q|\widetilde W^{1/p'}(x)\vec e|^{p'}\dd x
 ,\quad \vec e\in\mathbb C^2.
\]

\par\medskip
\noindent$\mathrm{(iii)}$ Choose a nonzero nonnegative even $\eta\in\mathcal S(\mathbb R^n)$ with
$\operatorname{supp}\widehat\eta\subset B(0,1/100)$, as in the choice of $g_0$
before Lemma~\ref{lem:packet-family}. Fix $\varepsilon_0>0$ and $c_0>0$
such that $(\eta*\eta)(x)\geq c_0$ for $|x|<\varepsilon_0$.
Let $K\geq1$ be an integer, to be fixed independently of $L,u,t$ in
\textup{(iv)}. For each integer $L\geq1$, define
\begin{equation*}
 m_L(\xi)=\widehat\eta(\xi/L_0^{L+K}-\vec e_1)
 \sum_{l=1}^L \frac{L_0^{-\Delta(L+K-l)}}{l}
 e^{-2\pi i L_0^{-l}(\xi_1-L_0^{L+K})},\qquad
 m(\xi)=\sum_{L=1}^{\infty}m_L(\xi).
\end{equation*}
The frequency supports are disjoint. Moreover
\[
 \|m_L\|_{L^\infty(\mathbb R^n)}\leq C\sum_{l=1}^L\frac{L_0^{-\Delta(L+K-l)}}l
 \leq\frac{CL_0^{-K\Delta}}{1-L_0^{-\Delta}},
\]
so $m\in L^\infty$. The normalized kernel of $m_L$ is
\[
 \kappa_L(x):=\bigl[m_L(L_0^{L+K}\,\cdot)\bigr]^\vee(x)
 =e^{2\pi ix_1}\sum_{l=1}^L
 \frac{L_0^{-\Delta(L+K-l)}}{l}\eta(x-L_0^{L+K-l}\vec e_1).
\]
The $l$th packet is centered at $L_0^{L+K-l}\vec e_1$, and these centers
have distinct distances from the origin. By \eqref{eq:packet-annular-decay},
for $0<u\leq1$,
\[
 \bigl(2^{k\Delta}\|\kappa_L\|_{L^u(B_k)}\bigr)^u
 \lesssim\sum_{l=1}^Ll^{-u}
       2^{-\varepsilon u|k-(L+K-l)\log_2 L_0|}.
\]
The indices $(L+K-l)\log_2 L_0$ are uniformly separated. Since $t/u>1$,
Young's sequence inequality gives
\[
 \|\kappa_L\|_{K_u^{\Delta,t}}^u
 \lesssim\left\|\left\{2^{-\varepsilon u|k|}\right\}_{k\in\mathbb Z}
            \right\|_{\ell^1}
       \left\|\{l^{-u}\}_{1\leq l\leq L}\right\|_{\ell^{t/u}}
 \lesssim\left\|\{1/l\}_{1\leq l\leq L}\right\|_{\ell^t}^u.
\]
The finitely many normalized cutoffs satisfy the same estimate uniformly
in $L$, so
\[
 \bigl\|[m_L(2^j\cdot)\varphi]^\vee\bigr\|_{K_u^{\Delta,t}}
 \lesssim \left\|\{1/l\}_{1\leq l\leq L}\right\|_{\ell^t}.
\]
For each $j$, only a bounded number of $L$ contribute. Taking the
supremum over $j$ gives
\begin{equation*}
 \mathcal K_u^{\Delta,t}[m]
 \leq C_{u,t}\left\|\{1/l\}_{l\geq1}\right\|_{\ell^t}<\infty,
 \qquad 0<u\leq1,\quad 1<t\leq\infty.
\end{equation*}

\par\medskip
\noindent$\mathrm{(iv)}$ \textup{Step 1.}
Let
\[
 E_L=\{x_\varepsilon=\sum_{l=1}^L\varepsilon_lL_0^{-l}\vec e_1:
                        \varepsilon\in\{0,1\}^L\}\subset E,
 \qquad \beta_\varepsilon=\sum_{l=1}^L\varepsilon_lL_0^{-l\Delta}.
\]
All centers belong to $L_0^{-L}\mathbb Z \vec e_1$ and are separated by at least $L_0^{-L}$.
Define the vector-valued Schwartz test functions by
\begin{equation}\label{eq:ct-input}
 \vec f_L(x)=e^{2\pi iL_0^{L+K}x_1}
 \sum_{\varepsilon\in\{0,1\}^L}
 L_0^{b(L+K)}\begin{pmatrix}-\beta_\varepsilon\\1\end{pmatrix}
 \eta(L_0^{L+K}(x-x_\varepsilon)).
\end{equation}
All these inputs have Fourier support in $B(L_0^{L+K}\vec e_1,L_0^{L+K}/100)$.
Recall that
\[
 F(x)=\begin{pmatrix}
 d_E(x)^{-a}&\beta(x)d_E(x)^{-a}\\
 0&d_E(x)^b
 \end{pmatrix},
 \qquad x\notin E.
\]
For each constant vector
$L_0^{b(L+K)}\bigl(\begin{smallmatrix}-\beta_\varepsilon\\1\end{smallmatrix}\bigr)$
in \eqref{eq:ct-input}, \eqref{eq:ct-flat} gives
\[
 \begin{split}
 \left|F(x)L_0^{b(L+K)}\begin{pmatrix}-\beta_\varepsilon\\1\end{pmatrix}\right|
 &\leq L_0^{b(L+K)}d_E(x)^{-a}|\beta(x)-\beta_\varepsilon|+L_0^{b(L+K)}d_E(x)^b\\
 &\lesssim (L_0^{L+K}d_E(x))^{-a}(L_0^{L+K}|x-x_\varepsilon|)^\Delta
       +(L_0^{L+K}|x-x_\varepsilon|)^b.
 \end{split}
\]
Choose $M>\max\{n,\Delta+2\}$ sufficiently large. Absorbing the
polynomial factors into the Schwartz decay of $\eta$ gives
\[
 |F(x)\vec f_L(x)|\lesssim
 \bigl[1+(L_0^{L+K}d_E(x))^{-a}\bigr]
 \sum_{\varepsilon\in\{0,1\}^L}(1+L_0^{L+K}|x-x_\varepsilon|)^{-M}.
\]

The scaled centers $L_0^{L+K}x_\varepsilon$ are separated by at least
$L_0^K$. Lemma~\ref{lem:separated-profile-estimates}
therefore gives
\[
 |F(x)\vec f_L(x)|^p\lesssim
 \bigl[1+(L_0^{L+K}d_E(x))^{-ap}\bigr]
 \sum_{\varepsilon\in\{0,1\}^L}
       (1+L_0^{L+K}|x-x_\varepsilon|)^{-M},
\]
after increasing the initial Schwartz decay exponent if necessary.
For $\vec e\in E$, splitting into balls
of radii $2^j/L_0^{L+K}$ and using \eqref{eq:ct-moments} gives, for $M>n$,
\[
 \begin{split}
 &\int_{\mathbb R^n}(1+L_0^{L+K}|x-\vec e|)^{-M}
       \bigl[1+(L_0^{L+K}d_E(x))^{-ap}\bigr]\dd x\\
 &\quad\lesssim\sum_{j=0}^{\infty}2^{-jM}
       \int_{B(\vec e,2^j/L_0^{L+K})}\bigl[1+L_0^{-ap(L+K)}d_E(x)^{-ap}\bigr]\dd x\\
 &\quad\lesssim L_0^{-n(L+K)}\sum_{j=0}^{\infty}2^{-jM}
       \bigl(2^{jn}+2^{j(n-ap)}\bigr)\lesssim L_0^{-n(L+K)}.
 \end{split}
\]
Summing over all $\varepsilon\in\{0,1\}^L$, we obtain
\[
 \|\vec f_L\|_{L^p(W)}^p
 \lesssim\sum_{\varepsilon\in\{0,1\}^L}
 \int_{\mathbb R^n}(1+L_0^{L+K}|x-x_\varepsilon|)^{-M}
       \bigl[1+(L_0^{L+K}d_E(x))^{-ap}\bigr]\dd x
 \lesssim2^LL_0^{-n(L+K)}.
\]
Therefore
\begin{equation}\label{eq:ct-input-bound}
 \|\vec f_L\|_{L^p(W)}\leq C\,2^{L/p}L_0^{-n(L+K)/p}.
\end{equation}

\par\medskip
\noindent\textup{Step 2.}
The Fourier support of $\vec f_L$ lies in
$B(L_0^{L+K}\vec e_1,L_0^{L+K}/100)$, which is disjoint from the support
of every $m_J$ with $J\ne L$. Hence
$m\widehat{\vec f_L}=m_L\widehat{\vec f_L}$. The definition of $m_L$ gives
\[
 T_m\vec f_L(x)=e^{2\pi iL_0^{L+K}x_1}
 L_0^{b(L+K)}\sum_{l=1}^L\sum_{\varepsilon\in\{0,1\}^L}\frac{L_0^{-\Delta(L+K-l)}}{l}
 \begin{pmatrix}-\beta_\varepsilon\\1\end{pmatrix}
 (\eta*\eta)\big(L_0^{L+K}(x-x_\varepsilon-L_0^{-l}\vec e_1)\big).
\]
Fix $\sigma\in\{0,1\}^L$. The term indexed by $(l,\varepsilon)$ is
centered at
\[
 x_\varepsilon+L_0^{-l}\vec e_1
 =\sum_{\substack{1\leq j\leq L\\j\ne l}}\varepsilon_jL_0^{-j}\vec e_1
 +(\varepsilon_l+1)L_0^{-l}\vec e_1.
\]
Since $\varepsilon_l+1\leq2<L_0$, the right-hand side is the finite
base-$L_0$ expansion of the new center. Thus
\[
 x_\varepsilon+L_0^{-l}\vec e_1=x_\sigma
 \quad\Longleftrightarrow\quad
 \varepsilon_l=0,\quad \sigma_l=1,\quad
 \varepsilon_j=\sigma_j\ \text{for all }j\ne l.
\]
For every such pair $(l,\varepsilon)$,
\[
 \beta_\sigma-\beta_\varepsilon=L_0^{-l\Delta},\qquad
 \frac{L_0^{-\Delta(L+K-l)}}{l}(\beta_\sigma-\beta_\varepsilon)=\frac{L_0^{-\Delta(L+K)}}l.
\]
Pair each sequence $\sigma$ with $(1-\sigma_1,\ldots,1-\sigma_L)$. Then
\[
 \sum_{\substack{1\leq l\leq L\\\sigma_l=1}}\frac1l
 +\sum_{\substack{1\leq l\leq L\\\sigma_l=0}}\frac1l
 =\sum_{l=1}^L\frac1l.
\]
Consequently,
\[
 \#\left\{\sigma\in\{0,1\}^L:
 \sum_{\substack{1\leq l\leq L\\\sigma_l=1}}\frac1l
 \geq\frac12\sum_{l=1}^L\frac1l\right\}\geq2^{L-1}.
\]

For $|x-x_\sigma|\leq\varepsilon_0/L_0^{L+K}$, \eqref{eq:ct-flat} gives
\[
 \frac{|\beta(x)-\beta_\sigma|}{L_0^{-l\Delta}}
 \leq C\left(\frac{\varepsilon_0}{L_0^{L+K-l}}\right)^\Delta
 \leq C\varepsilon_0^\Delta L_0^{-K\Delta}
 ,\quad 1\leq l\leq L,
\]
provided $C\varepsilon_0^\Delta L_0^{-K\Delta}\leq1/4$. The terms centered
at $x_\sigma$ then contribute
at least
\[
 cL_0^{-a(L+K)}d_E(x)^{-a}\sum_{\substack{1\leq l\leq L\\\sigma_l=1}}\frac1l
 =c(L_0^{L+K}d_E(x))^{-a}\sum_{\substack{1\leq l\leq L\\\sigma_l=1}}\frac1l
\]
to the first component of $F(x)T_m\vec f_L(x)$.
For a remaining pair, write
$x_\varepsilon+L_0^{-l}\vec e_1-x_\sigma=k L_0^{-L}\vec e_1$, where
$k\in\mathbb Z\setminus\{0\}$. For $|x-x_\sigma|<\varepsilon_0/L_0^{L+K}$,
\eqref{eq:ct-flat} and $L_0^{-L}\leq L_0^{-l}$ give
\[
 |\beta(x)-\beta_\varepsilon|\lesssim L_0^{-l\Delta}(1+|k|)^\Delta,
 \qquad L_0^{L+K}|x-x_\varepsilon-L_0^{-l}\vec e_1|\gtrsim L_0^K|k|.
\]
For each $l,k$ there is at most one such pair. Using the Schwartz
bound with the same $M>\Delta+2$, we obtain
\begin{equation*}
 \begin{split}
 &L_0^{b(L+K)}d_E(x)^{-a}\sum_{l=1}^L\sum_{\substack{\varepsilon\in\{0,1\}^L\\
                x_\varepsilon+L_0^{-l}\vec e_1\ne x_\sigma}}
 \frac{L_0^{-\Delta(L+K-l)}}{l}|\beta(x)-\beta_\varepsilon|
 \left|(\eta*\eta)\bigl(L_0^{L+K}(x-x_\varepsilon-L_0^{-l}\vec e_1)\bigr)\right|\\
 &\quad\leq C_M(L_0^{L+K}d_E(x))^{-a}\sum_{l=1}^L\frac1l
 \sum_{k\in\mathbb Z\setminus\{0\}}
 (1+|k|)^\Delta(1+L_0^K|k|)^{-M}\\
 &\quad\leq C_M(L_0^{L+K}d_E(x))^{-a}L_0^{-KM}\sum_{l=1}^L\frac1l.
 \end{split}
\end{equation*}
The constants in these estimates are independent of $K,L$. Fix $K$ once so that
\[
 C\varepsilon_0^\Delta L_0^{-K\Delta}\leq\tfrac14,\qquad
 C_ML_0^{-KM}\leq\tfrac c4.
\]
Once $K$ is fixed, the symbol $m$ in \textup{(iii)} is fixed.
For each $\sigma\in\{0,1\}^L$ satisfying
$\sum_{l:\,\sigma_l=1}1/l\geq(1/2)\sum_{l=1}^L1/l$ and for almost every
$x\in B(x_\sigma,\varepsilon_0/L_0^{L+K})$, we have
$0<d_E(x)\leq|x-x_\sigma|<\varepsilon_0/L_0^{L+K}$.
Using \eqref{eq:ct-polar} and the preceding bounds, we obtain
\[
 \begin{split}
 |W^{1/p}(x)T_m\vec f_L(x)|
 &\geq(L_0^{L+K}d_E(x))^{-a}\left[
       c\sum_{\substack{1\leq l\leq L\\\sigma_l=1}}\frac1l
       -C_ML_0^{-KM}\sum_{l=1}^L\frac1l\right]\\
 &\geq\tfrac c4(L_0^{L+K}d_E(x))^{-a}\sum_{l=1}^L\frac1l
 \gtrsim\sum_{l=1}^L\frac1l
 \end{split}
\]
on each of at least $2^{L-1}$ disjoint balls of radius
$\varepsilon_0/L_0^{L+K}$. Integrating on these disjoint balls gives
\[
 \|T_m\vec f_L\|_{L^p(W)}^p
 \gtrsim2^LL_0^{-n(L+K)}\left(\sum_{l=1}^L\frac1l\right)^p.
\]
Using \eqref{eq:ct-input-bound} and
$\sum_{l=1}^L1/l\geq\int_1^{L+1}\dd t/t=\log(L+1)$, we obtain
\begin{equation}\label{eq:ct-output-bound}
 \frac{\|T_m\vec f_L\|_{L^p(W)}}{\|\vec f_L\|_{L^p(W)}}
 \geq c\sum_{l=1}^L\frac1l\geq c\log(L+1)\longrightarrow\infty.
\end{equation}

Both $\vec f_L$ and $T_m\vec f_L$ have Fourier support in
$B(L_0^{L+K}\vec e_1,L_0^{L+K}/100)$. Using \eqref{eq:annular-besov} and
\eqref{eq:ct-output-bound}, we obtain the assertion for every
$\alpha\in\mathbb R$ and $0<q\leq\infty$.

For $N>2$, take $W\oplus I_{N-2}$ and append zero components to
$\vec f_L$. This proves Theorem~\ref{thm:critical-sharp}~\textup{(i)}
when $0<u\leq1$.
\end{proof}

\subsection{The case \texorpdfstring{$1<u\leq\infty$, $1<p<\infty$, and $s_p(u)=n-n/u$}{1 < u <= infinity, 1 < p < infinity, and s\_p(u) = n - n/u}}\label{sec:baseline}
The next construction gives a single bounded smooth symbol for every
$t>1$ at $u=\infty$. The Herz embedding (Lemma~\ref{lem:herz-embeddings}~\textup{(iii)})
then covers the entire branch
$s_p(u)=n-n/u$, $1<u\leq\infty$.

\begin{proposition}\label{prop:periodic}
Fix $n\geq1$, $1<p<\infty$, $0\leq \delta,\widetilde \delta<n$ with
$\delta+\widetilde \delta>0$, and $1\leq\rho_1,\rho_2<\infty$ satisfying
$\delta\rho_1<n$, $\widetilde \delta\rho_2<n$.
There exist a periodic weight $w\in A_p$ and
$m\in C^\infty(\mathbb R^n)\cap L^\infty(\mathbb R^n)$ such that:
\par\smallskip
\noindent$\mathrm{(i)}$ $w,w^{-1/(p-1)}$ have smallest $A_p$- and
$A_{p'}$-dimensions $\delta,\widetilde\delta$, respectively, and belong
to $RH_{\rho_1},RH_{\rho_2}$, respectively;

\par\smallskip
\noindent$\mathrm{(ii)}$ for every $1<t\leq\infty$, $\mathcal K_\infty^{n,t}[m]<\infty$;

\par\smallskip
\noindent$\mathrm{(iii)}$ $T_m$ is unbounded on every $\dot B_p^{\alpha,q}(w)$,
$\alpha\in\mathbb R$, $0<q\leq\infty$.

Taking $W=wI_N$ gives the matrix-weight version of the entire statement
for every $N\geq1$.
\end{proposition}
\begin{proof}
\noindent$\mathrm{(i)}$ Let $\vec e_1=(1,0,\ldots,0)\in\mathbb R^n$.
Fix $0<r_0<1/(100\sqrt n)$, and write
\[
 r_1(x)=\min\{r_0,\operatorname{dist}(x,\mathbb Z^n)\},\qquad
 r_2(x)=\min\{r_0,\operatorname{dist}(x,\tfrac12\vec e_1+\mathbb Z^n)\}.
\]
Set $w(x)=1$ for $x\in\mathbb Z^n\cup((1/2)\vec e_1+\mathbb Z^n)$.
For all other $x$, define
\begin{equation*}
 w(x)=\left(\frac{r_1(x)}{r_0}\right)^{-\delta}
       \left(\frac{r_2(x)}{r_0}\right)^{(p-1)\widetilde\delta}.
\end{equation*}
For any cube $Q$ set
\[
 a_Q=\min\{r_0,\ell(Q)+\operatorname{dist}(c_Q,\mathbb Z^n)\},\qquad
 b_Q=\min\{r_0,\ell(Q)+\operatorname{dist}(c_Q,\tfrac12\vec e_1+\mathbb Z^n)\}.
\]
The $r_0$-neighborhoods of $\mathbb Z^n$ and
$(1/2)\vec e_1+\mathbb Z^n$ are disjoint. For
$\gamma\in\{\delta\rho_1,\widetilde\delta\rho_2\}\subset[0,n)$ and $r>0$,
\[
 \int_{|y|<r}|y|^{-\gamma}\dd y
 =\mathcal H^{n-1}(\mathbb S^{n-1})\int_0^r t^{n-\gamma-1}\dd t
 =\frac{\mathcal H^{n-1}(\mathbb S^{n-1})}{n-\gamma}r^{n-\gamma},
\]
where $\mathcal H^{n-1}(\mathbb S^{n-1})$ is the $(n-1)$-dimensional
surface area of the unit sphere $\mathbb S^{n-1}$. Using this integral estimate when $\ell(Q)<r_0$ and the periodicity
of $w$ when $\ell(Q)\geq r_0$, we obtain
\begin{equation}\label{eq:pe-moments}
 \begin{split}
 \avint_Qw(x)^{\rho_1}\dd x
 &\asymp(a_Q/r_0)^{-\delta\rho_1}(b_Q/r_0)^{(p-1)\widetilde\delta\rho_1},\\
 \avint_Qw(x)^{-\rho_2/(p-1)}\dd x
 &\asymp(a_Q/r_0)^{\delta\rho_2/(p-1)}(b_Q/r_0)^{-\widetilde \delta\rho_2}.
 \end{split}
\end{equation}
Hence
\[
 \begin{aligned}
 \left(\avint_Qw(x)^{\rho_1}\dd x\right)^{1/\rho_1}
 &\asymp\avint_Qw(x)\dd x,
\end{aligned}\]
and
\[
\begin{aligned} \left(\avint_Qw(x)^{-\rho_2/(p-1)}\dd x\right)^{1/\rho_2}
 &\asymp\avint_Qw(x)^{-1/(p-1)}\dd x.
\end{aligned}
\]
For $P=\lambda Q$, the scalar mixed average is bounded by
\[
 \left(\avint_Q w(x)\dd x\right)\left(\avint_P w(y)^{-1/(p-1)}\dd y\right)^{p-1}
 \lesssim (a_P/a_Q)^\delta(b_Q/b_P)^{(p-1)\widetilde\delta}\leq\lambda^\delta,
\]
because $a_Q\leq a_P\leq\lambda a_Q$ and $b_Q\leq b_P$.
Thus $w\in A_p$ has $A_p$-dimension $\delta$. The dual estimate exchanges the
centers and gives $A_{p'}$-dimension $\widetilde\delta$.
To verify minimality, take $P$ centered at $0$ with $\ell(P)=r_0$
and let $Q=\lambda^{-1}P$ for $\lambda\geq1$. Then
$a_Q=r_0/\lambda$, $a_P=r_0$, and $b_Q=b_P=r_0$. By
\eqref{eq:pe-moments} and the preceding reverse H\"older comparisons,
\[
 \left(\avint_Q w(x)\dd x\right)
 \left(\avint_P w(y)^{-1/(p-1)}\dd y\right)^{p-1}
 \asymp \lambda^\delta .
\]
If $w$ has $A_p$-dimension $\gamma$, then
$\lambda^\delta\lesssim\lambda^\gamma$ for every $\lambda\geq1$,
so $\gamma\geq\delta$. The same argument with $P$ centered at
$(1/2)\vec e_1$ and $w$ replaced by $w^{-1/(p-1)}$ shows that
$\widetilde\delta$ is the smallest $A_{p'}$-dimension of the dual weight.
\par\medskip
\noindent$\mathrm{(ii)}$
Choose nonnegative even $\eta\in\mathcal S(\mathbb R^n)$ with
$\int_{\mathbb R^n}\eta(x)\dd x=1$, $\eta(0)>0$ and $\supp\widehat\eta\subset B(0,1/100)$.
Choose nonnegative radial $h\in C_c^\infty(\{1<|x|<2\})$ with
$\int_{\mathbb R^n}h(x)\dd x=1$, and put $h_r(x)=r^{-n}h(x/r)$ for $r>0$.
For an integer $M\geq1$ define
\begin{equation*}
 b_M(\xi)=\widehat\eta(\xi)\frac1M\sum_{l=1}^M\widehat h(16^l\xi).
\end{equation*}
Then $b_M\in C_c^\infty(B(0,1/100))$, $b_M(0)=1$, and
$\|b_M\|_{L^\infty(\mathbb R^n)}\leq1$ and
\[
 b_M^\vee=\frac1M\sum_{l=1}^M\eta*h_{16^l}.
\]
Note that $b_M^\vee$ is nonnegative and has integral $1$.
Let $\varphi$ be the cutoff in Definition~\ref{def:herz}. For $R\geq1$
and $\zeta$ in a fixed compact subset of $\mathbb R^n$, we claim that
\begin{equation}\label{eq:pe-small-herz}
 \left\|\big[b_M(R(\cdot-\zeta))\varphi\big]^\vee\right\|_{K_\infty^{n,t}}
 \leq C_t M^{1/t-1},\qquad 1\leq t\leq\infty.
\end{equation}
The constant is uniform in $M,R,\zeta$. Indeed, dilation by $R$ and
translation by $\zeta$ in frequency give the first identity below.
Multiplication by $\varphi$ gives convolution with $\varphi^\vee$, so
\[
 \begin{aligned}
 [b_M(R(\cdot-\zeta))]^\vee(x)
 &=\frac{e^{2\pi i\zeta\cdot x}}{MR^n}
       \sum_{l=1}^M(\eta(\cdot/R)*h_{R16^l})(x),
\end{aligned}\]
and
\[
\begin{aligned} \left|[b_M(R(\cdot-\zeta))\varphi]^\vee(x)\right|
 &\leq\frac1{MR^n}\sum_{l=1}^M
       (|\varphi^\vee|*\eta(\cdot/R)*h_{R16^l})(x).
\end{aligned}
\]
Since $\eta$ and $\varphi^\vee$ are Schwartz functions and
$1+|x|/R\leq(1+|x-y|/R)(1+|y|)$ for $R\geq1$, we have, for every $A>0$,
\begin{equation}\label{eq:periodic-cutoff-majorant}
 \bigl(|\varphi^\vee|*\eta(\cdot/R)\bigr)(x)
 \leq C_A(1+|x|/R)^{-A}.
\end{equation}
Put $r=R16^l$. Since $\|h_r\|_\infty=r^{-n}\|h\|_\infty$,
\eqref{eq:periodic-cutoff-majorant} with $A>n$ bounds the convolution
with $h_r$ by $C R^n r^{-n}$. For $x\in B_k$ with $2^k\geq4r$ and
$y\in\supp h_r$, we also have $|y|\leq2r$ and $|x-y|\geq2^{k-1}$.
Thus, for $2^k\geq4r$ and $x\in B_k$, \eqref{eq:periodic-cutoff-majorant} gives
\[
 (|\varphi^\vee|*\eta(\cdot/R)*h_r)(x)
 \leq C_A(2^k/R)^{-A}\int_{\mathbb R^n}h_r(y)\dd y
 = C_A(2^k/R)^{-A}.
\]
Combining the two bounds and using $R\leq r$, we obtain
\begin{equation}\label{eq:periodic-annular-majorant}
 2^{kn}R^{-n}\bigl\||\varphi^\vee|*\eta(\cdot/R)*h_r\bigr\|_{L^\infty(B_k)}
 \lesssim_A
 \begin{cases}
 (2^k/r)^n,&2^k\leq r/4,\\
 1,&r/4<2^k<4r,\\
 (2^k/r)^{n-A},&2^k\geq4r.
 \end{cases}
\end{equation}
Choose $0<\varepsilon<\min\{n,A-n\}$.
By \eqref{eq:periodic-annular-majorant},
\[
 2^{kn}\left\|\bigl[b_M(R(\cdot-\zeta))\varphi\bigr]^\vee
       \right\|_{L^\infty(B_k)}
 \lesssim\frac1M\sum_{l=1}^M2^{-\varepsilon|k-\lfloor\log_2R\rfloor-4l|}.
\]
The integers $\lfloor\log_2R\rfloor+4l$, $1\leq l\leq M$, are distinct.
Young's inequality on $\ell^t$, with $t\geq1$,
gives
\[
 \left\|\bigl[b_M(R(\cdot-\zeta))\varphi\bigr]^\vee
       \right\|_{K_\infty^{n,t}}
 \lesssim\frac1M\left\|\{2^{-\varepsilon|k|}\}_{k\in\mathbb Z}\right\|_{\ell^1}
       \left\|\left\{\sum_{l=1}^M\mathbf1_{\{\lfloor\log_2R\rfloor+4l\}}(k)\right\}_{k\in\mathbb Z}\right\|_{\ell^t}
 \lesssim M^{-1}M^{1/t}.
\]

\par\medskip
\noindent For $j\in\mathbb N$, choose $L_j=2^{j+10}$ and $R_j=2^{10j+J_0}$,
where $J_0\in\mathbb N$ is large enough that $\sqrt n\,L_j<R_j/100$ for all $j$.
Put
\[
 \Lambda_j=\{k\in\mathbb Z^n:|k|_\infty\leq L_j\},\qquad
 \#\Lambda_j=(2L_j+1)^n,\qquad M_j=2^{(\#\Lambda_j)^2}.
\]
Here $|k|_\infty=\max_{1\leq i\leq n}|k_i|$. Define
\begin{equation*}
 m_j(\xi)=\sum_{k\in\Lambda_j}(-1)^{k_1}
 b_{M_j}(\xi-R_j\vec e_1-k),\qquad m=\sum_{j=1}^{\infty}m_j.
\end{equation*}
For each $k\in\Lambda_j$, the term $(-1)^{k_1}b_{M_j}(\xi-R_j\vec e_1-k)$ in $m_j$ is supported in $B(R_j\vec e_1+k,1/100)$.
For fixed $j$ the centers are at least one unit apart, and the balls
for different $j$ lie in disjoint frequency annuli. Thus $m$ is
smooth, $\|m\|_{L^\infty(\mathbb R^n)}=1$, and
\begin{equation}\label{eq:pe-interpolation}
 m(R_j\vec e_1+k)=(-1)^{k_1},\qquad k\in\Lambda_j.
\end{equation}
If $m_j(2^k\cdot)\varphi$ is nonzero, then $2^k\asymp R_j$.
Since $R_{j+1}/R_j=2^{10}$, only a bounded number of $j$ occur for
each $k$. For $\nu\in\Lambda_j$, write
\[
 b_{M_j}(2^k\xi-R_j\vec e_1-\nu)
 = b_{M_j}\bigl(2^k(\xi-(R_j\vec e_1+\nu)/2^k)\bigr).
\]
Here $2^k\geq1$ and $(R_j\vec e_1+\nu)/2^k$ lies in a fixed compact
set. Applying \eqref{eq:pe-small-herz} to these $\#\Lambda_j$ terms
and taking the supremum over $k$ gives
\[
 \mathcal K_\infty^{n,t}[m]
 \leq C_t\sup_{j\geq1}(\#\Lambda_j)M_j^{1/t-1}<\infty,\qquad 1<t\leq\infty.
\]
Indeed,
$(\#\Lambda_j)M_j^{1/t-1}=(\#\Lambda_j)2^{-(1-1/t)(\#\Lambda_j)^2}$
is bounded for each $t>1$. The same $m$ works for every such $t$.

\par\medskip
\noindent$\mathrm{(iii)}$
On $\mathbb T^n=\mathbb R^n/\mathbb Z^n$, with normalized Lebesgue measure,
define, for each integer $L\geq1$,
\[
 P_L(x)=\sum_{l\in\mathbb Z^n}\eta\big(L(x-\tfrac12\vec e_1-l)\big).
\]
Poisson summation (for example, see \cite[Theorem~3.2.8]{Grafakos14}) gives
\[
 \widehat P_L(k)=L^{-n}\widehat\eta(k/L)e^{-\pi i k\cdot\vec e_1},\qquad k\in\mathbb Z^n.
\]
These coefficients vanish for $|k|\geq L/100$, so $P_L$ is a trigonometric
polynomial. Multiplying the coefficients by $(-1)^{k_1}$ cancels the phase
$e^{-\pi i k\cdot\vec e_1}$ and gives
\[
 Q_L(x)=\sum_{l\in\mathbb Z^n}\eta\big(L(x-l)\big)=P_L(x+\tfrac12\vec e_1).
\]
Choose $0<\varepsilon<r_0$ such that $\eta\geq c>0$ on $B(0,\varepsilon)$.
On the torus $\mathbb T^n$, $w(x)\asymp|x-(1/2)\vec e_1|^{(p-1)\widetilde\delta}$
almost everywhere in $B((1/2)\vec e_1,r_0)$, and
$w(x)\asymp|x|^{-\delta}$ almost everywhere in $B(0,r_0)$.
Thus,
\[
 \begin{split}
 \|P_L\|_{L^p(\mathbb T^n,w)}^p
 &\geq c\int_{|x-\tfrac12\vec e_1|<\varepsilon/L}|x-\tfrac12\vec e_1|^{(p-1)\widetilde\delta}\dd x
 \asymp L^{-n-(p-1)\widetilde\delta},\\
 \|Q_L\|_{L^p(\mathbb T^n,w)}^p
 &\geq c\int_{|x|<\varepsilon/L}|x|^{-\delta}\dd x
 \asymp L^{-n+\delta}.
 \end{split}
\]
For the upper bounds, sum the Schwartz decay of $\eta$ over its lattice
translates. On the fundamental cube centered at $(1/2)\vec e_1$,
$|P_L(x)|\lesssim_M(1+L|x-(1/2)\vec e_1|)^{-M}$.
On the cube centered at zero, $|Q_L(x)|\lesssim_M(1+L|x|)^{-M}$.
Integrating inside and outside the respective balls of radius $r_0$,
we obtain, for $Mp>n+(p-1)\widetilde\delta$,
\[
 \begin{split}
 \|P_L\|_{L^p(\mathbb T^n,w)}^p
 &\lesssim\int_{|x-\tfrac12\vec e_1|<r_0}(1+L|x-\tfrac12\vec e_1|)^{-Mp}|x-\tfrac12\vec e_1|^{(p-1)\widetilde\delta}\dd x
       +L^{-Mp}\int_{\mathbb T^n}w(x)\dd x\\
 &\leq L^{-n-(p-1)\widetilde\delta}\int_{\mathbb R^n}(1+|y|)^{-Mp}|y|^{(p-1)\widetilde\delta}\dd y
       +CL^{-Mp}\lesssim L^{-n-(p-1)\widetilde\delta},\\
 \|Q_L\|_{L^p(\mathbb T^n,w)}^p
 &\lesssim L^{-n+\delta}\int_{\mathbb R^n}(1+|y|)^{-Mp}|y|^{-\delta}\dd y
       +CL^{-Mp}\lesssim L^{-n+\delta}.
 \end{split}
\]
The integral at $0$ is finite because $\delta<n$.
With $\Delta=(\delta+(p-1)\widetilde\delta)/p>0$, these bounds yield
\begin{equation}\label{eq:pe-torus-ratio}
 \|P_L\|_{L^p(\mathbb T^n,w)}\asymp L^{-(n+(p-1)\widetilde\delta)/p},\quad
 \|Q_L\|_{L^p(\mathbb T^n,w)}\asymp L^{-(n-\delta)/p},\quad
 \frac{\|Q_L\|_{L^p(\mathbb T^n,w)}}{\|P_L\|_{L^p(\mathbb T^n,w)}}
 \asymp L^\Delta.
\end{equation}

\par\medskip
Choose a nonzero Schwartz function $\theta$ with compact Fourier support.
For each fixed $j$ and $T\geq1$, define
\[
 f_{j,T}(x)=e^{2\pi iR_jx_1}P_{L_j}(x)\theta(x/T),\qquad
 g_{j,T}(x)=e^{2\pi iR_jx_1}Q_{L_j}(x)\theta(x/T).
\]
For $j$ fixed and $T$ sufficiently large, their Fourier supports lie in
$B(R_j\vec e_1,R_j/100)$. Partitioning into unit cubes and using periodicity,
we obtain
\[
 \begin{split}
 T^{-n}\|f_{j,T}\|_{L^p(w)}^p
 &=\int_{[0,1]^n}|P_{L_j}(y)|^pw(y)
       \left[T^{-n}\sum_{\nu\in\mathbb Z^n}
       |\theta((\nu+y)/T)|^p\right]\dd y.
 \end{split}
\]
The expression in brackets converges to $\int_{\mathbb R^n}|\theta(x)|^p\dd x$
uniformly for $y\in[0,1]^n$, by Riemann sums and Schwartz decay, and is
uniformly bounded. Since $|P_{L_j}|^pw$ is integrable on $[0,1]^n$,
dominated convergence gives
\begin{equation*}
 T^{-n/p}\|f_{j,T}\|_{L^p(w)}\xrightarrow{T\to\infty}
 \|\theta\|_{L^p}\|P_{L_j}\|_{L^p(\mathbb T^n,w)}.
\end{equation*}
Replacing $P_{L_j}$ by $Q_{L_j}$ proves the corresponding limit for $g_{j,T}$.

Writing the finite Fourier expansion of $P_{L_j}$
and using \eqref{eq:pe-interpolation} with $\xi_k=R_j\vec e_1+k$, we have
\[
 T_mf_{j,T}(x)-g_{j,T}(x)
 =\sum_{k\in\Lambda_j}\widehat P_{L_j}(k)e^{2\pi i\xi_k\cdot x}
 \left[(m(\xi_k+T^{-1}\cdot)-m(\xi_k))\widehat\theta\right]^\vee(x/T).
\]
On the compact support of $\widehat\theta$, the mean value theorem
bounds $m(\xi_k+T^{-1}\eta)-m(\xi_k)$ by $C_{j,k}T^{-1}$ for $T\geq1$.
For every multi-index $\alpha$ with $|\alpha|\geq1$, the chain rule gives
\[
 \partial_\eta^\alpha\bigl[m(\xi_k+T^{-1}\eta)-m(\xi_k)\bigr]
 =T^{-|\alpha|}(\partial^\alpha m)(\xi_k+T^{-1}\eta).
\]
Since $T^{-|\alpha|}\leq T^{-1}$ for $T\geq1$, these derivatives
are also bounded by $C_{j,k,\alpha}T^{-1}$ on $\supp\widehat\theta$. Differentiating the product with $\widehat\theta$ and
integrating by parts gives
\[
 \left|\left[(m(\xi_k+T^{-1}\cdot)-m(\xi_k))\widehat\theta
 \right]^\vee(x/T)\right|
 \leq C_{j,k,M}T^{-1}(1+|x|/T)^{-M},\qquad M>0.
\]
For $Mp>n$, periodicity and integrability of $w$ imply
\[
 \int_{\mathbb R^n}(1+|x|/T)^{-Mp}w(x)\dd x
 \lesssim\left(\int_{[0,1]^n}w\right)
       \sum_{\nu\in\mathbb Z^n}(1+|\nu|/T)^{-Mp}\lesssim T^n.
\]
Taking the $L^p(w)$ norm and summing over the finite set $\Lambda_j$ gives
\begin{equation}\label{eq:pe-transfer-error}
 T^{-n/p}\|T_mf_{j,T}-g_{j,T}\|_{L^p(w)}
 \leq C_jT^{-1}\xrightarrow{T\to\infty}0,\qquad j\text{ fixed}.
\end{equation}

For each $j$, the norm limits and \eqref{eq:pe-transfer-error} allow a
choice of $T_j$ such that, by \eqref{eq:pe-torus-ratio},
\[
 \frac{\|T_m f_{j,T_j}\|_{L^p(w)}}{\|f_{j,T_j}\|_{L^p(w)}}
 \geq\frac14\frac{\|Q_{L_j}\|_{L^p(\mathbb T^n,w)}}
                       {\|P_{L_j}\|_{L^p(\mathbb T^n,w)}}
 \gtrsim L_j^\Delta\xrightarrow{j\to\infty}\infty.
\]
For sufficiently large $T_j$, we have
\[
 \supp\widehat f_{j,T_j}\cup\supp\widehat{T_m f_{j,T_j}}
 \subset B(R_j\vec e_1,R_j/100).
\]
Equation \eqref{eq:annular-besov} now gives the same divergence for the
Besov norm ratio for every $\alpha\in\mathbb R$ and $0<q\leq\infty$.
\end{proof}

\begin{proof}[Completion of Theorem~\ref{thm:critical-sharp}~\textup{(i)}]
Let $w,m$ be given by Proposition~\ref{prop:periodic}.
On the branch $s_p(u)=n-n/u$, Lemma~\ref{lem:herz-embeddings}~\textup{(iii)} gives
\[
 \mathcal K_u^{s_p(u),t}[m]
 \lesssim\mathcal K_\infty^{n,t}[m]<\infty
 ,\quad 1<u\leq\infty,\ t>1.
\]
Unboundedness follows from Proposition~\ref{prop:periodic}~\textup{(iii)}.
\end{proof}

\subsection{The case \texorpdfstring{$0<p\leq1$}{0 < p <= 1}}\label{sec:quasi-necessity}
Throughout this subsection, $0<p\leq1$ and
$\vec e_1=(1,0,\ldots,0)\in\mathbb R^n$. We construct the counterexamples using scalar weights $w$. For matrix size $N$, take $W=wI_N$.

The next lemma provides the kernel and output estimates used to construct the counterexamples.

\begin{lemma}\label{lem:signed-packet}
Let $b\in\mathcal S(\mathbb R^n)$ be a nonnegative, even, nonzero function with
$\operatorname{supp}\widehat b\subset B(0,1/100)$.
Let $0<\varepsilon_0<1/100$ and $c>0$ be such that $b*b\geq c$ on
$B(0,\varepsilon_0)$. Let $D>1$ be a dyadic integer such that
\begin{equation}\label{eq:signed-local-tail}
 \sup_{|y|<\varepsilon_0}
 \sum_{\nu\in D\mathbb Z^n\setminus\{0\}}|(b*b)(y-\nu)|<c/4.
\end{equation}
Let $L_0\geq\max\{16,D\}$ be a sufficiently large dyadic integer.
Let
$\Lambda_l\subset D\mathbb Z^n\cap\{x:L_0^l\leq|x|\leq2L_0^l\}$ be finite. For amplitudes $a_l>0$ and signs
$\epsilon_{l,\nu}\in\{-1,1\}$, consider
\begin{equation}\label{eq:signed-packet-symbol}
 m(\xi)=\widehat b(\xi-\vec e_1)
 \sum_{l=1}^{\infty}a_l\sum_{\nu\in\Lambda_l}
 \epsilon_{l,\nu}e^{-2\pi i\nu\cdot(\xi-\vec e_1)}.
\end{equation}
Assume that the series in \eqref{eq:signed-packet-symbol} converges
uniformly in $\xi$. Then the following hold.

\noindent$\mathrm{(i)}$ For $s\in\mathbb R$ and $0<u,t\leq\infty$,
\[
 \mathcal K_u^{s,t}[m]
 \lesssim
 \left\|\left\{L_0^{ls}a_l(\#\Lambda_l)^{1/u}\right\}_{l\geq1}
 \right\|_{\ell^t}.
\]

\noindent$\mathrm{(ii)}$ Suppose that either
\[
 l^{-A}\lesssim a_l\lesssim l^A,\qquad \#\Lambda_l\lesssim l^A
 \quad\text{for some }A>0,
\]
or
\[
 a_l=l^{-1/p}L_0^{-ln/p},\qquad \#\Lambda_l\asymp L_0^{ln},
 \qquad 0<p\leq1.
\]
For $f(x)=e^{2\pi ix_1}b(x)$, there is an integer $l_0\geq1$ such that
$|T_m f(x)|\geq ca_l/2$ for $x\in B(\nu,\varepsilon_0)$,
$\nu\in\Lambda_l$ and $l\geq l_0$. The balls $B(\nu,\varepsilon_0)$ with $\nu\in\Lambda_l$ and $l\geq l_0$ are pairwise disjoint.
\end{lemma}

\begin{proof}
\noindent$\mathrm{(i)}$ The terms in \eqref{eq:signed-packet-symbol} have common compact
support, so the series also converges in $L^1$.
Consequently,
\[
 m^\vee(x)=\sum_{l=1}^{\infty}\kappa_l(x),\qquad
 \kappa_l(x):=a_le^{2\pi ix_1}
       \sum_{\nu\in\Lambda_l}\epsilon_{l,\nu}b(x-\nu),
\]
with uniform convergence in $x$.
For $s\in\mathbb R$, $0<u,t\leq\infty$ and $\tau=\min\{1,u,t\}$,
\[
\begin{aligned}
 2^{ks}\bigl\|[\widehat\kappa_l(2^j\cdot)\varphi]^\vee\bigr\|_{L^u(B_k)}
 &\overset{\eqref{eq:packet-annular-decay}}{\lesssim}
 L_0^{ls}a_l(\#\Lambda_l)^{1/u}2^{-\varepsilon|k-l\log_2 L_0|},
\end{aligned}
\]
and
\begin{equation}\label{eq:signed-packet-herz}
\begin{aligned} \mathcal K_u^{s,t}[m]^\tau
 &=\sup_{j\in\mathbb Z}
 \left\|\sum_{l=1}^{\infty}[\widehat\kappa_l(2^j\cdot)\varphi]^\vee
 \right\|_{K_u^{s,t}}^\tau\\
 &\lesssim
 \left\|\left\{2^{-\varepsilon\tau|k|}\right\}_{k\in\mathbb Z}\right\|_{\ell^1}
 \left\|\left\{(L_0^{ls}a_l(\#\Lambda_l)^{1/u})^\tau\right\}_{l\geq1}
 \right\|_{\ell^{t/\tau}}\\
 &\lesssim
 \left\|\left\{L_0^{ls}a_l(\#\Lambda_l)^{1/u}\right\}_{l\geq1}
 \right\|_{\ell^t}^{\tau}.
\end{aligned}
\end{equation}

\noindent$\mathrm{(ii)}$ For $f(x)=e^{2\pi ix_1}b(x)$, the output is
\[
 T_m f(x)=e^{2\pi ix_1}\sum_{l=1}^{\infty}a_l
 \sum_{\nu\in\Lambda_l}\epsilon_{l,\nu}(b*b)(x-\nu).
\]
Fix $\nu\in\Lambda_l$ and $x\in B(\nu,\varepsilon_0)$. Since
$|(b*b)(x-\nu)|\geq c$, we have $\bigl|a_l\epsilon_{l,\nu}(b*b)(x-\nu)\bigr|\geq ca_l$.
The other terms in the same group satisfy, by \eqref{eq:signed-local-tail},
\[
 \left|a_l\sum_{\mu\in\Lambda_l\setminus\{\nu\}}
   \epsilon_{l,\mu}(b*b)(x-\mu)\right|\leq ca_l/4.
\]
For $j\ne l$ and $\mu\in\Lambda_j$, the radial bounds on $\mu$ and $\nu$
give
\[
 |x-\mu|\geq \bigl||\nu|-|\mu|\bigr|-|x-\nu|
 \geq L_0^{\max\{j,l\}}-2L_0^{\min\{j,l\}}-\varepsilon_0
 \gtrsim L_0^{\max\{j,l\}}.
\]
By the Schwartz decay of $b*b$, for every $M>0$ we have
\begin{equation}\label{eq:signed-remote-tail}
 \begin{aligned}
 \left|\sum_{\substack{j\geq1\\j\ne l}}a_j
   \sum_{\mu\in\Lambda_j}\epsilon_{j,\mu}(b*b)(x-\mu)\right|
 &\leq C_M\sum_{\substack{j\geq1\\j\ne l}}a_j\#\Lambda_j
       \bigl(1+L_0^{\max\{j,l\}}\bigr)^{-M}.
 \end{aligned}
\end{equation}
First suppose that, for some fixed $A>0$,
$l^{-A}\lesssim a_l\lesssim l^A$ and $\#\Lambda_l\lesssim l^A$. Then
\[
 \begin{split}
 a_l^{-1}\sum_{\substack{j\geq1\\j\ne l}}a_j\#\Lambda_j(1+L_0^{\max\{j,l\}})^{-M}
 &\lesssim l^A\left[L_0^{-lM}\sum_{j=1}^{l-1}j^{2A}
       +\sum_{j=l+1}^{\infty}j^{2A}L_0^{-jM}\right]\\
 &\lesssim l^{3A+1}L_0^{-lM}\xrightarrow{l\to\infty}0.
 \end{split}
\]
Next suppose that $a_l=l^{-1/p}L_0^{-ln/p}$ and $\#\Lambda_l\asymp L_0^{ln}$, with $p\leq1$. Then
\[
 \begin{split}
 \sum_{\substack{j\geq1\\j\ne l}}a_j\#\Lambda_j(1+L_0^{\max\{j,l\}})^{-M}
 &\lesssim L_0^{-lM}\sum_{j=1}^{l-1}j^{-1/p}L_0^{j(n-n/p)}
       +\sum_{j=l+1}^{\infty}j^{-1/p}L_0^{j(n-n/p-M)}\\
 &\lesssim (1+\log l)L_0^{-lM}
       +l^{-1/p}L_0^{l(n-n/p-M)}.
 \end{split}
\]
After division by $a_l$, the last line is bounded by
\[
 C\bigl(l^{1/p}(1+\log l)L_0^{l(n/p-M)}+L_0^{l(n-M)}\bigr)
 \xrightarrow{l\to\infty}0,\qquad M>n/p+n+2.
\]
These two calculations show that the bound in
\eqref{eq:signed-remote-tail} is $o(a_l)$ for both coefficient families.
Together with \eqref{eq:signed-local-tail}, they give an integer
$l_0\geq1$ such that
\begin{equation}\label{eq:signed-output-lower}
 |T_mf(x)|\geq ca_l-ca_l/4-ca_l/4=ca_l/2,
 \qquad x\in B(\nu,\varepsilon_0),\quad \nu\in\Lambda_l,\quad l\geq l_0.
\end{equation}
The balls in \eqref{eq:signed-output-lower} are disjoint because the
centers belong to $D\mathbb Z^n$ and $2\varepsilon_0<D$.
\end{proof}

\begin{lemma}\label{lem:disjoint-power-spikes}
Let $\{B(x_l,r_l)\}_l$ be a nonempty family of pairwise disjoint balls
and $0\leq\alpha<n$. Define $v=1$ outside these balls and at their centers,
and $v(x)=(r_l/|x-x_l|)^\alpha$ for $0<|x-x_l|<r_l$.
Then
\[
 [v]_{A_1}\asymp_n\frac{n}{n-\alpha}.
\]
The constants are independent of the radii, centers and number of balls.
\end{lemma}
\begin{proof}
If $Q$ meets $B(x_l,r_l/2)$ with $r_l>4\sqrt n\,\ell(Q)$,
then $Q\subset B(x_l,r_l)$. The standard power-weight estimate gives
$\avint_Qv\leq C_n n/(n-\alpha)\essinf_Qv$.
Otherwise, the balls with $r_l>4\sqrt n\,\ell(Q)$ contribute at most
$2^n$. Every smaller ball meeting $Q$ lies in $(1+16\sqrt n)Q$;
using disjointness, $v\geq1$, and
\[
 \int_{B(x_l,r_l)}v(x)\dd x
 =\frac{n}{n-\alpha}|B(x_l,r_l)|,
\]
we obtain the same upper bound.
Testing on a ball centered at any $x_l$ and contained in $B(x_l,r_l)$
gives the lower bound, by comparison of balls and cubes.
\end{proof}

\begin{proof}[Proof of Theorem~\ref{thm:critical-sharp}~\textup{(ii)}]
Cases 1--3 establish the critical counterexamples at $s=s_p(u)$.
The proof that follows uses the counterexamples with $\delta=0$ to
complete the proof of Theorem~\ref{thm:power-sharp}~\textup{(ii)}
for $s<s_p(u)$.

\par\medskip
\noindent\textbf{Case 1.} Let $0<u\leq p<t\leq\infty$ and $\delta>0$.
Use the dyadic integer $L_0$ from Lemma~\ref{lem:signed-packet}, and put $x_l=L_0^{-l}\vec e_1$ and
$r_l=\eta|x_l|$, where $0<\eta<1/100$, and define, for $0\leq \delta<n$,
\[
 v_\delta(x)=1+\sum_{l=1}^{\infty}
 \left[\left(\frac{r_l}{|x-x_l|}\right)^\delta-1\right]_+,
 \qquad v_0=1.
\]
Set $v_\delta(x_l)=1$ for every $l\geq1$. The balls $B(x_l,r_l)$ are
pairwise disjoint. We claim that
\begin{equation}\label{eq:spike-facts}
 \begin{gathered}
 v_\delta\in A_1\quad\text{with smallest $A_1$-dimension $\delta$},\\
 v_\delta\in RH_\rho,\quad \delta\rho<n,\qquad
 \avint_{B(0,R)}v_\delta^\rho\lesssim1,\quad R>0.
 \end{gathered}
\end{equation}
For $a>0$ with $\delta a<n$, polar integration on each disjoint ball gives
\[
 \int_{B(x_l,r_l)}v_\delta(x)^a\dd x
 =\mathcal H^{n-1}(\mathbb S^{n-1})r_l^{\delta a}
       \int_0^{r_l}t^{n-\delta a-1}\dd t
 =\frac{\mathcal H^{n-1}(\mathbb S^{n-1})}{n-\delta a}r_l^n.
\]
For a cube $Q$, first suppose that some $l$ satisfies
\[
 r_l>4\sqrt n\,\ell(Q),\qquad |c_Q-x_l|<r_l/2.
\]
Then $Q\subset B(x_l,r_l)$, and polar integration gives
\[
 \avint_Qv_\delta(x)^a\dd x\asymp
 \left[\frac{r_l}{\ell(Q)+|c_Q-x_l|}\right]^{\delta a}.
\]
If no such $l$ exists, the larger balls contribute at most $4^{\delta a}$
on $Q$. All balls with $r_l\leq4\sqrt n\,\ell(Q)$ meeting $Q$ lie in
$(1+16n)Q$. Their disjointness gives
\[
 \sum_{\substack{l\geq1:\,B(x_l,r_l)\cap Q\ne\varnothing\\
                         r_l\leq4\sqrt n\,\ell(Q)}}r_l^n\lesssim|Q|,
 \qquad 1\leq\avint_Qv_\delta(x)^a\dd x\lesssim1.
\]
Taking $a=1,\rho$ gives
\[
 \left(\avint_Qv_\delta(x)^\rho\dd x\right)^{1/\rho}
 \asymp\avint_Qv_\delta(x)\dd x\asymp\essinf_{x\in Q}v_\delta(x),
\]

\noindent Hence, $v_\delta\in RH_\rho$. Moreover,
Lemma~\ref{lem:disjoint-power-spikes} gives $v_\delta\in A_1$.
If $r_l>4\sqrt n\,\ell(Q)$ and $|c_Q-x_l|<r_l/2$ for some $l$, then for every $\lambda\geq1$,
\begin{equation*}
 \esssup_{y\in\lambda Q}v_\delta(y)^{-1}
 \lesssim\min\left\{1,
       \left[\frac{\lambda\ell(Q)+|c_Q-x_l|}{r_l}\right]^\delta\right\}.
\end{equation*}
Consequently,
\[
 \left(\avint_Q v_\delta(x)\dd x\right)\esssup_{y\in\lambda Q}v_\delta(y)^{-1}
 \lesssim\left(\frac{\lambda\ell(Q)+|c_Q-x_l|}
                    {\ell(Q)+|c_Q-x_l|}\right)^\delta
 \leq\lambda^\delta.
\]
If no index $l$ satisfies both $r_l>4\sqrt n\,\ell(Q)$ and $|c_Q-x_l|<r_l/2$, then $\avint_Qv_\delta(x)\dd x\lesssim1$ and $v_\delta\geq1$
give the same bound. To see minimality, fix a cube $P$ centered at
$x_l$ inside $B(x_l,r_l)$ and let $Q=\lambda^{-1}P$. Then
$\avint_Q v_\delta\asymp\lambda^\delta\avint_P v_\delta$ by dilation,
whereas $\essinf_P v_\delta$ is independent of $\lambda$.
Definition~\ref{def:dimension} therefore forces every admissible
dimension to be at least $\delta$. The balls meeting $B(0,R)$ satisfy
$r_l\lesssim R$, and their geometric radii give
\[
 \int_{B(0,R)}v_\delta(x)^\rho\dd x
 \lesssim R^n+\sum_{r_l\lesssim R}r_l^n
 \lesssim R^n+\frac{CR^n}{1-L_0^{-n}}\lesssim R^n.
\]
This proves the last assertion of \eqref{eq:spike-facts}.

Take $w=v_\delta$ and set
\[
 \nu_{j,l}=L_0^{4j-l}\vec e_1,\qquad
 a_{j,l}=l^{-1/p}|\nu_{j,l}|^{-\delta/p},\qquad 1\leq l\leq j,
\]
\[
 m_j(\xi)=\widehat b(\xi/L_0^{4j}-\vec e_1)
 \sum_{l=1}^j a_{j,l}
 e^{-2\pi i\nu_{j,l}\cdot(\xi/L_0^{4j}-\vec e_1)},\qquad m=\sum_{j=1}^{\infty}m_j.
\]
The supports of the symbols $m_j$ lie in the disjoint frequency balls
$B(L_0^{4j}\vec e_1,L_0^{4j}/100)$, and
\[
 \|m_j\|_{L^\infty(\mathbb R^n)}\lesssim\sum_{l=1}^j a_{j,l}
 \lesssim L_0^{-3j\delta/p}\sum_{l=1}^j l^{-1/p}\lesssim1.
\]
The same packet estimates as in \eqref{eq:signed-packet-herz}, uniformly in $j$, give
\begin{equation*}
 \mathcal K_u^{\delta/p,t}[m]\lesssim\|\{l^{-1/p}\}_{l\geq1}\|_{\ell^t}<\infty
 ,\qquad t>p.
\end{equation*}
Use the test functions
\[
 f_j(x)=e^{2\pi i L_0^{4j}x_1}b(L_0^{4j}x).
\]
By \eqref{eq:spike-facts}, $\int_{B(0,r)}w\lesssim r^n$ for all $r>0$.
For $Mp>n$, splitting into balls of radii $2^k/L_0^{4j}$ gives
\[
 \begin{split}
 \|f_j\|_{L^p(w)}^p
 &\lesssim\sum_{k=0}^{\infty}2^{-kMp}
       \int_{B(0,2^k/L_0^{4j})}w(x)\dd x
 \lesssim L_0^{-4jn}\sum_{k=0}^{\infty}2^{-k(Mp-n)}
 \lesssim L_0^{-4jn}.
 \end{split}
\]
Since $\supp\widehat f_j\subset B(L_0^{4j}\vec e_1,L_0^{4j}/100)$, we have
$m\widehat f_j=m_j\widehat f_j$. Taking the inverse Fourier transform gives
\[
 T_mf_j(x)=e^{2\pi iL_0^{4j}x_1}\sum_{l=1}^j
       a_{j,l}(b*b)(L_0^{4j}(x-x_l)).
\]
If $L_0^{3j}>\varepsilon_0/\eta$ and $1\leq l\leq j$, then the ball
$B(x_l,\varepsilon_0/L_0^{4j})$ lies inside $B(x_l,r_l)$.
Positivity of $b*b$ and all the coefficients gives
\[
 \begin{split}
 \|T_mf_j\|_{L^p(w)}^p
 &\geq c\sum_{l=1}^ja_{j,l}^p
       \int_{|x-x_l|<\varepsilon_0/L_0^{4j}}
       r_l^\delta|x-x_l|^{-\delta}\dd x\\
 &\gtrsim\sum_{l=1}^ja_{j,l}^p r_l^\delta L_0^{4j(-n+\delta)}\\
 &=\eta^\delta L_0^{-4jn}\sum_{l=1}^j\frac1l
 \gtrsim L_0^{-4jn}\log(j+1).
 \end{split}
\]
Here $r_l=\eta|x_l|$ and
$a_{j,l}^p=l^{-1}(L_0^{4j}|x_l|)^{-\delta}$.
Then
\[
 \frac{\|T_mf_j\|_{L^p(w)}}{\|f_j\|_{L^p(w)}}
 \gtrsim\left(\sum_{l=1}^j\frac1l\right)^{1/p}
 \geq[\log(j+1)]^{1/p}\xrightarrow{j\to\infty}\infty.
\]
Since $s_p(u)=\delta/p$ for $u\leq p$, \eqref{eq:annular-besov}
gives the assertion for every $\alpha\in\mathbb R$ and $0<q\leq\infty$.

\par\medskip
\noindent\textbf{Case 2.} Let $\delta=0$ and $0<u\leq p<t\leq\infty$.
If $p<1$, take $w=1$ and define the multiplier $m$ by
\[
 m^\vee(x)=e^{2\pi ix_1}\sum_{l=1}^{\infty} l^{-1/p}b(x-L_0^l\vec e_1).
\]
The corresponding symbol satisfies
\[
 \|m\|_{L^\infty(\mathbb R^n)}\lesssim\sum_{l=1}^{\infty}l^{-1/p}<\infty,
 \qquad\mathcal K_u^{0,t}[m]\lesssim
       \|\{l^{-1/p}\}_{l\geq1}\|_{\ell^t}<\infty.
\]
For $f=e^{2\pi ix_1}b$, Lemma~\ref{lem:signed-packet}~\textup{(ii)} gives
\[
 \|T_mf\|_{L^p}^p
 \geq\sum_{l=l_0}^{\infty}\int_{B(L_0^l\vec e_1,\varepsilon_0)}|T_mf(x)|^p\dd x
 \gtrsim\sum_{l=l_0}^{\infty}l^{-1}=\infty.
\]

For the remaining part of Case 2, let $p=1$ and $0<u\leq1<t\leq\infty$. Choose
$1/t<\beta<1$ and set $\kappa=(1-\beta)/(1/u-3/4)>0$. Then
\[
 \beta+\kappa(1/u-1/2)=1+\kappa/4>1,\qquad
 \beta+\kappa(1/u-1)=1-\kappa/4<1.
\]
Choose the dyadic integer $L_0$ in \eqref{eq:signed-packet-symbol} large enough that
\[
 D l^{\kappa/n}<\frac{L_0^l}{100\sqrt n},\qquad l\in\mathbb N.
\]
Choose a rectangular block $\Lambda_l\subset D\mathbb Z^n$ in the annulus
$L_0^l\leq |x|\leq2L_0^l$, with a power of two points in each coordinate
direction and $\#\Lambda_l\asymp l^\kappa$. Set $a_l=l^{-\beta}(\#\Lambda_l)^{-1/u}$.

By the Rudin--Shapiro theorem \cite[Theorem~I]{Rudin}, each rectangular
block $\Lambda_l$ admits signs $\epsilon_{l,\nu}\in\{-1,1\}$ such that
\begin{equation}\label{eq:rudin-shapiro-signs}
 \sup_{\xi\in\mathbb R^n}\left|\sum_{\nu\in\Lambda_l}
       \epsilon_{l,\nu}e^{-2\pi i\nu\cdot\xi}\right|\leq C_n\sqrt{\#\Lambda_l}.
\end{equation}
Thus \eqref{eq:signed-packet-symbol} converges uniformly, since
\[
 \sum_{l=1}^{\infty}a_l\sqrt{\#\Lambda_l}
 \lesssim\sum_{l=1}^{\infty}l^{-\beta-\kappa(1/u-1/2)}<\infty.
\]
Since $a_l(\#\Lambda_l)^{1/u}=l^{-\beta}$ and $\beta>1/t$,
\[
 \mathcal K_u^{0,t}[m]\lesssim
 \left\|\{l^{-\beta}\}_{l\geq1}\right\|_{\ell^t}<\infty.
\]
On the disjoint balls in \eqref{eq:signed-output-lower}, we have
\[
 \|T_m(e^{2\pi ix_1}b)\|_{L^1}
 \gtrsim\sum_{l=l_0}^{\infty}a_l\#\Lambda_l\asymp
 \sum_{l=l_0}^{\infty}l^{-\beta-\kappa(1/u-1)}=\infty.
\]
In Case 2, $\widehat f$ and $\widehat{T_m f}$ are supported in
$B(\vec e_1,1/100)$. Since $\|T_m f\|_{L^p}=\infty$,
Lemma~\ref{lem:annular-besov} gives $\|T_m f\|_{\dot B_p^{\alpha,q}}=\infty$
for every $\alpha\in\mathbb R$ and $0<q\leq\infty$.

\par\medskip
\noindent\textbf{Case 3.} Let $u>p$. By \eqref{eq:Sp},
\[
 s_p(u)=n/p-n/u\quad\Longleftrightarrow\quad
 \delta=0\ \text{or}\ \rho(1-p/u)\geq1.
\]
Assume $s_p(u)=n/p-n/u$. For $\delta=0$ take $w=1$. For $\delta>0$
take $w(x)=1+|x|^{-\delta}$ for $x\ne0$ and set $w(0)=1$. The proof
of Theorem~\ref{thm:power-sharp}~\textup{(ii)}, Case 1, gives the
smallest $A_1$-dimension $\delta$ and $w\in RH_\rho$ for this weight.
For either choice of $w$, we have $w(x)\asymp1$ for $|x|\geq1$.

Choose a rectangular block $\Lambda_l\subset D\mathbb Z^n$ in the annulus
$L_0^l\leq |x|\leq2L_0^l$, with a power of two points in each coordinate
direction and $\#\Lambda_l\asymp L_0^{ln}$.
Use the signs in \eqref{eq:rudin-shapiro-signs} and coefficients
\[
 a_l=l^{-1/p}L_0^{-ln/p}.
\]
By \eqref{eq:rudin-shapiro-signs}, the series defining $m$ in \eqref{eq:signed-packet-symbol} converges uniformly, since
\[
 \|m\|_{L^\infty(\mathbb R^n)}\lesssim\sum_{l=1}^{\infty}a_l\sqrt{\#\Lambda_l}
 \lesssim\sum_{l=1}^{\infty}l^{-1/p}L_0^{l(-n(1/p-1/2))}<\infty.
\]
Using \eqref{eq:signed-packet-herz} and
$L_0^{l(n/p-n/u)}a_l(\#\Lambda_l)^{1/u}\asymp l^{-1/p}$, we obtain
\[
 \mathcal K_u^{n/p-n/u,t}[m]\lesssim
 \left\|\{l^{-1/p}\}_{l\geq1}\right\|_{\ell^t}<\infty
 ,\quad t>p.
\]
Set $f(x)=e^{2\pi ix_1}b(x)$; its Besov norm is finite by
\eqref{eq:annular-besov}. Using \eqref{eq:signed-output-lower} and
$w\asymp1$ on these blocks, we obtain
\begin{equation}\label{eq:quasi-endpoint-infinite-output}
 \|T_mf\|_{L^p(w)}^p
 \gtrsim\sum_{l=l_0}^{\infty}\#\Lambda_la_l^p
 \asymp\sum_{l=l_0}^{\infty}l^{-1}=\infty.
\end{equation}
Since $\supp\widehat{T_m f}\subset B(\vec e_1,1/100)$,
Lemma~\ref{lem:annular-besov} and \eqref{eq:quasi-endpoint-infinite-output}
give $\|T_mf\|_{\dot B_p^{\alpha,q}(w)}=\infty$ for every
$\alpha\in\mathbb R$ and $0<q\leq\infty$.
\end{proof}

\begin{proof}[Proof of Theorem~\ref{thm:power-sharp}~\textup{(ii)} for $\delta=0$]
When $\delta=0$, the critical counterexamples above give a fixed bounded
symbol $m$ with $\mathcal K_u^{s_p(u),T}[m]<\infty$ for some $T>p$ and
$T_m$ unbounded on $\dot B_p^{\alpha,q}(I_N)$. For every $s<s_p(u)$ and
$0<t\leq\infty$, Lemma~\ref{lem:herz-embeddings}~\textup{(ii)} gives
\[
 \mathcal K_u^{s,t}[m]\lesssim\mathcal K_u^{s_p(u),T}[m]<\infty.
\]
The same symbol therefore gives the required counterexample for
$s<s_p(u)$.
\end{proof}

\begin{proof}[Proof of Corollary~\ref{cor:whole-ap}]
\noindent$\mathrm{(i)}$ By \cite[Proposition~2.26]{BHYY1}, choose an
$\mathcal A_p$-dimension $\delta<n$ of $W$ and, when $p>1$, an
$\mathcal A_{p'}$-dimension $\widetilde\delta<n$ of $\widetilde W$.
For $p>1$, $\Delta\leq\max\{\delta,\widetilde\delta\}<n$ and
\[
 \Gamma(u)=\Delta<n,\quad 0<u\leq1,\qquad
 \Gamma(u)\leq n-\frac{n-\max\{\delta,\widetilde\delta\}}u<n,\quad 1<u<\infty.
\]
For $p\leq1$,
\[
 \gamma_\delta(u)=\frac\delta p<\frac np,\quad 0<u\leq p,\qquad
 \gamma_\delta(u)=\frac np-\frac{n-\delta}u<\frac np,\quad p<u<\infty.
\]
Apply Theorem~\ref{thm:dimension-sufficient} and
Lemma~\ref{lem:herz-embeddings}~\textup{(ii)} to obtain the assertion.

\par\medskip
\noindent$\mathrm{(ii)}$ If $u=\infty$, then
$\Gamma(\infty)=n$ and $\gamma_\delta(\infty)=n/p$, so
Theorem~\ref{thm:dimension-sufficient} gives \textup{(ii)}.

\par\medskip
\noindent$\mathrm{(iii)}$ In Theorem~\ref{thm:power-sharp}, if
$1<p<\infty$, take $\rho_1=\rho_2=1$ and
$\delta=\widetilde\delta=n-\varepsilon$.
If $0<p\leq1$, take $\rho=1$ and $\delta=n-\varepsilon$. Then
\[
 \Gamma(u)=
 \begin{cases}n-\varepsilon,&u\leq1,\\n-\varepsilon/u,&u>1,\end{cases}
 \qquad
 \gamma_\delta(u)=
 \begin{cases}(n-\varepsilon)/p,&u\leq p,\\n/p-\varepsilon/u,&u>p.\end{cases}
\]
As $\varepsilon\downarrow0$, $\Gamma(u)\to n$ for $p>1$ and
$\gamma_\delta(u)\to n/p$ for $0<p\leq1$.
For $s<n/\min\{1,p\}$, choose
$\varepsilon>0$ so that the relevant exponent exceeds $s$, and apply
Theorem~\ref{thm:power-sharp}.

\par\medskip
\noindent$\mathrm{(iv)}$ Proposition~\ref{prop:periodic} for $p>1$ and
Theorem~\ref{thm:critical-sharp}~\textup{(ii)} for $p\leq1$ give
$W=wI_N\in\mathcal A_p$ and $m\in L^\infty(\mathbb R^n)$ satisfying
\[
 \mathcal K_\infty^{n/\min\{1,p\},t}[m]<\infty,\qquad
 T_m\text{ is unbounded on }\dot B_p^{\alpha,q}(W).\qedhere
\]
\end{proof}

\section{Quantitative dependence on the weight characteristic}\label{sec:quantitative}
We first prove Theorem~\ref{thm:quantitative} for $u=\infty$.
For $u<\infty$, we prove Theorem~\ref{thm:finite-u-quantitative}.
Throughout this section, we use the Besov quasi-norm in \eqref{eq:besov}
with the same functions $\phi_j$.

\subsection{The Herz condition with \texorpdfstring{$u=\infty$}{u=infinity}}

The next lemma gives the dependence on $[W]_{\mathcal A_p}$ in $L^p(W)$.
\begin{lemma}\label{lem:quantitative-convolution}
Let $0<p<\infty$, $W\in\mathcal A_p$, and let $\kappa$ be a bounded
scalar kernel with
$\|\kappa\|_{K_\infty^{n/\min\{1,p\},\min\{1,p\}}}<\infty$.

\noindent$\mathrm{(i)}$ If $1<p<\infty$, then there is a constant $C$
depending only on $n,N,p$ such that for every $\vec g\in L^p(W)$,
\begin{equation}\label{eq:quantitative-convolution}
 \|\kappa*\vec g\|_{L^p(W)}
 \leq C[W]_{\mathcal A_p}^{1/p}\|\kappa\|_{K_\infty^{n/\min\{1,p\},\min\{1,p\}}}
       \|\vec g\|_{L^p(W)}.
\end{equation}

\noindent$\mathrm{(ii)}$ If $0<p\leq1$, further suppose that
$\vec g\in(\mathcal S'(\mathbb R^n))^N\cap L^p(W)$ and that
$\supp\widehat\kappa,\supp\widehat{\vec g}\subset B(0,C_0)$ for some
$C_0>0$. Then \eqref{eq:quantitative-convolution} holds with $C$
depending only on $n,N,p,C_0$.
\end{lemma}
\begin{proof}
\noindent$\mathrm{(i)}$ Put $p'=p/(p-1)$.
Let $K$ be a bounded kernel supported in $B(0,R)$, where $R>0$.
Partition $\mathbb R^n$ into cubes $Q$ of side length $R$ and put
$P=3Q$. If $x\in Q$, then $K(x-y)\ne0$ implies $y\in P$.
H\"older's inequality, with exponents $p',p$, gives
\[
 \begin{split}
 |W^{1/p}(x)(K*\vec g)(x)|
 &\leq\|K\|_{L^\infty}
 \left(\int_P\|W^{1/p}(x)W^{-1/p}(y)\|^{p'}\dd y\right)^{1/p'}
 \left(\int_P|W^{1/p}(y)\vec g(y)|^p\dd y\right)^{1/p}.
 \end{split}
\]
Integrate the $p$th power over $Q$ and use $Q\subset P$.
Definition~\ref{def:ap} gives
\begin{align*}
 &\int_Q|W^{1/p}(x)(K*\vec g)(x)|^p\dd x\\
 &\quad\leq\|K\|_{L^\infty}^p
 \int_P|W^{1/p}(y)\vec g(y)|^p\dd y
 \int_P\left[\int_P\|W^{1/p}(x)W^{-1/p}(z)\|^{p'}\dd z
       \right]^{p/p'}\dd x\\
 &\quad\leq[W]_{\mathcal A_p}\|K\|_{L^\infty}^p|P|^p
       \int_P|W^{1/p}(y)\vec g(y)|^p\dd y.
\end{align*}
The cubes $3Q$ have bounded overlap, so
\[
 \|K*\vec g\|_{L^p(W)}
 \lesssim [W]_{\mathcal A_p}^{1/p}R^n\|K\|_{L^\infty}\|\vec g\|_{L^p(W)}.
\]
Apply this estimate to $K=\kappa\mathbf1_{B_l}$, with
$R=2^{l+2}$. Minkowski's inequality in $L^p(W)$ yields
\[
 \|\kappa*\vec g\|_{L^p(W)}
 \leq\sum_{l=0}^{\infty}
       \|(\kappa\mathbf1_{B_l})*\vec g\|_{L^p(W)}
 \lesssim [W]_{\mathcal A_p}^{1/p}
       \left(\sum_{l=0}^{\infty}2^{ln}
                     \|\kappa\|_{L^\infty(B_l)}\right)
       \|\vec g\|_{L^p(W)}.
\]
\noindent$\mathrm{(ii)}$ First assume that
$\vec g\in(\mathcal S(\mathbb R^n))^N$. Fix $h>0$ such that $h^{-1}>4C_0$.
Integrating the sampling formula of Lemma~\ref{lem:oversampling}
for $y\mapsto\kappa(x-y)\vec g(y)$ gives
\begin{equation}\label{eq:quantitative-shifted-sampling}
 (\kappa*\vec g)(x)=h^n\sum_{k\in\mathbb Z^n}
       \kappa(x-hk-z)\vec g(hk+z),\qquad z\in[0,h)^n.
\end{equation}
Since $0<p\leq1$, the $p$-triangle inequality applies to
\eqref{eq:quantitative-shifted-sampling}. Average over $z\in[0,h)^n$
with normalized measure $h^{-n}\dd z$ and set $y=hk+z$ to obtain
\begin{equation}\label{eq:quantitative-averaged-sampling}
 \begin{split}
 |W^{1/p}(x)(\kappa*\vec g)(x)|^p
 &\leq h^{np-n}\int_{[0,h)^n}\sum_{k\in\mathbb Z^n}
 |\kappa(x-hk-z)|^p|W^{1/p}(x)\vec g(hk+z)|^p\dd z\\
 &=h^{n(p-1)}\int_{\mathbb R^n}
       |\kappa(x-y)|^p|W^{1/p}(x)\vec g(y)|^p\dd y.
 \end{split}
\end{equation}
For $l\geq0$, take the cube $Q$ of the grid of side length $2^{l+1}$
that contains $y$. Then $y+B_l\subset3Q$. Since these grids are
countable, Definition~\ref{def:ap} gives, for almost every $y$ and all $l$,
\begin{equation}\label{eq:quantitative-ap-annuli}
 \int_{y+B_l}\|W^{1/p}(x)W^{-1/p}(y)\|^p\dd x
 \leq [W]_{\mathcal A_p}|3Q|\lesssim [W]_{\mathcal A_p}2^{ln}.
\end{equation}
Insert $W^{1/p}(x)\vec g(y)
=W^{1/p}(x)W^{-1/p}(y)W^{1/p}(y)\vec g(y)$ in
\eqref{eq:quantitative-averaged-sampling}. Tonelli's theorem and
\eqref{eq:quantitative-ap-annuli} imply
\[
 \begin{split}
 \|\kappa*\vec g\|_{L^p(W)}^p
 &\lesssim\int_{\mathbb R^n}|W^{1/p}(y)\vec g(y)|^p
       \int_{\mathbb R^n}|\kappa(x-y)|^p
       \|W^{1/p}(x)W^{-1/p}(y)\|^p\dd x\dd y\\
 &\lesssim [W]_{\mathcal A_p}
       \left(\sum_{l=0}^{\infty}2^{ln}
                     \|\kappa\|_{L^\infty(B_l)}^p\right)
       \|\vec g\|_{L^p(W)}^p\\
 &=[W]_{\mathcal A_p}\|\kappa\|_{K_\infty^{n/p,p}}^p
       \|\vec g\|_{L^p(W)}^p.
 \end{split}
\]
Taking the $p$th root proves \eqref{eq:quantitative-convolution}.

For $\vec g\in L^p(W)$ with $\supp\widehat{\vec g}\subset B(0,C_0)$, let
$\vec g_\varepsilon(x)=\vec g(x)\widehat\eta(\varepsilon x)$ as in the
proof of Lemma~\ref{lem:bandlimited-convolution}.
All $\widehat{\vec g_\varepsilon}$ with $0<\varepsilon\leq1$ are
supported in a common ball. Applying the Schwartz case to
$\vec g_\varepsilon-\vec g_{\varepsilon'}$ gives
\[
 \|\kappa*(\vec g_\varepsilon-\vec g_{\varepsilon'})\|_{L^p(W)}
 \leq C[W]_{\mathcal A_p}^{1/p}\|\kappa\|_{K_\infty^{n/\min\{1,p\},\min\{1,p\}}}
       \|\vec g_\varepsilon-\vec g_{\varepsilon'}\|_{L^p(W)}
 \xrightarrow{\varepsilon,\varepsilon'\to0}0.
\]
The bandlimited limit defines the extension, with the same constant
in \eqref{eq:quantitative-convolution}.
\end{proof}

\begin{proof}[Proof of Theorem~\ref{thm:quantitative}]
Let $\vec f\in\dot B_p^{\alpha,q}(W)$.
\par\medskip
\noindent$\mathrm{(i)}$ For $j\in\mathbb Z$, put
$\vec g_j(x)=(\phi_j*\vec f)(2^{-j}x)$.
Then $[W(2^{-j}\cdot)]_{\mathcal A_p}=[W]_{\mathcal A_p}$
by Definition~\ref{def:ap}.
The Fourier support of $\vec g_j$ and the support of
$m(2^j\cdot)\varphi$ lie in $B(0,5)$.
Using \eqref{eq:block-identity} and
\eqref{eq:quantitative-convolution}, we obtain
\[
 \begin{split}
 \|\phi_j*T_m\vec f\|_{L^p(W)}
 &=2^{-jn/p}\left\|(m(2^j\cdot)\varphi)^\vee*\vec g_j
                 \right\|_{L^p(W(2^{-j}\cdot))}\\
 &\leq C[W]_{\mathcal A_p}^{1/p}\mathcal K_\infty^{n/\min\{1,p\},\min\{1,p\}}[m]
       \|\phi_j*\vec f\|_{L^p(W)}.
 \end{split}
\]
The block convolution is defined on $L^p(W)$ by
Lemma~\ref{lem:quantitative-convolution}. Multiply by $2^{j\alpha}$ and
take the $\ell^q$ quasi-norm to obtain \eqref{eq:quantitative-upper} for
all $0<q\leq\infty$, using the reconstruction in the proof of
Proposition~\ref{thm:rh-sufficient}.

\par\medskip
\noindent$\mathrm{(ii)}$ \textbf{Case $N=3$.} We divide the proof into three steps.

\smallskip
\noindent\textup{Step 1.}
For every $j\in\mathbb Z$, the Herz assumption implies
\[
 \left\|(m(2^j\cdot)\varphi)^\vee\right\|_{L^1}
 \lesssim\sum_{l=0}^{\infty}2^{ln}
       \left\|(m(2^j\cdot)\varphi)^\vee\right\|_{L^\infty(B_l)}
 \leq\mathcal K_\infty^{n/\min\{1,p\},\min\{1,p\}}[m]<\infty,
\]
because $\min\{1,p\}\leq1$. Fourier inversion gives a continuous representative of
$m(2^j\cdot)\varphi$. Since $\varphi=1$ on $\{1/2\leq|\xi|\leq2\}$,
rescaling gives a continuous representative of $m$ on
$\{\xi:2^{j-1}<|\xi|<2^{j+1}\}$. On overlapping annuli, the
representatives agree almost everywhere and hence everywhere by
continuity, giving a continuous representative of $m$ on
$\mathbb R^n\setminus\{0\}$.

There is $k\in\mathbb Z$ such that $m$ is nonconstant on
$\Omega_k=\{\xi:2^k<|\xi|<2^{k+1}\}$. Otherwise continuity across
the boundary spheres would make the constants on all these annuli equal.
For $\xi\in\Omega_k$, \eqref{eq:resolution} gives
\begin{equation}\label{eq:quantitative-two-filters}
 a(\xi):=\widehat\phi(2^{-k}\xi),\qquad
 \widehat\phi(2^{-(k+1)}\xi)=1-a(\xi),\qquad
 \widehat\phi(2^{-j}\xi)=0,\quad j\notin\{k,k+1\}.
\end{equation}
Indeed,
$2^{-j}|\xi|>2$ for $j\leq k-1$ and
$2^{-j}|\xi|<1/2$ for $j\geq k+2$.
For each unit vector $\theta\in\mathbb R^n$, smoothness and
\eqref{eq:resolution} imply
\[
 \lim_{t\downarrow2^k}a(t\theta)=1,\qquad
 \lim_{t\uparrow2^{k+1}}a(t\theta)=0.
\]
Thus $a$ takes infinitely many values on $\Omega_k$, and
$1,a,a^2$ are linearly independent there.

If both $ma$ and $m(1-a)$ belonged to $\operatorname{span}\{1,a\}$
on $\Omega_k$, there would
be $c_0,c_1\in\mathbb C$ such that
\[
 m=ma+m(1-a)=c_0+c_1a,\qquad
 ma=c_0a+c_1a^2\in\operatorname{span}\{1,a\}\quad\Longrightarrow\quad c_1=0.
\]
This would make $m$ constant on $\Omega_k$. Hence there is
$\sigma\in\{k,k+1\}$ such that, with
$c(\xi)=\widehat\phi(2^{-\sigma}\xi)$, one has $mc\notin\operatorname{span}\{1,a\}$.
Linear independence of $1,a,mc$ gives distinct
$\xi_1,\xi_2,\xi_3\in\Omega_k$ such that
\begin{equation}\label{eq:quantitative-frequency-choice}
 \det\begin{pmatrix}
 1&1&1\\ a(\xi_1)&a(\xi_2)&a(\xi_3)\\ m(\xi_1)c(\xi_1)&m(\xi_2)c(\xi_2)&m(\xi_3)c(\xi_3)
 \end{pmatrix}\ne0.
\end{equation}
Put
\[
 \vec e=(1,1,1),\qquad
 \vec a=(a(\xi_i))_{i=1}^3,\qquad
 \vec h=(m(\xi_i)c(\xi_i))_{i=1}^3\in\mathbb C^3.
\]
By \eqref{eq:quantitative-frequency-choice}, the plane
$\operatorname{span}\{\vec e,\vec a\}\subset\mathbb C^3$ has a unit
normal vector $\vec z\in\mathbb C^3$ satisfying
\[
 \vec z^*\vec e=\vec z^*\vec a=0,\qquad
 |\vec z^*\vec h|>0.
\]
These choices depend only on $m$ and the fixed resolution $\phi$.

\par\medskip
\noindent\textup{Step 2.}
For $M\geq2$, define
\begin{equation}\label{eq:quantitative-weight}
 \begin{split}
 D(x)&=\operatorname{diag}
       (e^{2\pi i\xi_1\cdot x},e^{2\pi i\xi_2\cdot x},
        e^{2\pi i\xi_3\cdot x}),\\
 B_M&=I_3+(M-1)\vec z\vec z^*,\qquad W_M(x)=D(x)B_MD(x)^*.
 \end{split}
\end{equation}
Since $\vec z\vec z^*$ is the orthogonal projection onto $\mathbb C\vec z$,
\[
 B_M\vec v=\vec v,\quad \vec v\in\operatorname{span}\{\vec e,\vec a\},\qquad B_M\vec z=M\vec z,\qquad
 B_M^{1/p}=I_3+(M^{1/p}-1)\vec z\vec z^*.
\]
The matrix $D(x)$ is unitary; hence $I_3\leq W_M(x)\leq MI_3$ and
\[
 \|W_M^{1/p}(x)W_M^{-1/p}(y)\|\leq M^{1/p}
 \quad\Longrightarrow\quad [W_M]_{\mathcal A_p}\leq M
\]
in both ranges of Definition~\ref{def:ap}.
Set $\vec v_k=\vec a$ and
$\vec v_{k+1}=\vec e-\vec a$.
Using $\vec v_k,\vec v_{k+1}\in\operatorname{span}\{\vec e,\vec a\}$ and
$W_M^{1/p}(x)D(x)=D(x)B_M^{1/p}$, we obtain
\begin{equation}\label{eq:quantitative-directions}
  B_M^{1/p}\vec v_j=\vec v_j,\quad j=k,k+1,\qquad
 |B_M^{1/p}\vec h|\geq M^{1/p}|\vec z^*\vec h|.
\end{equation}

\par\medskip
\noindent\textup{Step 3.}
Fix $M\geq2$. Choose a nonzero $b\in\mathcal S(\mathbb R^n)$ with
$\widehat b\in C_c^\infty(B(0,1))$, and put
\[
 \vec f_R(x)=b(x/R)D(x)\vec e,\qquad R\geq1.
\]
For all sufficiently large $R$, its Fourier support is contained in
$\bigcup_{i=1}^3B(\xi_i,R^{-1})\subset\Omega_k$.
By \eqref{eq:quantitative-two-filters}, only the blocks with indices
$k,k+1$ can be nonzero, for both $\vec f_R$ and $T_m\vec f_R$.
For $j=k,k+1$, define
$\vec G_{j,R}(y)=D(Ry)^*(\phi_j*\vec f_R)(Ry)$. Its $i$th component is
\begin{equation}\label{eq:quantitative-input-profile}
 (\vec G_{j,R})_i(y)=\int_{\mathbb R^n}
 \widehat\phi\bigl(2^{-j}(\xi_i+\eta/R)\bigr)
 \widehat b(\eta)e^{2\pi iy\cdot\eta}\dd\eta,
 \qquad i=1,2,3.
\end{equation}
The factors multiplying $\widehat b(\eta)$ in
\eqref{eq:quantitative-input-profile} converge with all derivatives
on $\supp\widehat b$. Taking inverse Fourier transforms gives
\[
 \vec G_{j,R}\xrightarrow{R\to\infty} b\vec v_j
 \quad\text{in }(\mathcal S(\mathbb R^n))^3,\qquad j=k,k+1.
\]
For fixed $M$, this convergence, unitarity of $D(Ry)$ and
\eqref{eq:quantitative-directions} give
\[
 R^{-n/p}\|\phi_j*\vec f_R\|_{L^p(W_M)}
 =\|B_M^{1/p}\vec G_{j,R}\|_{L^p}
 \xrightarrow{R\to\infty}\|b\|_{L^p}|\vec v_j|,\qquad j=k,k+1.
\]
Taking the $\ell^q$ quasi-norm over $j\in\{k,k+1\}$ gives
\begin{equation}\label{eq:quantitative-input-limit}
 \lim_{R\to\infty}R^{-n/p}\|\vec f_R\|_{\dot B_p^{\alpha,q}(W_M)}
 =\|b\|_{L^p}
  \left\|\left\{2^{j\alpha}|\vec v_j|
          \right\}_{j\in\{k,k+1\}}\right\|_{\ell^q}>0.
\end{equation}

For the output block with index $\sigma$, put
$\vec H_R(y)=D(Ry)^*(\phi_\sigma* T_m\vec f_R)(Ry)$. Then
\begin{equation}\label{eq:quantitative-output-profile}
 (\vec H_R)_i(y)=\int_{\mathbb R^n}
 m(\xi_i+\eta/R)c(\xi_i+\eta/R)
 \widehat b(\eta)e^{2\pi iy\cdot\eta}\dd\eta,
 \qquad i=1,2,3.
\end{equation}
For each $i\in\{1,2,3\}$, continuity at $\xi_i$ and the integrable
majorant $\|m\|_{L^\infty(\mathbb R^n)}\|c\|_{L^\infty}|\widehat b(\eta)|$ allow
dominated convergence in \eqref{eq:quantitative-output-profile}, giving
\[
 \vec H_R(y)\xrightarrow{R\to\infty} b(y)\vec h
 \qquad\text{for every }y\in\mathbb R^n.
\]
Fatou's lemma and \eqref{eq:quantitative-directions} now give, for
every $p>0$,
\begin{equation}\label{eq:quantitative-output-lower}
 \begin{split}
 \liminf_{R\to\infty}R^{-n}
       \|\phi_\sigma* T_m\vec f_R\|_{L^p(W_M)}^p
 &=\liminf_{R\to\infty}\int_{\mathbb R^n}
       |B_M^{1/p}\vec H_R(y)|^p\dd y\\
 &\geq\|b\|_{L^p}^p|B_M^{1/p}\vec h|^p
 \geq M|\vec z^*\vec h|^p\|b\|_{L^p}^p.
 \end{split}
\end{equation}
Using \eqref{eq:quantitative-input-limit} and
\eqref{eq:quantitative-output-lower}, we obtain
\[
 \liminf_{R\to\infty}
 \frac{\|T_m\vec f_R\|_{\dot B_p^{\alpha,q}(W_M)}}
      {\|\vec f_R\|_{\dot B_p^{\alpha,q}(W_M)}}
 \geq \liminf_{R\to\infty}
 \frac{2^{\sigma\alpha}\|\phi_\sigma*T_m\vec f_R\|_{L^p(W_M)}}
      {\|\vec f_R\|_{\dot B_p^{\alpha,q}(W_M)}}
 \geq
 \frac{2^{\sigma\alpha}|\vec z^*\vec h|}
 {\left\|\left\{2^{j\alpha}|\vec v_j|
               \right\}_{j\in\{k,k+1\}}\right\|_{\ell^q}}
 M^{1/p}.
\]
The coefficient is positive and independent of $M$; the limit in $R$
is taken for each fixed $M$.

\noindent\textbf{Case $N>3$.} Use the weight and test function
\[
 W_{M,N}(x)=\begin{pmatrix}W_M(x)&0\\0&I_{N-3}\end{pmatrix},
 \qquad \vec f_{R,N}(x)=(\vec f_R(x),0,\ldots,0).
\]
The first three coordinates give the same input and output norms,
and $I_N\leq W_{M,N}\leq MI_N$ gives $[W_{M,N}]_{\mathcal A_p}\leq M$.
Taking $M=A$
gives the lower estimate in \textup{(ii)}, while
\eqref{eq:quantitative-upper} gives the upper estimate.
\end{proof}

\begin{remark}
For the weights in \eqref{eq:quantitative-weight}, the lower bound in
the proof and \eqref{eq:quantitative-upper} give
\[
 M^{1/p}\lesssim_m
 \|T_m\|_{\dot B_p^{\alpha,q}(W_M)\to\dot B_p^{\alpha,q}(W_M)}
 \lesssim_m[W_M]_{\mathcal A_p}^{1/p}\leq M^{1/p}.
\]
Hence $[W_M]_{\mathcal A_p}\asymp_m M$.
For a constant symbol $m\equiv c$, one instead has $T_m=cI$ and
$\Phi_m(A)=|c|$. Thus nonconstancy is necessary for the growth in
Theorem~\ref{thm:quantitative}~\textup{(ii)}.
\end{remark}

\subsection{Finite Herz integrability for \texorpdfstring{$0<p\leq1$}{0 < p <= 1}}\label{subsec:finite-u-characteristic}

\begin{proof}[Proof of Theorem~\ref{thm:finite-u-quantitative} for $0<p\leq1$]
\noindent$\mathrm{(i)}$ Fix $0<u<\infty$ and let $C_0>0$ and choose a dyadic mesh
$h=2^{-k_0}$, $k_0\in\mathbb N$, sufficiently small that
$h^{-1}>4C_0$. Suppose that $\kappa$ is bounded,
$\supp\widehat\kappa\subset B(0,C_0)$, and, for some $H>0$ and
$0\leq\beta\leq1/p$,
\begin{equation}\label{eq:finite-u-log-envelope}
 \|\kappa\|_{L^u(B_l)}\leq H2^{-ln/p}(1+l)^{-\beta}
                         ,\qquad l\geq0.
\end{equation}
Use the index sets $I_l$ from Lemma~\ref{lem:single-scale}~\textup{(ii)}.
Apply its proof to
\eqref{eq:finite-u-log-envelope}, with a sufficiently large decay power
in \eqref{eq:submean}, to obtain
\begin{equation}\label{eq:finite-u-log-samples}
 \left(2^{ln/p}
 \left\|\left\{\sup_{z\in h(\nu+[0,1]^n)}|\kappa(z)|\right\}_{\nu\in I_l}\right\|_{\ell^u}\right)^u
 \lesssim\sum_{k=0}^{\infty}2^{-c|l-k|}
                  \left(2^{kn/p}\|\kappa\|_{L^u(B_k)}\right)^u
 \lesssim H^u(1+l)^{-\beta u}.
\end{equation}
The last inequality follows from
$(1+k)^{-\beta u}\leq(1+l)^{-\beta u}(1+|k-l|)^{\beta u}$ and
$\sum_{j\in\mathbb Z}2^{-c|j|}(1+|j|)^{\beta u}<\infty$.

Every directional weight $v(x)=|W^{1/p}(x)\vec e|^p$, $\vec e\ne0$,
belongs to $A_1$ with $[v]_{A_1}\leq [W]_{\mathcal A_p}$; see
\cite[Lemma~2.1]{FR04}. If $Q'$ is a dyadic child of a cube $Q$, then
\[
 \int_{Q\setminus Q'}v(x)\dd x\geq(1-2^{-n})|Q|\essinf_Qv
       \geq\frac{1-2^{-n}}{[W]_{\mathcal A_p}}\int_Qv(x)\dd x.
\]
Iterating this inequality for $J$ successive dyadic subdivisions gives,
for each resulting cube $Q'\subset Q$,
\begin{equation}\label{eq:finite-u-a-one-decay}
 \int_{Q'}v(x)\dd x\leq\theta_W^J\int_Qv(x)\dd x,
 \qquad \theta_W=1-\frac{1-2^{-n}}{[W]_{\mathcal A_p}}\in[2^{-n},1).
\end{equation}

Let $(\vec e_i)_{i=1}^N$ be the standard basis of $\mathbb C^N$ and set
\[
 d_\nu(y)=\int_{y+h(\nu+[0,1]^n)}
               \|W^{1/p}(x)W^{-1/p}(y)\|^p\dd x.
\]
For $\nu\in I_l$, these mesh cubes are dyadic descendants, of
generation $J=l+3+k_0$, of
$P_{y,l}=y+[-2^{l+2},2^{l+2}]^n$. Apply
\eqref{eq:finite-u-a-one-decay} to the column weights
$|W^{1/p}(x)W^{-1/p}(y)\vec e_i|^p$ and use
Definition~\ref{def:ap}. The matrix and column norm comparison gives,
for almost every $y$,
\begin{equation}\label{eq:finite-u-mass-sequence}
 \sum_{\nu\in I_l}d_\nu(y)\lesssim [W]_{\mathcal A_p}\,2^{ln},\qquad
 \max_{\nu\in I_l}d_\nu(y)\lesssim [W]_{\mathcal A_p}\,2^{ln}\theta_W^l.
\end{equation}

For $u\leq p$, use $\ell^u\hookrightarrow\ell^p$ and the maximum in
\eqref{eq:finite-u-mass-sequence}. For $u>p$, H\"older's inequality with
exponents $u/p$ and $u/(u-p)$ gives
\[
 \begin{aligned}
 &\sum_{\nu\in I_l}
       \left(\sup_{z\in h(\nu+[0,1]^n)}|\kappa(z)|\right)^p d_\nu(y)\\
 &\quad\leq
 \left\|\left\{\sup_{z\in h(\nu+[0,1]^n)}|\kappa(z)|\right\}_{\nu\in I_l}\right\|_{\ell^u}^p
       \left(\sum_{\nu\in I_l}d_\nu(y)\right)^{1-p/u}
       \left(\max_{\nu\in I_l}d_\nu(y)\right)^{p/u}.
 \end{aligned}
\]
Using \eqref{eq:finite-u-log-samples} and
\eqref{eq:finite-u-mass-sequence}, we obtain in both cases
\begin{equation}\label{eq:finite-u-weighted-kernel}
 \begin{split}
 &\int_{y+B_l}|\kappa(x-y)|^p
                   \|W^{1/p}(x)W^{-1/p}(y)\|^p\dd x\\
 &\qquad\leq\sum_{\nu\in I_l}
       \left(\sup_{z\in h(\nu+[0,1]^n)}|\kappa(z)|\right)^p d_\nu(y)\lesssim H^p[W]_{\mathcal A_p}(1+l)^{-\beta p}\theta_W^{l\min\{1,p/u\}}.
 \end{split}
\end{equation}
For a vector-valued Schwartz function $\vec g$ with Fourier support in $B(0,C_0)$,
\eqref{eq:quantitative-averaged-sampling} and
\eqref{eq:finite-u-weighted-kernel}, together with Tonelli's theorem, give
\begin{equation}\label{eq:finite-u-log-kernel-upper}
 \|\kappa*\vec g\|_{L^p(W)}^p
 \lesssim H^p [W]_{\mathcal A_p}\left[\sum_{l=0}^{\infty}
       (1+l)^{-\beta p}\theta_W^{l\min\{1,p/u\}}\right]
                              \|\vec g\|_{L^p(W)}^p.
\end{equation}
Since $\min\{1,p/u\}>0$, we have
$\theta_W^{l\min\{1,p/u\}}\leq e^{-c_{n,p,u}l/[W]_{\mathcal A_p}}$.
Summing first over $l\leq [W]_{\mathcal A_p}$ and then over
$2^j [W]_{\mathcal A_p}<l\leq2^{j+1}[W]_{\mathcal A_p}$, $j\geq0$, gives
\begin{equation}\label{eq:finite-u-series}
 \sum_{l=0}^{\infty}(1+l)^{-\beta p}\theta_W^{l\min\{1,p/u\}}
 \lesssim
 \begin{cases}
 [W]_{\mathcal A_p}^{1-\beta p},&0\leq\beta<1/p,\\
 \log(e+[W]_{\mathcal A_p}),&\beta=1/p.
 \end{cases}
\end{equation}
All constants here may depend on the fixed finite $u$ and on $\beta$.
The bandlimited Schwartz approximation in the proof of
Lemma~\ref{lem:quantitative-convolution} extends
\eqref{eq:finite-u-log-kernel-upper} to bandlimited $L^p(W)$.

Take $\beta=0$. For each $j\in\mathbb Z$, rescale the Littlewood--Paley
block $\phi_j*\vec f$ to $(\phi_j*\vec f)(2^{-j}\cdot)$, whose Fourier
support lies in $B(0,5)$. Apply \eqref{eq:finite-u-log-kernel-upper}
and \eqref{eq:finite-u-series} to this function with kernel
$[m(2^j\cdot)\varphi]^\vee$ and weight $W(2^{-j}\cdot)$.
Using \eqref{eq:block-identity} and
$[W(2^{-j}\cdot)]_{\mathcal A_p}=[W]_{\mathcal A_p}$, we obtain
\[
 \|\phi_j*T_m\vec f\|_{L^p(W)}
 \lesssim [W]_{\mathcal A_p}^{2/p}\mathcal K_u^{n/p,\infty}[m]
                             \|\phi_j*\vec f\|_{L^p(W)}.
\]
Multiplication by $2^{j\alpha}$ and the $\ell^q$ quasi-norm prove
\eqref{eq:finite-u-quantitative-upper}.

\par\medskip
\noindent$\mathrm{(iii)}$ Fix $0\leq\beta\leq1/p$ and put
$\vec e_1=(1,0,\ldots,0)\in\mathbb R^n$. The resolution
\eqref{eq:resolution} gives $\widehat\phi(\vec e_1)=1$.
Choose an even, real, nonnegative $b\in\mathcal S(\mathbb R^n)$ with
$b(0)>0$, whose Fourier support lies in a sufficiently small ball
about zero, of radius less than $1/100$, so that
\[
 |\widehat\phi(\vec e_1+\eta)-1|<1/2,
                         \quad \eta\in\supp\widehat b.
\]
Such a $b$ is obtained by squaring an even real bandlimited Schwartz
function with nonzero value at zero. Define
\begin{equation}\label{eq:finite-u-output-profile}
 H_0(x)=\int_{\mathbb R^n}e^{2\pi ix\cdot\eta}
             \widehat\phi(\vec e_1+\eta)\widehat b(\eta)^2\dd\eta.
\end{equation}
Since $\widehat b$ is real,
\[
 \left|H_0(0)-\int_{\mathbb R^n}\widehat b(\eta)^2\dd\eta\right|
 \leq\frac12\int_{\mathbb R^n}\widehat b(\eta)^2\dd\eta,
 \qquad H_0(0)\ne0.
\]
Fix a dyadic $L_0\geq16$, let $R_l=L_0^l$ and $x_l=R_l\vec e_1$, and put
\begin{equation}\label{eq:finite-u-packet-kernel}
 \kappa_\beta(x)=e^{2\pi i\vec e_1\cdot x}
           \sum_{l=1}^{\infty}R_l^{-n/p}l^{-\beta}b(x-x_l),
 \qquad m_\beta=\widehat\kappa_\beta.
\end{equation}
The series converges uniformly and in $L^1$. Thus $m_\beta$ is bounded
and continuous, with compact frequency support away from zero; it is
nonconstant because $\kappa_\beta\not\equiv0$.

Let $0<u<\infty$ and $r=\min\{1,u\}$.
Using the estimate \eqref{eq:packet-annular-decay} for each single-center
term, with $s=n/p$ and center distance $R_l$, we obtain
\begin{equation}\label{eq:finite-u-packet-envelope}
 2^{jrn/p}\|\kappa_\beta\|_{L^u(B_j)}^r
 \lesssim\sum_{l\geq1}l^{-r\beta}
       2^{-\varepsilon r|j-l\log_2L_0|}
 \lesssim(1+j)^{-r\beta},\qquad j\geq0.
\end{equation}
Note that
\[
 \begin{gathered}
 \{j\in\mathbb Z:m_\beta(2^j\cdot)\varphi\ne0\}
 \subset\{j\in\mathbb Z:2^j\asymp1\},\\
 [m_\beta(2^j\cdot)\varphi]^\vee(x)
 =\sum_{l\geq1}R_l^{-n/p}l^{-\beta}e^{2\pi i x_l\cdot\vec e_1}
 [\widehat b(2^j\cdot-\vec e_1)\varphi]^\vee(x-2^jx_l).
 \end{gathered}
\]
The same annular estimate as in \eqref{eq:finite-u-packet-envelope} gives
\[
 \bigl\|[m_\beta(2^j\cdot)\varphi]^\vee\bigr\|_{L^u(B_k)}
 \lesssim
 2^{-kn/p}(1+k)^{-\beta},\qquad j\in\mathbb Z,\quad k\geq0
\]
and
\[
 \mathcal K_u^{n/p,\infty}[m_\beta]
 =\sup_{j\in\mathbb Z}\sup_{k\geq0}
 2^{kn/p}\bigl\|[m_\beta(2^j\cdot)\varphi]^\vee\bigr\|_{L^u(B_k)}
 \lesssim \sup_{k\geq0}(1+k)^{-\beta}=1.
\]
Applying \eqref{eq:finite-u-log-kernel-upper}--\eqref{eq:finite-u-series}
to those kernels gives the upper estimates in
\eqref{eq:finite-u-fixed-growth}.

Use the single fixed test function $f(x)=e^{2\pi i\vec e_1\cdot x}b(x)$.
Then
\[
 (\phi_0*T_{m_\beta}f)(x)=e^{2\pi i\vec e_1\cdot x}
           \sum_{l=1}^{\infty}R_l^{-n/p}l^{-\beta}H_0(x-x_l).
\]
For $|z|\leq1$ and every sufficiently large $M$, Schwartz decay gives
\[
 \sum_{k\ne l} R_k^{-n/p}k^{-\beta}|H_0(x_l+z-x_k)|
 \lesssim_M R_l^{-M}+R_{l+1}^{-n/p-M}.
\]
Set $r_l=R_l/8$. Since $H_0(0)\ne0$ by
\eqref{eq:finite-u-output-profile} and $r_l\to\infty$, choose
$\eta,c_0>0$ and $l_*\in\mathbb N$ such that $r_l>2\eta$ for
$l\geq l_*$ and
\begin{equation}\label{eq:finite-u-packet-peaks}
 |\phi_0*T_{m_\beta}f(x_l+z)|
       \geq c_0R_l^{-n/p}l^{-\beta},\quad l\geq l_*,\ |z|<\eta.
\end{equation}
For $0<\varepsilon<\min\{n/2,1/2\}$, set
\[
 L_\varepsilon=l_*+\lceil2\log_{L_0}(1/\varepsilon)\rceil+2.
\]
The balls $B(x_l,r_l)$ with $l\geq L_\varepsilon$ are pairwise disjoint. Define
\begin{equation}\label{eq:finite-u-spike-weight}
 w_\varepsilon(x)=
 \begin{cases}
 (r_l/|x-x_l|)^{n-\varepsilon},&0<|x-x_l|<r_l,\ l\geq L_\varepsilon,\\
 1,&\text{otherwise},
 \end{cases}
 \qquad W_\varepsilon=w_\varepsilon I_N.
\end{equation}
Set $w_\varepsilon(x_l)=1$, $l\geq L_\varepsilon$.
Applying Lemma~\ref{lem:disjoint-power-spikes} with $\alpha=n-\varepsilon$
to the balls $B(x_l,r_l)$, $l\geq L_\varepsilon$, we obtain
\begin{equation}\label{eq:finite-u-spike-characteristic}
 [W_\varepsilon]_{\mathcal A_p}=[w_\varepsilon]_{A_1}
 \asymp_n\varepsilon^{-1}.
\end{equation}

For each nonzero input block, $|\phi_j*f(x)|^p\leq C_M(1+|x|)^{-M}$
for every $M>0$. For $x\in B(x_l,r_l)$, we have $|x|\asymp R_l$ and
$\int_{B(x_l,r_l)}w_\varepsilon(x)\dd x\lesssim R_l^n/\varepsilon$.
Taking $M>n+1$ gives
\begin{equation}\label{eq:finite-u-input-bound}
 \begin{split}
 \|\phi_j*f\|_{L^p(w_\varepsilon)}^p
 &\leq C+C\varepsilon^{-1}\sum_{l\geq L_\varepsilon}R_l^{-1}\lesssim 1+\varepsilon\lesssim 1,\\
 \|f\vec e_1\|_{\dot B_p^{\alpha,q}(W_\varepsilon)}
 &=\left\|\left\{2^{j\alpha}
       \|\phi_j*(f\vec e_1)\|_{L^p(W_\varepsilon)}
       \right\}_{j=-1}^{1}\right\|_{\ell^q}\\
 &=\left\|\left\{2^{j\alpha}
       \|\phi_j*f\|_{L^p(w_\varepsilon)}
       \right\}_{j=-1}^{1}\right\|_{\ell^q}
 \lesssim \left\|\left\{2^{j\alpha}\right\}_{j=-1}^{1}\right\|_{\ell^q}
 \lesssim 1,
 \end{split}
\end{equation}
where $\vec e_1$ is the first coordinate vector of $\mathbb C^N$.
The constants are uniform in $\varepsilon$ because
$R_{L_\varepsilon}\gtrsim\varepsilon^{-2}$.
Using \eqref{eq:finite-u-packet-peaks} and integrating over the balls
of radius $\eta$ about the centers, we obtain
\begin{equation}\label{eq:finite-u-output-mass}
 \|\phi_0*T_{m_\beta}f\|_{L^p(w_\varepsilon)}^p
 \gtrsim\varepsilon^{-1}\sum_{l\geq L_\varepsilon}
              l^{-\beta p}R_l^{-\varepsilon}
 =\varepsilon^{-1}\sum_{l\geq L_\varepsilon}l^{-\beta p}L_0^{-l\varepsilon}.
\end{equation}
For $\beta p<1$, restrict the sum to
$1/(2\varepsilon)\leq l\leq1/\varepsilon$. For $\beta p=1$, restrict
it to $L_\varepsilon\leq l\leq1/\varepsilon$ and use
$L_\varepsilon=O(\log(1/\varepsilon))$. Thus
\[
 \sum_{l\geq L_\varepsilon}l^{-\beta p}L_0^{-l\varepsilon}
 \gtrsim
 \begin{cases}
 \varepsilon^{\beta p-1},&0\leq\beta<1/p,\\
 \log(1/\varepsilon),&\beta=1/p.
 \end{cases}
\]
By \eqref{eq:finite-u-input-bound} and \eqref{eq:finite-u-output-mass},
\[
 \begin{aligned}
 \frac{\|T_{m_\beta}(f\vec e_1)\|_{\dot B_p^{\alpha,q}(W_\varepsilon)}}
      {\|f\vec e_1\|_{\dot B_p^{\alpha,q}(W_\varepsilon)}}
 &\geq
 \frac{\|\phi_0*T_{m_\beta}f\|_{L^p(w_\varepsilon)}}
      {\|f\vec e_1\|_{\dot B_p^{\alpha,q}(W_\varepsilon)}}\\
 &\gtrsim
 \left(\varepsilon^{-1}\sum_{l\geq L_\varepsilon}
          l^{-\beta p}L_0^{-l\varepsilon}\right)^{1/p}\\
 &\gtrsim
 \begin{cases}
 \varepsilon^{\beta-2/p},&0\leq\beta<1/p,\\
 \varepsilon^{-1/p}[\log(1/\varepsilon)]^{1/p},&\beta=1/p.
 \end{cases}
 \end{aligned}
\]
Choose
$\varepsilon=C_n/A$, with $C_n$ sufficiently large for
$[W_\varepsilon]_{\mathcal A_p}\leq A$, by
\eqref{eq:finite-u-spike-characteristic}. This proves the lower bounds
in \eqref{eq:finite-u-fixed-growth} for every $N\geq1$.

Finally, $m_\beta\varphi=m_\beta$ and $b\geq0$, $b(0)>0$.
Evaluating \eqref{eq:finite-u-packet-kernel} at $x_l$ gives
$|\kappa_\beta(x_l)|\geq b(0)R_l^{-n/p}l^{-\beta}$.
The points $x_l$ belong to distinct annuli $B_{l\log_2 L_0-1}$, so
\[
 \|\kappa_\beta\|_{K_\infty^{n/p,p}}^p
 \gtrsim\sum_{l=1}^{\infty}
             (R_l^{n/p}R_l^{-n/p}l^{-\beta})^p
 =\sum_{l=1}^{\infty}l^{-\beta p}=\infty.
\]
Hence $\mathcal K_\infty^{n/p,p}[m_\beta]=\infty$.

Taking $\beta=0$ proves \textup{(ii)} for $0<p\leq1$.
\end{proof}

\subsection{Finite Herz integrability for \texorpdfstring{$1<p<\infty$}{1 < p < infinity}}
\begin{proof}[Proof of Theorem~\ref{thm:finite-u-quantitative} for $1<p<\infty$]
\noindent$\mathrm{(i)}$ Write $p'=p/(p-1)$ and $\widetilde W=W^{-1/(p-1)}$. First suppose $1<p\leq2$. Fix $C_0>0$ and a
bounded kernel $\kappa$ with $\supp\widehat\kappa\subset B(0,C_0)$
and $\|\kappa\|_{K_u^{n,\infty}}\leq1$. Let $h$ be the sampling step
in Lemma~\ref{lem:single-scale} and $Q_{0,i,h}=h(i+[0,1)^n)$. Set
\[
 a^{(l)}_\nu=\sup_{z\in h(\nu+[-1,1]^n)\cap B_l}|\kappa(z)|,
 \qquad \nu\in\mathbb Z^n,\quad l\in\mathbb N_0,
\]
Set $a^{(l)}_\nu=0$ if $h(\nu+[-1,1]^n)\cap B_l=\varnothing$. Note that
\[
\begin{aligned}
 Q_{0,i,h}-Q_{0,k,h}
 &=h(i-k+(-1,1)^n)\subset h(i-k+[-1,1]^n),
\end{aligned}\]
and
\[
\begin{aligned} h(\nu+[-1,1]^n)
 &=\bigcup_{\varepsilon\in\{-1,0\}^n}
       \overline{Q_{0,\nu+\varepsilon,h}},
\end{aligned}\]
and
\[
\begin{aligned} \#\{(\nu,\varepsilon)\in\mathbb Z^n\times\{-1,0\}^n:
                   \nu+\varepsilon=k\}&=2^n,\qquad k\in\mathbb Z^n.
\end{aligned}
\]
By \eqref{eq:kernel-sampling},
\[
 |\kappa(x-y)|\mathbf1_{B_l}(x-y)\leq a^{(l)}_{i-k},
 \quad x\in Q_{0,i,h},\ y\in Q_{0,k,h},\qquad \|a^{(l)}\|_{\ell^u}\lesssim2^{-ln}.
\]
For all sufficiently large $l$, contributing pairs satisfy
$c2^l\leq |i-k|_\infty\leq C2^l$, with constants depending on $h,n$.

Test the kernel against compactly supported $\vec g,\vec h$ of norm one
in $L^p(W)$ and $L^{p'}(\widetilde W)$, respectively. Put
\[
 \lambda_i=\int_{Q_{0,i,h}}(|W^{1/p}(x)\vec g(x)|^p+|W^{-1/p}(x)\vec h(x)|^{p'})\,\dd x,\qquad
 \lambda(P)=\sum_{Q_{0,i,h}\subset P}\lambda_i.
\]
Thus $\sum_i\lambda_i=2$. For any cube $P$, let $A_P,\widetilde A_P$ be
positive Hermitian reducing matrices for $W,\widetilde W$.
By \eqref{eq:reducing-property}, we have
\[
 \bigl\|\|W^{1/p}A_P^{-1}\|\bigr\|_{L^p(P)}\lesssim |P|^{1/p},\qquad
 \bigl\|\|A_PW^{-1/p}\|\bigr\|_{L^{p'}(P)}\lesssim |P|^{1/p'}\|\widetilde A_P A_P\|.
\]
By Lemma~\ref{lem:reducing-characteristic}, we have
\[
 \sup_P\|\widetilde A_P A_P\|
 =\sup_P\|A_P\widetilde A_P\|
 \asymp [W]_{\mathcal A_p}^{1/p}\asymp[\widetilde W]_{\mathcal A_{p'}}^{1/p'}.
\]
For the finitely many small annuli $0\leq l<l_0$, we have
\[
 a^{(l)}_{i-k}\ne0\ \Longrightarrow\ |i-k|_\infty\leq C,
 \qquad a^{(l)}_{i-k}\lesssim1.
\]
\[
 Q_{0,i,h}\cup Q_{0,k,h}\subset Q,\qquad \ell(Q)\lesssim1.
\]
By the preceding estimates and H\"older's inequality,
\[
\begin{aligned}
 &\int_{Q_{0,i,h}}\int_{Q_{0,k,h}}
 |\kappa(x-y)|\mathbf1_{B_l}(x-y)
 |\langle\vec g(y),\vec h(x)\rangle|\dd y\dd x\\
 &\quad\leq a^{(l)}_{i-k}
 \bigl\|\|W^{1/p}A_Q^{-1}\|\bigr\|_{L^p(Q)}
 \bigl\|\|A_QW^{-1/p}\|\bigr\|_{L^{p'}(Q)}
 \|\vec g\|_{L^p(W;\,Q_{0,k,h})}
 \|\vec h\|_{L^{p'}(\widetilde W;\,Q_{0,i,h})}\\
 &\quad\lesssim [W]_{\mathcal A_p}^{1/p}
 \|\vec g\|_{L^p(W;\,Q_{0,k,h})}
 \|\vec h\|_{L^{p'}(\widetilde W;\,Q_{0,i,h})}.
\end{aligned}
\]
Using H\"older's inequality, we obtain
\[
\begin{aligned}
 &\sum_{l=0}^{l_0-1}\sum_{i,k}
 \int_{Q_{0,i,h}}\int_{Q_{0,k,h}}
 |\kappa(x-y)|\mathbf1_{B_l}(x-y)
 |\langle\vec g(y),\vec h(x)\rangle|\dd y\dd x\\
 &\quad\lesssim [W]_{\mathcal A_p}^{1/p}
 \sum_{|\nu|_\infty\leq C}
 \left(\sum_k\|\vec g\|_{L^p(W;\,Q_{0,k,h})}^p\right)^{1/p}
 \left(\sum_k\|\vec h\|_{L^{p'}(\widetilde W;\,Q_{0,k+\nu,h})}^{p'}\right)^{1/p'}\\
 &\quad\lesssim [W]_{\mathcal A_p}^{1/p}
 \|\vec g\|_{L^p(W)}\|\vec h\|_{L^{p'}(\widetilde W)}
 =[W]_{\mathcal A_p}^{1/p}.
\end{aligned}
\]
For $l\geq l_0$, let $P$ be a dyadic cube formed from the sampling cubes,
with $\ell(P)\asymp2^l$, and let $U,V$ be distinct dyadic children of $P$.
Then
\[
 U,V\subset P,\qquad U\cap V=\varnothing,\qquad
 \ell(U)=\ell(V)=\tfrac12\ell(P).
\]
For $Q_{0,i,h}\subset P$, put
\[
 B_i=\frac{\int_{Q_{0,i,h}}\|W^{1/p}(x)A_P^{-1}\|^p\dd x}
               {\int_P\|W^{1/p}(x)A_P^{-1}\|^p\dd x},\qquad
 C_i=\frac{\int_{Q_{0,i,h}}\|A_PW^{-1/p}(y)\|^{p'}\dd y}
               {\int_P\|A_PW^{-1/p}(y)\|^{p'}\dd y},
\]
so $\sum_i B_i=\sum_i C_i=1$.
For each constant vector $\vec z\in\mathbb C^N\setminus\{0\}$, $w_{\vec z}=|W^{1/p}\vec z|^p$ satisfies
$[w_{\vec z}]_{A_p}\leq [W]_{\mathcal A_p}$ by the pointwise inequality
\[
 (w_{\vec z}(x)/w_{\vec z}(y))^{1/p}\leq\|W^{1/p}(x)W^{-1/p}(y)\|.
\]
By \cite[Proposition~7.1.5\textup{(8)}]{Grafakos14}, applied to
$\mathbf1_{D_0\setminus D_1}$ for a dyadic child $D_1$ of $D_0$,
\[
 \int_{D_1}w_{\vec z}(x)\dd x
 \leq\left(1-\frac{(1-2^{-n})^p}{[W]_{\mathcal A_p}}\right)
       \int_{D_0}w_{\vec z}(x)\dd x.
\]
Taking $\vec z=A_P^{-1}\vec e_a$ and iterating
$J=\log_2(\ell(P)/h)=l+O(1)$ times gives
\[
\begin{aligned}
 \int_{Q_{0,i,h}}|W^{1/p}(x)A_P^{-1}\vec e_a|^p\dd x
 &\leq
 \left(1-\frac{(1-2^{-n})^p}{[W]_{\mathcal A_p}}\right)^J
 \int_P|W^{1/p}(x)A_P^{-1}\vec e_a|^p\dd x\\
 &\quad\lesssim e^{-cl/[W]_{\mathcal A_p}}
 \int_P|W^{1/p}(x)A_P^{-1}\vec e_a|^p\dd x.
\end{aligned}
\]
Summing over the coordinate vectors $\vec e_a$, $1\leq a\leq N$, we obtain
\[
 \|W^{1/p}A_P^{-1}\|^p\asymp\sum_{a=1}^N|W^{1/p}A_P^{-1}\vec e_a|^p,\qquad
 \max_i B_i\lesssim e^{-cl/[W]_{\mathcal A_p}}.
\]
Using H\"older's inequality, we obtain
\[
\begin{aligned}
 &\int_U\int_V |\kappa(x-y)|\mathbf1_{B_l}(x-y)
             |\langle\vec g(y),\vec h(x)\rangle|\dd y\dd x\\
 &\qquad\leq
 2^{-ln}\Bigl\|(2^{ln}a^{(l)}_{i-k})^{1/2}\|W^{1/p}(x)A_P^{-1}\|\,\|A_PW^{-1/p}(y)\|\Bigr\|_{L_x^p(U;L_y^{p'}(V))}
 \\[-2pt]
 &\qquad\quad{}\times\Bigl\|(2^{ln}a^{(l)}_{i-k})^{1/2}|W^{1/p}(y)\vec g(y)|\,|W^{-1/p}(x)\vec h(x)|\Bigr\|_{L_x^{p'}(U;L_y^p(V))}.
\end{aligned}
\]
For the first factor, enlarge $U,V$ to $P$. Since $p/p'\leq1$,
Jensen's inequality and H\"older's inequality with $t=\max\{1,2u/p'\}$
give
\[
\begin{aligned}
 & 2^{-ln}\Bigl\|(2^{ln}a^{(l)}_{i-k})^{1/2}\|W^{1/p}(x)A_P^{-1}\|\,\|A_PW^{-1/p}(y)\|\Bigr\|_{L_x^p(P;L_y^{p'}(P))}
 \\
 &\lesssim [W]_{\mathcal A_p}^{1/p}
     \left(\sum_{i,k} B_i C_k (2^{ln}a^{(l)}_{i-k})^{p'/2}\right)^{1/p'}\\
 &\lesssim [W]_{\mathcal A_p}^{1/p}(\max_i B_i)^{1/(tp')}
 \lesssim [W]_{\mathcal A_p}^{1/p}e^{-cl/[W]_{\mathcal A_p}}.
\end{aligned}
\]
Here $\|(2^{ln}a^{(l)})^{p'/2}\|_{\ell^t}\lesssim1$ and $\sum_k C_k=1$.
For the other factor, since $p'/p\geq1$, we have
\[
\begin{aligned}
 &\sum_{Q_{0,k,h}\subset V}(2^{ln}a^{(l)}_{i-k})^{p/2}\lambda_k
 \lesssim\sum_{Q_{0,k,h}\subset V}\lambda_k\leq\lambda(P),
\end{aligned}
\]
and
\[
\begin{aligned}
 &\bigl\|(2^{ln}a^{(l)}_{i-k})^{1/2}
 |W^{1/p}(y)\vec g(y)|\,|W^{-1/p}(x)\vec h(x)|
 \bigr\|_{L_x^{p'}(U;L_y^p(V))}\\
 &\quad\leq
 \left[\sum_{Q_{0,i,h}\subset U}\lambda_i
 \left(\sum_{Q_{0,k,h}\subset V}
 (2^{ln}a^{(l)}_{i-k})^{p/2}\lambda_k\right)^{p'/p}\right]^{1/p'}\\
 &\quad\lesssim \lambda(P)^{1/p-1/p'}
 \left(\sum_{\substack{Q_{0,i,h}\subset U\\Q_{0,k,h}\subset V}}
 (2^{ln}a^{(l)}_{i-k})^{p/2}\lambda_i\lambda_k\right)^{1/p'}.
\end{aligned}
\]
Choose $1<r\leq2$ by $2/r+p/\max\{p,2u\}=2$.
For each cube $P$, define
\[
 E(P)=\lambda(P)^{1-r}\sum_{Q_{0,i,h}\subset P}\lambda_i^r,\qquad
 \Delta(P)=\sum_{U\text{ child of }P}E(U)-E(P).
\]
Set $E(P)=0$ if $\lambda(P)=0$. Since $\lambda(U)\leq\lambda(P)$
for every child $U$ and $r>1$, we have $\Delta(P)\geq0$.

Let $P_1,\ldots,P_{M_0}$ be disjoint dyadic cubes with
$\ell(P_j)=2^{J_j}h$, $J_j\in\mathbb N_0$, formed from the sampling cubes.
For $0\leq k\leq J_j$, let $\mathcal D_k(P_j)$ be the partition of $P_j$
into its dyadic descendants of generation $k$. Thus
\[
 \mathcal D_0(P_j)=\{P_j\},\qquad
 \ell(P)=2^{J_j-k}h,\quad P\in\mathcal D_k(P_j),
 \qquad
 \mathcal D_{J_j}(P_j)=\{Q_{0,i,h}:i\in I_j\},
\]
where $I_j=\{i\in\mathbb Z^n:Q_{0,i,h}\subset P_j\}$.
Since every cube in $\mathcal D_{k+1}(P_j)$ is a child of exactly one
cube in $\mathcal D_k(P_j)$,
\[
\begin{aligned}
 \sum_{j=1}^{M_0}\sum_{k=0}^{J_j-1}
       \sum_{P\in\mathcal D_k(P_j)}\Delta(P)
 &=\sum_{j=1}^{M_0}\sum_{k=0}^{J_j-1}
 \left[\sum_{U\in\mathcal D_{k+1}(P_j)}E(U)
       -\sum_{P\in\mathcal D_k(P_j)}E(P)\right]\\
 &=\sum_{j=1}^{M_0}\left[\sum_{i\in I_j}E(Q_{0,i,h})-E(P_j)\right]\\
 &\leq\sum_{i\in\bigcup_{j=1}^{M_0} I_j}\lambda_i
 \leq\sum_{i\in\mathbb Z^n}\lambda_i=2.
\end{aligned}
\]
Here $E(Q_{0,i,h})=\lambda_i$ and $E(P_j)\geq0$.
We claim that for distinct dyadic children $U,V$ of $P$,
\[
 \sum_{Q_{0,i,h}\subset U,\,Q_{0,k,h}\subset V}(2^{ln}a^{(l)}_{i-k})^{p/2}\lambda_i\lambda_k
 \lesssim_{p,u}\lambda(P)\Delta(P).
\]
It suffices to consider $\lambda(U)>0$ and $\lambda(V)>0$. By Young's inequality with $1+1/r'=p/\max\{p,2u\}+1/r$ and
$\|(2^{ln}a^{(l)})^{p/2}\|_{\ell^{\max\{p,2u\}/p}}\lesssim1$, the left side is at most
\[
 C\left(\sum_{Q_{0,i,h}\subset U}\lambda_i^r\right)^{1/r}
 \left(\sum_{Q_{0,k,h}\subset V}\lambda_k^r\right)^{1/r}
 \leq C\left(\sum_{Q_{0,i,h}\subset U}\lambda_i^r
 \sum_{Q_{0,k,h}\subset V}\lambda_k^r\right)^{1/2}
 (\lambda(U)\lambda(V))^{1-r/2}.
\]
Since $\lambda(U)+\lambda(V)\leq\lambda(P)$, the inequalities
$1-z^{r-1}\geq(r-1)(1-z)$ for $0\leq z\leq1$ and
the inequality
\[
 (\lambda(P)-\lambda(U))(\lambda(P)-\lambda(V))\geq\lambda(U)\lambda(V)
\]
give
\[
 \lambda(P)^{-1}(\lambda(U)\lambda(V))^{1-r/2}
 \leq (r-1)^{-1}
 \sqrt{(\lambda(U)^{1-r}-\lambda(P)^{1-r})(\lambda(V)^{1-r}-\lambda(P)^{1-r})}.
\]
The arithmetic-geometric mean inequality now gives the claim because
\[
 \Delta(P)=\sum_{U\text{ child of }P,\,\lambda(U)>0}
 \left(\sum_{Q_{0,i,h}\subset U}\lambda_i^r\right)
 (\lambda(U)^{1-r}-\lambda(P)^{1-r}).
\]

Using the two mixed norm estimates, we obtain
\[
 \int_U\int_V|\kappa(x-y)|\mathbf1_{B_l}(x-y)
 |\langle\vec g(y),\vec h(x)\rangle|\dd y\dd x
 \lesssim [W]_{\mathcal A_p}^{1/p}
 e^{-cl/[W]_{\mathcal A_p}}\lambda(P)^{1/p}\Delta(P)^{1/p'}.
\]
We translate the dyadic grid so that each contributing pair of sampling
cubes has probability at least $1/2$ of belonging to the same larger
cube. Fix $J\geq l_0$ and choose an integer $D$ so that $nC2^{-D}<1/2$.
Let $\omega=(\omega_1,\ldots,\omega_n)\in\mathbb Z^n$ be a random vector
whose coordinates are independent and satisfy
\[
 \mathbb P(\omega_\mu=s)=2^{-(J+D)},\qquad
 s\in\{0,\ldots,2^{J+D}-1\},\quad 1\leq\mu\leq n.
\]
Translating the grid by $h\omega$ gives the partitions
\[
 \mathcal D_j^\omega
 =\{h\omega+h2^j(z+[0,1)^n):z\in\mathbb Z^n\},
 \qquad j\in\mathbb N_0.
\]
Fix $l_0\leq l\leq J$ and $i,k\in\mathbb Z^n$ with $a^{(l)}_{i-k}>0$. In the $\mu$th coordinate, the two sampling intervals are
\[
 h[i_\mu,i_\mu+1),\qquad h[k_\mu,k_\mu+1).
\]
A boundary separates these intervals for exactly $|i_\mu-k_\mu|$ of the
$2^{l+D}$ possible shifts. Thus
\[
 \mathbb P_\omega\!\left(
 \left\lfloor\frac{i_\mu-\omega_\mu}{2^{l+D}}\right\rfloor
 \ne
 \left\lfloor\frac{k_\mu-\omega_\mu}{2^{l+D}}\right\rfloor
 \right)
 =\frac{|i_\mu-k_\mu|}{2^{l+D}},
\]
where $\mathbb P_\omega$ denotes probability with respect to the uniform choice of $\omega$.
Thus
\[
\begin{aligned}
 &\mathbb P_\omega\!\left(
 \exists P_0\in\mathcal D_{l+D}^\omega:
 Q_{0,i,h}\cup Q_{0,k,h}\subset P_0\right)\\
 &=1-\mathbb P_\omega\!\left(
 \bigcup_{\mu=1}^n
 \left\{
 \left\lfloor\frac{i_\mu-\omega_\mu}{2^{l+D}}\right\rfloor
 \ne
 \left\lfloor\frac{k_\mu-\omega_\mu}{2^{l+D}}\right\rfloor
 \right\}\right)\\
 &\geq1-\sum_{\mu=1}^n\frac{|i_\mu-k_\mu|}{2^{l+D}}
 \geq1-nC2^{-D}>\frac12.
\end{aligned}
\]
On this event, let $P$ be the smallest cube in the translated dyadic grid
containing both sampling cubes. Then $Q_{0,i,h}\subset U$ and
$Q_{0,k,h}\subset V$ for distinct dyadic children $U,V$ of $P$, and
$ch2^l\leq\ell(P)\leq h2^{l+D}$.
Let $\mathcal P_l^\omega$ be the cubes in the translated grid satisfying
this side-length condition. For a fixed constant $C_0$, independent of
$l,J,\omega$, we have
\[
 \#\{j\in\mathbb N_0:ch2^l\leq h2^j\leq h2^{l+D}\}\leq C_0,
 \qquad \#\{l:P\in\mathcal P_l^\omega\}\leq C_0.
\]
The probability bound above gives
\[
\begin{aligned}
 &\sum_{l=l_0}^{J}\int_{\mathbb R^n}\int_{\mathbb R^n}
 |\kappa(x-y)|\mathbf1_{B_l}(x-y)
 |\langle\vec g(y),\vec h(x)\rangle|\dd y\dd x\\
 &\quad\leq 2\mathbb E_\omega
 \sum_{l=l_0}^{J}\sum_{P\in\mathcal P_l^\omega}
 \sum_{\substack{U,V\text{ children of }P\\U\ne V}}
 \int_U\int_V|\kappa(x-y)|\mathbf1_{B_l}(x-y)
 |\langle\vec g(y),\vec h(x)\rangle|\dd y\dd x,
\end{aligned}
\]
where $\mathbb E_\omega$ denotes expectation with respect to the uniform choice of $\omega$.
Using the local integral estimate and H\"older's inequality, we obtain
\[
 \sum_{l,P} e^{-cl/[W]_{\mathcal A_p}}\lambda(P)^{1/p}\Delta(P)^{1/p'}
 \leq
 \left(\sum_{l,P} e^{-cpl/[W]_{\mathcal A_p}}\lambda(P)\right)^{1/p}
 \left(\sum_{l,P}\Delta(P)\right)^{1/p'}
 \lesssim [W]_{\mathcal A_p}^{1/p}\sum_i\lambda_i.
\]
Substituting the local integral estimate into the expectation bound gives
\[
\begin{aligned}
 &\sum_{l=l_0}^{J}\int_{\mathbb R^n}\int_{\mathbb R^n}
 |\kappa(x-y)|\mathbf1_{B_l}(x-y)
 |\langle\vec g(y),\vec h(x)\rangle|\dd y\dd x\\
 &\quad\lesssim [W]_{\mathcal A_p}^{1/p}\mathbb E_\omega
 \sum_{l=l_0}^{J}\sum_{P\in\mathcal P_l^\omega}
 e^{-cl/[W]_{\mathcal A_p}}\lambda(P)^{1/p}\Delta(P)^{1/p'}\\
 &\quad\lesssim [W]_{\mathcal A_p}^{1/p}
 [W]_{\mathcal A_p}^{1/p}\sum_{i\in\mathbb Z^n}\lambda_i
 =2[W]_{\mathcal A_p}^{2/p}.
\end{aligned}
\]
Here each $P$ has only $2^n(2^n-1)$ ordered pairs of distinct children.
Adding the estimate for $0\leq l<l_0$ and using $[W]_{\mathcal A_p}\geq1$,
we obtain, uniformly in $J$,
\[
\begin{aligned}
 &\sum_{l=0}^{J}\int_{\mathbb R^n}\int_{\mathbb R^n}
 |\kappa(x-y)|\mathbf1_{B_l}(x-y)
 |\langle\vec g(y),\vec h(x)\rangle|\dd y\dd x\\
 &\quad\lesssim [W]_{\mathcal A_p}^{1/p}
             +[W]_{\mathcal A_p}^{2/p}
 \lesssim [W]_{\mathcal A_p}^{2/p}.
\end{aligned}
\]
By monotone convergence as $J\to\infty$,
\[
\begin{aligned}
 \left|\int_{\mathbb R^n}
 \langle(\kappa*\vec g)(x),\vec h(x)\rangle\dd x\right|
 &\leq\int_{\mathbb R^n}\int_{\mathbb R^n}
 |\kappa(x-y)|\,|\langle\vec g(y),\vec h(x)\rangle|\dd y\dd x\\
 &\lesssim [W]_{\mathcal A_p}^{2/p}.
\end{aligned}
\]
By duality, density and homogeneity, we obtain
\[
 \|\kappa*\vec g\|_{L^p(W)}
 \lesssim [W]_{\mathcal A_p}^{2/p}\|\vec g\|_{L^p(W)}.
\]
For $p>2$, apply this bound to the reflected conjugate kernel at $p'<2$.
The dual characteristic comparison above gives
$[\widetilde W]_{\mathcal A_{p'}}^{2/p'}\asymp [W]_{\mathcal A_p}^{2/p}$.
For $j\in\mathbb Z$, take $\kappa=[m(2^j\cdot)\varphi]^\vee$,
whose Herz norm is bounded by $\mathcal K_u^{n,\infty}[m]$.
Rescaling the convolution estimate with weight $W(2^{-j}\cdot)$,
which has the same characteristic as $W$, gives by \eqref{eq:block-identity}
\[
 \|\phi_j*T_m\vec f\|_{L^p(W)}
 \lesssim [W]_{\mathcal A_p}^{2/p}\mathcal K_u^{n,\infty}[m]\|\phi_j*\vec f\|_{L^p(W)}.
\]
Multiplying by $2^{j\alpha}$ and taking the $\ell^q$ quasi-norm proves \textup{(i)}.

\par\smallskip
\noindent$\mathrm{(ii)}$ \textbf{Case 1.} $p\geq2$.
Take $b$ as in the construction of
\eqref{eq:finite-u-output-profile}. Choose
$\psi\in C_c^\infty(\{\widehat\phi_0\ne0\})$ with
$\widehat\phi_0\psi=1$ on $\vec e_1+\supp\widehat b$, and set
$R_l=16^l$, $x_l=R_l\vec e_1$ for $l\geq1$.
Fix an integer $L\geq2$.
Fix $M>np+2n+2$. For $x\notin\bigcup_{l=L}^{2L-1}B(-x_l,R_l/8)$, set
\[
 w_L(x)=(1+\min\{|x|,16^{2L+2}\})^{-n}+L^{p-1}(1+|x|)^{-M}.
\]
For $x\in B(-x_l,R_l/8)$, $L\leq l<2L$, put
\[
 S_l(y)=1+\frac{R_l^n}{L(1+|y|)^n}+\frac{R_l^n}{(1+|y|)^M},
 \qquad w_L(x)=R_l^{-n}S_l(x+x_l)^{-(p-1)} .
\]
For $1\leq t\leq 16^{2L+2}$, the definition of $w_L$ and $w_L\lesssim(1+|x|)^{-n}$ on $B(-x_l,R_l/8)$ give
\[
 \int_{B(0,t)}w_L\lesssim \log(2+16^{2L+2})+L^{p-1}\lesssim L^{p-1}.
\]
For the average of $w_L^{-1/(p-1)}$, $\int_{B(-x_l,R_l/8)}S_l(x+x_l)\dd x
\lesssim R_l^n(1+L^{-1}\log(2+R_l))\lesssim R_l^n$. Since
$B(-x_l,R_l/8)\cap B(0,t)\ne\varnothing$ implies $R_l\leq8t/7$,
\[
 \int_{B(0,t)}w_L^{-1/(p-1)}\lesssim t^{np'}+\sum_{R_l\leq8t/7}R_l^{np'}
 \lesssim t^{np'}.
\]
Hence, for $1\leq t\leq16^{2L+2}$,
\[
 \left(\avint_{B(0,t)}w_L(x)\dd x\right)
 \left(\avint_{B(0,t)}w_L^{-1/(p-1)}(x)\dd x\right)^{p-1}
 \lesssim \frac{L^{p-1}}{t^n}
 \left(\frac{t^{np'}}{t^n}\right)^{p-1}
 =L^{p-1}.
\]
For the remaining balls centered at zero, if $t<1$, then
$w_L\asymp L^{p-1}$ on $B(0,t)$. If $t>16^{2L+2}$,
use the estimates at $16^{2L+2}$ and $w_L\asymp 16^{-n(2L+2)}$ outside $B(0,16^{2L+2})$.

For balls $B(c,t)$ with $|c|\leq4t$, we have
\[
 B(c,t)\subset B(0,5t),\qquad |B(0,5t)|=5^n|B(c,t)|.
\]
The estimates on $B(0,5t)$ therefore give the same $A_p$ bound on $B(c,t)$.

If $|c|>4t$, then $|x|\asymp|c|$ on $B(c,t)$, which meets at most one
ball $B(-x_l,R_l/8)$, $L\leq l<2L$. If it meets none, $w_L$ is comparable
to a constant. Otherwise $|x|\asymp R_l$ on $B(c,t)$ and
$S_l(x+x_l)\asymp1$ outside $B(-x_l,R_l/8)$, so
\[
 w_L(x)\asymp R_l^{-n}S_l(x+x_l)^{-(p-1)},\qquad x\in B(c,t).
\]
If $|c+x_l|>2t$, then $|x+x_l|\asymp|c+x_l|$ for $x\in B(c,t)$,
so $S_l(x+x_l)$ is comparable to a constant there. For $|c+x_l|\leq2t$, put $B=B(c+x_l,t)$. Since
$B\subset B(0,3t)$, $t\lesssim R_l$ and $\log(2+t)\lesssim L$, we have
\[
 \avint_B S_l(y)\dd y
 \lesssim 1+\frac{R_l^n}{(1+t)^n}
       \left(1+\frac{\log(2+t)}{L}\right)
 \lesssim1+\frac{R_l^n}{(1+t)^n}
\]
and
\[
\begin{aligned}
 S_l(y)&\geq1+\frac{R_l^n}{L(1+|y|)^n}
 \gtrsim1+\frac{R_l^n}{L(1+t)^n},\qquad y\in B,
\end{aligned}\]
and
\[
\begin{aligned} \avint_B S_l(y)^{-(p-1)}\dd y
 &\lesssim\left(1+\frac{R_l^n}{L(1+t)^n}\right)^{-(p-1)}
 \leq\min\!\left\{1,\left(\frac{L(1+t)^n}{R_l^n}\right)^{p-1}\right\}.
\end{aligned}
\]
Thus
\[
\begin{aligned}
 \left(\avint_{B(c,t)}w_L(x)\dd x\right)
 \left(\avint_{B(c,t)}w_L(x)^{-1/(p-1)}\dd x\right)^{p-1}
 &\asymp\left(\avint_B S_l(y)^{-(p-1)}\dd y\right)
   \left(\avint_B S_l(y)\dd y\right)^{p-1}\\
 &\lesssim
 \left(\frac{1+R_l^n/(1+t)^n}{1+R_l^n/[L(1+t)^n]}\right)^{p-1}
 \leq L^{p-1}.
\end{aligned}
\]
Together with the preceding estimates for the other balls, this proves
$[w_L]_{A_p}\lesssim L^{p-1}$.

Use the fixed symbols
\[
 m_\pm(\xi)=\psi(\xi)\sum_{k\geq1}R_k^{-n}
             e^{\mp2\pi i x_k\cdot(\xi-\vec e_1)} .
\]
Since $\sum_{k\geq1}R_k^{-n}<\infty$, both series defining $m_\pm$
converge uniformly. By \eqref{eq:finite-u-packet-envelope}, applied to
the localized kernels with coefficients $R_k^{-n}$,
\[
 \mathcal K_u^{n,\infty}[m_\pm]<\infty,\qquad 0<u<\infty.
\]

Use $m_+$ and take
\[
 f_L(x)=e^{2\pi i\vec e_1\cdot x}
           \sum_{l=L}^{2L-1}R_l^n b(x+x_l).
\]
For $L\leq l<2L$, the last term of $S_l$ gives
\[
 w_L(x)\leq R_l^{-np}(1+|x+x_l|)^{M(p-1)},
 \qquad x\in B(-x_l,R_l/8).
\]
Outside this ball, $|x+x_l|\geq R_l/8$ and
$w_L(x)\lesssim L^{p-1}+1$, so the same bound holds up to a fixed
constant on all of $\mathbb R^n$.

Since $\supp\widehat f_L\subset\vec e_1+\supp\widehat b\subset B(\vec e_1,1/100)$,
only a fixed finite set of Littlewood--Paley cutoffs meets
$\supp\widehat f_L$. For each such $j$,
\[
 e^{-2\pi i\vec e_1\cdot x}(\phi_j*f_L)(x)
 =\sum_{l=L}^{2L-1}R_l^n
 \left[\widehat\phi_j(\vec e_1+\cdot)\widehat b\right]^\vee(x+x_l).
\]

The centers $-x_l$ are uniformly separated, and the finitely many
functions $[\widehat\phi_j(\vec e_1+\cdot)\widehat b]^\vee$
have uniform Schwartz bounds. For $K>M(p-1)+n$,
Lemma~\ref{lem:separated-profile-estimates} gives
\[
 |\phi_j*f_L(x)|^p
 \lesssim_K\sum_{l=L}^{2L-1}R_l^{np}(1+|x+x_l|)^{-K}.
\]
Consequently,
\[
\begin{aligned}
 \|\phi_j*f_L\|_{L^p(w_L)}^p
 &\lesssim\sum_{l=L}^{2L-1}R_l^{np}
 \int_{\mathbb R^n}(1+|x+x_l|)^{-K}w_L(x)\dd x\\
 &\lesssim\sum_{l=L}^{2L-1}
 \int_{\mathbb R^n}(1+|x+x_l|)^{-K+M(p-1)}\dd x
 \lesssim L,
\end{aligned}
\]
and
\[
 \|f_L\|_{\dot B_p^{\alpha,q}(w_L)}\lesssim L^{1/p}.
\]
Since $\widehat\phi_0\psi=1$ on $\vec e_1+\supp\widehat b\supset\supp\widehat f_L$ and $b\geq0$,
\[
 e^{-2\pi i\vec e_1\cdot x}(\phi_0*T_{m_+}f_L)(x)
 =\sum_{L\leq l<2L}\sum_{k\geq1}R_l^nR_k^{-n}b(x+x_l-x_k)
 \geq Lb(x).
\]
For some fixed $\eta>0$, $b\gtrsim1$ and $w_L\asymp L^{p-1}$ on
$B(0,\eta)$. Therefore
\[
 \frac{\|T_{m_+}f_L\|_{\dot B_p^{\alpha,q}(w_L)}}
      {\|f_L\|_{\dot B_p^{\alpha,q}(w_L)}}
 \gtrsim\frac{L\,L^{(p-1)/p}}{L^{1/p}}=L^{2(p-1)/p}.
\] Let $C=C(n,p,M)$, independent of $L$ and $A$, satisfy
$[w_L]_{A_p}\leq CL^{p-1}$ for all $L\geq2$.
Taking $L=\lfloor(A/C)^{1/(p-1)}\rfloor$ proves the lower bound.

\noindent\textbf{Case 2.} $1<p<2$.
Use the weight constructed in Case 1 with $p'$ in place of $p$,
choosing $M>np'+2n+2$. Then
\[
 [w_L^{-1/(p'-1)}]_{A_p}
 =[w_L]_{A_{p'}}^{1/(p'-1)}\lesssim L.
\]
Use $m_-$ and take $f(x)=e^{2\pi i\vec e_1\cdot x}b(x)$.
Fix $K>\max\{M/(p'-1),np+1\}$. If $x\notin B(-x_l,R_l/8)$ for every
$L\leq l<2L$, the definition of $w_L$ gives
\[
 w_L(x)\geq L^{p'-1}(1+|x|)^{-M},
 \qquad w_L(x)^{-1/(p'-1)}
 \leq L^{-1}(1+|x|)^{M/(p'-1)}
 \leq L^{-1}(1+|x|)^K.
\]
For $x\in B(-x_l,R_l/8)$, $L\leq l<2L$, we have
$|x|\asymp R_l\geq16^L$, and
\[
w_L(x)^{-1/(p'-1)}
 =R_l^{n/(p'-1)}S_l(x+x_l)
 \lesssim R_l^{n/(p'-1)+n}=R_l^{np}
 \lesssim L^{-1}(1+|x|)^K.
\]
Thus $w_L(x)^{-1/(p'-1)}\lesssim L^{-1}(1+|x|)^K$ for all
$x\in\mathbb R^n$.

Since $\supp\widehat f\subset\vec e_1+\supp\widehat b
\subset B(\vec e_1,1/100)$, only a fixed finite set of indices $j$
gives nonzero $\phi_j*f$. These functions are Schwartz, so
\[
 \|\phi_j*f\|_{L^p(w_L^{-1/(p'-1)})}^p
 \lesssim L^{-1}\int_{\mathbb R^n}|\phi_j*f(x)|^p(1+|x|)^K\dd x
 \lesssim L^{-1},
\]
and
\[
 \|f\|_{\dot B_p^{\alpha,q}(w_L^{-1/(p'-1)})}\lesssim L^{-1/p}.
\]
Choose a fixed $0<\eta<1$ such that $b(y)\geq b(0)/2$ for $|y|<\eta$.
Since $\widehat\phi_0\psi=1$ on $\vec e_1+\supp\widehat b$ and $b\geq0$,
\[
 e^{-2\pi i\vec e_1\cdot x}(\phi_0*T_{m_-}f)(x)
 =\sum_{k\geq1}R_k^{-n}b(x+x_k).
\]
For $x\in B(-x_l,\eta)$, $L\leq l<2L$, it follows that
\[
\begin{aligned}
 w_L(x)^{-1/(p'-1)}
 &=R_l^{n/(p'-1)}S_l(x+x_l)
 \gtrsim R_l^{n/(p'-1)+n}=R_l^{np},
\end{aligned}\]
and
\[
\begin{aligned} |\phi_0*T_{m_-}f(x)|
 &\geq R_l^{-n}b(x+x_l)\geq\tfrac12 b(0)R_l^{-n}.
\end{aligned}
\]
Integrating over these disjoint balls gives
\[
 \|\phi_0*T_{m_-}f\|_{L^p(w_L^{-1/(p'-1)})}^p
 \gtrsim\sum_{l=L}^{2L-1}R_l^{-np}R_l^{np}|B(0,\eta)|
 \asymp L,
\]
and hence
\[
 \frac{\|T_{m_-}f\|_{\dot B_p^{\alpha,q}(w_L^{-1/(p'-1)})}}
      {\|f\|_{\dot B_p^{\alpha,q}(w_L^{-1/(p'-1)})}}
 \gtrsim\frac{L^{1/p}}{L^{-1/p}}=L^{2/p}.
\]
Let $C=C(n,p,M)$, independent of $L$ and $A$, satisfy
$[w_L^{-1/(p'-1)}]_{A_p}\leq CL$ for all $L\geq2$.
For sufficiently large $A$, taking $L=\lfloor A/C\rfloor$ gives
\[
 [w_L^{-1/(p'-1)}]_{A_p}\leq A,\qquad
 \Phi_{m_-}(A)\gtrsim L^{2/p}\asymp A^{2/p}.
\]

For every $N\geq1$, scalar weights and scalar test functions satisfy
\[
 [wI_N]_{\mathcal A_p}=[w]_{A_p},\qquad
 \|f\vec e_1\|_{\dot B_p^{\alpha,q}(wI_N)}
 =\|f\|_{\dot B_p^{\alpha,q}(w)}.
\]
This proves \textup{(ii)} for every $N\geq1$.
\end{proof}

\medskip
\noindent\textbf{Acknowledgements.}
The authors developed the main ideas of this article and the methods
used to prove the boundedness results. Generative AI tools were used
to find the counterexamples and to assist with exploration and
manuscript preparation. The authors independently verified and finalized
all mathematical arguments and proofs in the final manuscript and take
full responsibility for their correctness.

\medskip
\noindent\textbf{Funding.}
This work was supported by the National Natural Science Foundation of
China (Grant No.~12561002), the Science and Technology Project of Guangxi
(Guike AD25069086), and the Hainan Provincial Natural Science Foundation
of China (Grant No.~126MS0135).

\medskip
\noindent\textbf{Data Availability.}
No data are associated with this article.

\section*{Declarations}
\noindent\textbf{Competing Interests.}
The authors declare that they have no competing interests related to
the research in this article.

\phantomsection
\addcontentsline{toc}{section}{References}
\begingroup
\hypersetup{linkcolor=blue}

\endgroup

\bigskip
\noindent\begin{minipage}{\textwidth}
\noindent Tengfei Bai, Pengfei Guo

\medskip
\noindent School of Mathematics and Statistics, Hainan Normal University,\\
Haikou, Hainan 571158, China

\medskip
\noindent Jingshi Xu (Corresponding author)

\medskip
\noindent School of Mathematics and Computing Science, Guangxi Colleges and
Universities Key Laboratory of Data Analysis and Computation, Guilin
University of Electronic Technology, Guilin, 541004, China

\noindent Center for Applied Mathematics of Guangxi (GUET), Guilin, 541004, China

\smallskip
\noindent {\it E-mails}:
\texttt{202311070100007@hainnu.edu.cn} (T. Bai)

\noindent\phantom{{\it E-mails:}}
\texttt{guopf999@163.com} (P. Guo)

\noindent\phantom{{\it E-mails:}}
\texttt{jingshixu@126.com} (J. Xu)
\end{minipage}

\end{document}